\documentclass[12pt]{amsart}
\usepackage{amsmath}
\usepackage{mathtools}
\usepackage{amsfonts}
\usepackage{amssymb}
\usepackage{graphicx}
\usepackage{hyperref}
\usepackage{mathrsfs}
\usepackage{pb-diagram}
\usepackage{epstopdf}
\usepackage{amsmath,amsfonts,amsthm,enumerate,amscd,latexsym,curves}
\usepackage{bbm}
\usepackage[mathscr]{eucal}
\usepackage{epsfig,epsf,epic}
\usepackage{caption}
\usepackage{subcaption}
\usepackage{multirow}
\usepackage{color}
\usepackage[all]{xy}
\usepackage{fourier}
\usepackage{tikz-cd}
\usepackage{calc}
\usepackage{float}
\usepackage{comment}
\usepackage{gensymb}
\usepackage{longtable}
\usepackage{booktabs}
\usepackage{tabularx}
\usepackage{array}
\newcommand\encircle[1]{
  \tikz[baseline=(X.base)] 
    \node (X) [draw, shape=circle, inner sep=0] {\strut #1};}
\graphicspath{{Figures/} }

\newtheorem{thm}{Theorem}[section]
\newtheorem*{thm*}{Theorem}
\newtheorem{lemma}[thm]{Lemma}
\newtheorem{cor}[thm]{Corollary}
\newtheorem{prop}[thm]{Proposition}

\newtheorem{remark}[thm]{Remark}

\theoremstyle{definition}
\newtheorem{defn}[thm]{Definition}
\newtheorem{question}{Question}
\newtheorem*{question*}{Question}

\numberwithin{equation}{section}

\newcommand{\SL}{\mathrm{SL}}

\newcommand{\Hom}{{\rm Hom}}
\newcommand{\id}{\mathrm{id}}

\newcommand{\Z}{\mathbb{Z}}

\newcommand{\C}{\mathbb{C}}

\newcommand{\var}{\mathrm{var}}
\newcommand{\superparen}[1]{^{(#1)} }
\newcommand{\Pva}{\Phi_{\mathrm{van}}}
\newcommand{\Pdi}{\Phi_{\mathrm{dis}}}
\newcommand{\Pre}{\Phi_{\mathrm{re}}}
\newcommand{\Pim}{\Phi_{\mathrm{im}}}
\newcommand{\oPre}{\overline{\Phi}_{\mathrm{re}}}
\newcommand{\oPim}{\overline{\Phi}_{\mathrm{im}}}
\newcommand{\Ext}{\operatorname{Ext}}
\newcommand{\rk}{\operatorname{rk}}

\begin{document}

\title{Geometric Root System and Vanishing Cycles of the \(\widetilde E_7\) Singularity $x^4+y^4$}
 \author[Cho]{Cheol-Hyun Cho}
\address{Department of Mathematics\\ Postech\\Pohang\\ Republic of Korea}
\email{chocheol@postech.ac.kr}
\author[Kim]{Beom-Seok Kim}
\address{Department of Mathematics\\ Postech\\Pohang\\ Republic of Korea}
\email{bskim.math@gmail.com}

\begin{abstract}
We develop a geometric root system of  the simple elliptic singularity
\(f(x,y)=x^4+y^4\) of type \(\widetilde E_7\). 
An explicit polygonal model of the Milnor fiber is given by an \(8\)-fold covering of a one-holed torus,
on which the relevant vanishing cycles or roots are realized as straight arcs and arcsets, and
the pairing on the root system can be geometrically defined.

We  classify distinguished  vanishing cycles, vanishing cycles and homology classes of square norm 2 or 0,
and compare them with real Schur roots, and real roots and roots in the corresponding  root system (which is  an extended affine $E_7$).
The natural \(\mathrm{SL}_2(\mathbb Z)\)-action on the quotient torus lifts to an action of an extension of \(\mathrm{SL}_2(\mathbb Z)\) by the quaternion group \(Q_8\) on the Milnor fiber, which is essential for the classification.

On the other hand, the mirror of its Fukaya-Seidel category
is given by the derived category of coherent sheaves on the orbifold projective line. Our work allows a geometric
interpretation of the categorical root system of the latter.  In particular, the notion of a slope on the mirror can be related to the geometric slope of the corresponding straight arcs.
\end{abstract}

\maketitle

\tableofcontents

\section{Introduction}
Deep connections between singularity theory and simple Lie algebras are well-established in the ADE cases.  
Such a relation was first noticed on the level of Dynkin diagrams.
While a Coxeter-Dynkin diagram in Lie theory captures the simple roots of a semisimple Lie algebra and their Cartan-Killing form, in singularity theory it encodes a distinguished basis of vanishing cycles together with their intersection pairing.
Moreover, for ADE singularities in three variables, there is an explicit identification between the negative of the intersection form on the Milnor fiber and the Cartan–Killing form, which consequently identifies the Picard–Lefschetz transformations with reflections in the corresponding Weyl group.

Beyond simple cases, there are still similarities, as well as clear differences, between the two theories. The intersection forms on Milnor fibers do not agree with the Cartan-Killing forms of semi-simple or Kac-Moody Lie theory.  Saito introduced the notion of a generalized root system (see \cite{saitotoward}) to bridge the two theories: vanishing cycles and root systems.  Nevertheless, a general theory and a deeper underlying connection remain to be established.

In this paper, we revisit the simple elliptic singularity $x^4+y^4$, called type  \(\widetilde E_7\), and build a geometric model of a corresponding root system.
This enables us to obtain a rich explicit description of the relationship between vanishing cycles and roots.

Our geometric model  comes from a polygonal model of the Milnor fiber. 
The most important property of this construction is that vanishing cycles, and consequently roots, are represented by straight-line segments, whose pairings also can be defined combinatorially in terms of intersection numbers (see \cite{CJK} for the ADE cases).  As we will observe, a subtle distinction arises among distinguished vanishing cycles, vanishing cycles, and homology cycles of square norm 2, and we will give a complete classification of these infinite families.

On the other hand, the mirror of the stabilization $x^4+y^4+z^2$ is an orbifold sphere $\mathbb{P}^1_{4,4,2}$(see \cite{Kea15}). The derived category of coherent sheaves on $\mathbb{P}^1_{4,4,2}$ and the categorical root system on its Grothendieck group have been well-established in \cite{GL87}, \cite{LM93}, and \cite{BG12}.

We will find that real Schur roots, real roots, and roots on the mirror side correspond to distinguished vanishing cycles, even vanishing cycles, and nonzero homology classes of square norm 2 or 0 on the singularity side, respectively.

The structures of roots and vanishing cycles share a striking resemblance.
The notion of slope on the algebraic side corresponds to the geometric slope in our polygonal model, and Auslander-Reiten translation (Serre functor with a shift) or a Coxeter transformation $C$ corresponds to the monodromy with a shift. 

The latter plays a key role in obtaining our classification theorem. For example, given a straight oriented arc $\alpha$ in the polygonal model, its $k$-th prolongation is obtained by  stretching the arc $k$-times while fixing the base point. This corresponds to the algebraic sum $\alpha + C \alpha + \cdots + C^{k-1}(\alpha)$ in homology.  Prolongations yield a  succinct description of our classification theorem and its proof.

Let us give a more detailed introduction.

\subsection{Milnor lattice, monodromy group and vanishing cycles}\label{intro: backgrounds}
We briefly review classical Picard--Lefschetz theory to fix notation.
Let $f$ be an isolated hypersurface singularity.
Given a distinguished system of paths for a morsification of $f$,
we obtain a collection of vanishing cycles $(b_1,\ldots,b_\mu)$.
This collection forms an ordered basis of the Milnor lattice
$H_f \cong \mathbb{Z}^{\mu}$, the middle homology group of the Milnor fiber $M_f$.
Such an ordered basis is called a distinguished basis of vanishing cycles.

The Picard--Lefschetz transformations associated with
$b_1,\ldots,b_\mu$ (induced by generalized Dehn twists) generate the monodromy group
$\Gamma_f \subset \operatorname{Aut}(H_f)$.
The set of vanishing cycles of $f$, denoted by $\Delta_f$, is
the subset $\Gamma_f \cdot \{b_1,\ldots,b_\mu\} \subset H_f$. 
The set $\Delta_f$ is independent of the choice of a morsification and a distinguished system of paths;  see, for example, Section~3.1 of \cite{AGV2} and Section~5.8 of \cite{Ebe07}.

The singularity $f$ and its stabilization $f \boxplus z^2$ have isomorphic 
Milnor lattices and compatible distinguished bases of vanishing cycles by Gabrielov's theorem \cite{Gab73}. We  fix such an isomorphism
\begin{equation}\label{eq:st}
H_{f} \cong H_{f \boxplus z^2}
\end{equation}
and regard the set of vanishing cycles  $\Delta_{f \boxplus z^2}$ as a subset of $H_f$.
We have summarized precise conventions and properties of stabilization in  Appendix~\ref{appendix: stabilization} for the reader's convenience.

If the complex dimension of the Milnor fiber is even (resp. odd), 
the intersection form on the Milnor lattice is symmetric (resp. skew-symmetric).
This results in vastly different behavior of Picard--Lefschetz transformations and
hence vanishing cycles for $f$ and $f \boxplus z^2$.
If $\dim_{\mathbb C} M_f \equiv \epsilon \pmod 2$, then we write
$$I_f=I_f^{[\epsilon]}, \Gamma_f=\Gamma_f^{[\epsilon]}, \Delta_f=\Delta_f^{[\epsilon]}.$$

Under the identification~\eqref{eq:st}, both intersection
forms $I_f^{[0]}$ and $I_f^{[1]}$ are defined on the same lattice
$H_f$, both monodromy groups $\Gamma_f^{[0]}$ and $\Gamma_f^{[1]}$
act on $H_f$, and both $\Delta_f^{[0]}$ and $\Delta_f^{[1]}$
are subsets of $H_f$.

The braid group acts on distinguished systems of paths and hence on the
corresponding distinguished bases of vanishing cycles.
This naturally leads us to consider which individual vanishing cycles can
occur as members of distinguished bases.

\begin{defn}
A vanishing cycle $V \in \Delta_f$ is called a
\emph{distinguished vanishing cycle} if it occurs as a member of some
distinguished basis of vanishing cycles associated with a morsification of $f$.
We denote the set of distinguished vanishing cycles by
$\Delta_f^{\mathrm{dis}}$.
\end{defn}
A vanishing cycle a priori may not be distinguished because
 after Picard--Lefschetz transformations, the corresponding vanishing path may become immersed.

The set $\Delta_f^{\mathrm{dis}}$ is independent of the choice of
morsification. In fact, the set of all distinguished bases of vanishing
cycles is independent of the choices involved; see \cite[p.~36]{AGV2}
and \cite[Remark~5.3(iii)]{BH26}.
Moreover, distinguished bases are compatible with stabilization, so
$\Delta_f^{\mathrm{dis}}$ is independent of the parity of $\dim_{\mathbb C} M_f$.
Under the identification \eqref{eq:st}, we therefore have
\begin{equation}\label{eq:sing3}
\Delta_f^{\mathrm{dis}}
\subseteq
\Delta_f^{[0]} \cap \Delta_f^{[1]} \subseteq \Delta_f^{[0]}.
\end{equation}

The sets $\Delta_f^{[0]}$ and $\Delta_f^{[1]}$ have  been studied
extensively from a lattice-theoretic viewpoint.
Ebeling \cite{Ebe84,Ebe87} described $\Delta_f^{[0]}$ in terms of primitivity conditions
with respect to $I_f^{[0]}$, while related descriptions
of $\Delta_f^{[1]}$ were obtained by Wajnryb, Chmutov, and Janssen
\cite{Waj80,Chm82,Chm83,Jan83,Jan85}.
For a survey of these results and further references, see
Section~10.4 of \cite{HerLar26}.
 
\subsection{Generalized (categorical) root system}
We first recall the notion of a simply-laced generalized root system
introduced by K.~Saito, following \cite[Definition~2.1]{STW}.
(Here the term ``simply-laced'' means that the Cartan matrix is symmetric.)

Let $\mathcal{C}$ be a $\mathbb{C}$-linear triangulated category  with
a choice of a full exceptional collection.
Suppose its Grothendieck group $K_0(\mathcal{C})$ is a finite-rank free $\mathbb Z$-module, 
and has the Euler form 
$$\chi(E,F)  = \sum_k (-1)^k \dim \mathrm{Hom}(E,F[k]).$$  
Here we assume that $\mathcal{C}$ is of finite type, i.e. $\bigoplus_{i} \operatorname{Hom}(E, F[i])$ is finite-dimensional for all objects $E, F$. 
The symmetrized Euler form $I(E,F) = \chi(E,F) + \chi(F,E)$ is
called the Cartan form. 

The chosen full exceptional collection defines a \emph{simple root basis}
\[
B=\{\alpha_1,\ldots,\alpha_\mu\}\subset K_0(\mathcal{C}).
\]
The corresponding reflections
$s_\alpha(x)=x-I(x,\alpha)\alpha$ for $\alpha\in B$
generate the \emph{Weyl group} of the root lattice $K_0(\mathcal{C})$.
The orbit of simple roots under the action of the Weyl group is called 
the set of \emph{real roots}.
\[
W(B)=\langle s_{\alpha_1},\ldots,s_{\alpha_\mu}\rangle,
\qquad
\Delta^{\mathrm{re}}=W(B) \cdot B,
\]
We remark that every real root $\alpha$ satisfies $I(\alpha,\alpha)=2$.
Now, a simply-laced generalized \emph{root system} of $\mathcal{C}$ consists of
\[
\mathcal R=(K_0(\mathcal{C}),I,\Delta^{\mathrm{re}},c)
\]
where $c=s_{\alpha_1}\cdots s_{\alpha_\mu}$ is the \emph{Coxeter transformation}.
In general, the bilinear form $I(\cdot,\cdot)$ may be degenerate, and the set $\Delta^{\mathrm{re}}$ may contain infinitely many elements.

The above definition depends on the choice of an exceptional collection. 
Nonetheless, if
(i) there exists a full strongly exceptional collection, 
(ii) braidings with shifts act transitively on full exceptional collections, and 
(iii) each exceptional object belongs to a full exceptional collection, then
the resulting generalized root system becomes independent of this choice \cite[Proposition~2.10]{STW}. 

For an isolated hypersurface singularity $f$, we may apply the above
to its derived Fukaya--Seidel category $D^bFS(f)$. In particular, for a distinguished system of vanishing paths the corresponding Lagrangian  vanishing spheres $(V_1,\ldots,V_\mu)$ form a full exceptional collection in $D^bFS(f)$.
We have a natural identification
\[
K_0(D^bFS(f))\cong H_f
\]
which identifies the $K_0$-class $[V_i]$ with the vanishing cycle $b_i$. 
Then the Euler form corresponds to the transpose of the normalized 
Seifert form, and the Cartan form $I$ corresponds to $I_f^{[0]}$. 
(See Appendix~\ref{appendix: stabilization} for more explanations.)
Hence $([V_1],\ldots,[V_\mu])$ is a simple root basis, and the even Picard--Lefschetz transformation
with respect to $b_i$ corresponds to the simple reflection $s_{[V_i]}$.
Hence the real roots  $\Delta^{\mathrm{re}}$ correspond to even vanishing cycles $\Delta_f^{[0]}$.
Moreover, the compatibility with stabilization discussed in
Section~\ref{intro: backgrounds} extends to the categorical level.
Indeed, Seidel's suspension theorem
\cite[Theorem~6.4]{Sei10} yields an equivalence
\[
D^bFS(f)\simeq D^bFS(f\boxplus z^2).
\]

Unfortunately, it is not yet known that the category $D^b FS(f)$ for a general isolated hypersurface singularity $f$ satisfies
the hypotheses of \cite{STW} and the resulting generalized root system may depend on 
the choice of a full exceptional collection. On the other hand, in the case of
simple, simple elliptic, and hyperbolic singularities, 
these hypotheses can be verified via homological mirror symmetry.
For any simple singularity $f$, Seidel \cite[Proposition~3.4]{Sei01M} has shown that $D^bFS(f)$ is equivalent to the derived category of the corresponding Dynkin quiver representations. 
For a $T_{p,q,r}$ singularity $f$, Keating \cite[Theorem~7.1]{Kea15} has shown that $D^bFS(f)$ is derived equivalent to $D^b \mathrm{Coh}(\mathbb{P}^1_{p,q,r})$. 
The three assumptions of \cite{STW} are satisfied 
for the derived category of quiver representations for acyclic quivers  by Crawley-Boevey \cite{CB93} and Ringel \cite{Ringel94}, and for the derived category of coherent sheaves on weighted projective lines by Meltzer \cite{Mel95}. Hence for these singularities, we know that the resulting generalized root system is an invariant of the singularity.

Let us introduce the following subsets of $H_f$ from decategorification.
\begin{defn}
Let $H_f^{\mathrm{exc}}$ (resp. $H_f^{\mathrm{ind}}$) be the image of exceptional (resp. indecomposable) objects of $D^bFS(f)$ in the Grothendieck group $H_f$.
The set of square norm two elements $H_f(2)$ in $H_f$ is defined via the symmetrized Euler form $I$ as $$H_f(2)=\{a\in H_f \mid I (a,a)=2\}.$$
Similarly, we denote by $H_f(0)$ the set of square norm zero elements.
\end{defn}
\begin{remark}Strictly speaking, $I(\cdot,\cdot)$ may not define a norm, but we call it a square norm for convenience.
\end{remark}

Now, let us introduce (categorical) roots.
Surprisingly, the notion of roots in a generalized root system is not yet defined in general, because a priori we did not begin from a Lie algebra.
Recall that for representations of finite quivers, Kac's theorem \cite{Kac80} identifies positive roots with dimension vectors of indecomposable representations (over algebraically closed fields). 
Analogous results hold for
bounded derived categories of weighted projective lines \cite{CB10} as well.
Hence a natural candidate of a root  is the following.
\begin{defn}
A class $\alpha\in K_0(\mathcal C)$ is called a
\emph{categorical root} if  $\alpha=[E] $
for an indecomposable object $E\in\mathcal C$.
We denote the set of categorical roots by $\Delta(\mathcal C)$ or $\Delta$.
\end{defn}
This is a tentative definition of a root because it is not yet known  if all real roots are categorical roots (i.e. $\Delta^{\mathrm{re}} \subset \Delta$?).
In a work in preparation, we plan to show that this holds
at least for plane curve singularities.
Once roots are defined, roots that are not real roots will be called imaginary roots,
and the set of imaginary roots is denoted by $\Delta^{\mathrm{im}}$.

\subsection{Classification questions and a geometric model}
Now, we would like to formulate the following natural question for an isolated singularity $f$.

\begin{question}\label{q1}
Classify the following objects and find correspondences with each other.
\begin{itemize}
\item Objects in singularity theory: $\Delta_f^{\mathrm{dis}} , \Delta_f^{[0]} \cap \Delta_f^{[1]}, \Delta_f^{[0]}.$
\item Objects from decategorification: $H_f^{\mathrm{exc}}, H_f^{\mathrm{ind}}, H_f(2), H_f(0)$
\item Objects from a generalized root system of $f$: 
$\Delta$, $\Delta^{\mathrm{re}}$, $\Delta^{\mathrm{im}}$.
\end{itemize}
\end{question}

We may also consider real Schur roots and denote the set of
such roots by $\Delta^{\mathrm{re}}_{\mathrm{Schur}}$.
An object is called Schur if its endomorphism algebra is one-dimensional.
When $D^bFS(f)$ is equivalent to the bounded derived category
of a hereditary abelian category, it is known that
$\Delta^{\mathrm{re}}_{\mathrm{Schur}}=H_f^{\mathrm{exc}}$.
As discussed above, this is the case for simple singularities
and singularities of type $T_{p,q,r}$.

For a general isolated hypersurface singularity $f$, it is unclear
whether either of the sets $H_f^{\mathrm{exc}}$ and
$\Delta^{\mathrm{re}}_{\mathrm{Schur}}$ is contained in the other.
Nevertheless, every distinguished vanishing cycle is a real root
represented by the class of an exceptional object in $D^bFS(f)$,
so we have both $\Delta_f^{\mathrm{dis}} \subseteq H_f^{\mathrm{exc}}$
and $\Delta_f^{\mathrm{dis}} \subseteq \Delta_{\mathrm{Schur}}^{\mathrm{re}}$.

The following lemma summarizes some immediate consequences of the definitions introduced above.
\begin{lemma}
\begin{enumerate}
\item[\textup{(1)}] Exceptional objects are indecomposable: 
$$\Delta_f^{\mathrm{dis}} \subseteq H_f^{\mathrm{exc}} \subseteq H_f^{\mathrm{ind}} = \Delta.$$ 
\item[\textup{(2)}] Even vanishing cycles are real roots and they have square norm 2:
$$\Delta_f^{\mathrm{dis}} \subseteq \Delta_{\mathrm{Schur}}^{\mathrm{re}} 
\subseteq \Delta^{\mathrm{re}} = \Delta_f^{[0]}\subseteq H_f(2)$$
\end{enumerate}
\end{lemma}
The second property follows because even Picard-Lefschetz transformations are the same as reflections.

For simple singularities, many of them agree with each other.
\begin{thm}
Let $f$ be a simple singularity. We have
$$ \Delta_f^{\mathrm{dis}} = \Delta_f^{[0]} \cap \Delta_f^{[1]} = \Delta_f^{[0]} =
\Delta^{\mathrm{re}} = H_f(2) = \Delta =
H_f^{\mathrm{ind}} = H_f^{\mathrm{exc}} = \Delta_{\mathrm{Schur}}^{\mathrm{re}}
.$$
We have $ \Delta^{\mathrm{im}} = \emptyset, H_f(0)=\{0\}$.
\end{thm}

$\Delta_f^{\mathrm{dis}} = \Delta_f^{[0]}$ is stated and proved by Gusein-Zade \cite{GZ80}, and hence
$\Delta_f^{\mathrm{dis}} = \Delta_f^{[0]} \cap \Delta_f^{[1]} = \Delta_f^{[0]}$ follows.
The equality $\Delta^{re} = H_f(2)$ is from the classical theory of root systems (see \cite[Proposition~5.10.(a)]{KacBook} or \cite[Proposition~17.11]{CarBook}).
Moreover, $H_f(2) = \Delta$ is the consequence of Gabriel's theorem \cite{Gabriel72} together with the equivalence $D^b FS(f) \simeq D^b \mathrm{Rep}(\mathbb{C}\vec{Q})$ \cite{Sei01M}.
Then the last two equalities follow from (1) and (2) of the lemma above, respectively.

In fact, a stronger statement holds at the level of objects: every indecomposable object of $D^b FS(f) \simeq D^b \mathrm{Rep}(\mathbb{C}\vec{Q})$ is exceptional. Indeed, let $E$ be an indecomposable representation of $\vec{Q}$. BGP reflection functors send $E$ to a simple representation of a reoriented quiver and preserve endomorphism rings \cite{BGP73}, so $\operatorname{End}(E) \cong \mathbb{C}$. By Gabriel's theorem \cite{Gabriel72} and heredity, $1 = \chi(E, E) = \dim \operatorname{End}(E) - \dim \operatorname{Ext}^1(E,E)$, hence $\operatorname{Ext}^1(E,E) = 0$. Since every indecomposable object of the derived category is a shift of such $E$ by heredity, the claim follows.

\begin{thm} Let $f$ be a simple elliptic singularity of type \(\widetilde E_6\), \(\widetilde E_7\), or \(\widetilde E_8\), represented respectively by
$$\widetilde{E}_6: x^3+y^3+z^3,\;\;  \widetilde{E}_7:x^4+y^4+z^2,\;\; \widetilde{E}_8:x^6+y^3+z^2.$$
Then, we have
$\Delta_f^{\mathrm{dis}}
\subsetneq
\Delta_f^{[0]}
=
H_f(2).$
\end{thm}
Serizawa \cite{Ser01} has shown that there exists a vanishing cycle which
cannot be a member of a distinguished collection of vanishing cycles. 
Therefore the inclusion
$\Delta_f^{\mathrm{dis}}\subsetneq\Delta_f^{[0]}$ is strict.
Kluitmann \cite{Klu83} showed the equality
$\Delta_f^{[0]}=H_f(2)$.

In fact, a geometric model in which singularity theory, Floer theory, and Lie theory can all be observed has been constructed by the authors together with Jeong in the ADE case.
\begin{thm}
There exist  2-dimensional geometric models of ADE root systems.
In particular, for each type, there exists a polygonal wheel, called a Coxeter wheel, whose edges and spokes (up to equivalence) are in one-to-one correspondence with roots, and the pairing can be defined via intersection numbers.
Moreover, the Lie algebra itself can be defined geometrically.
\end{thm}
The Coxeter wheel is a small modification of a covering of a Milnor fiber $M$
and vertices of the wheel correspond to  $\partial M$. 
A line segment $\alpha$ connecting vertices of the wheel can be interpreted as
\begin{enumerate}
\item A vanishing arc in \cite{BCCJP}: its  variation image is a vanishing cycle.
\item A Lagrangian submanifold as in \cite{BCCJ}:
Euler characteristic of monodromy Floer homology equals the Seifert form.
\item A root: its direction vector agrees with a Coxeter root projection of the corresponding root system.
\end{enumerate}

Therefore, regarding Question \ref{q1}, developing the geometric model 
provides an intuitive understanding of the relations between all three of them.

\subsection{Main result 1: Geometric model}
In this paper, we develop a geometric model and answer Question \ref{q1} in the case of 
\[
f(x,y)=x^4+y^4.
\]

The situation for simple elliptic singularities is more subtle.
While Serizawa's result shows that
$\Delta_f^{\mathrm{dis}}\subsetneq\Delta_f^{[0]}$,
it does not give an explicit description of
$\Delta_f^{\mathrm{dis}}$ or $\Delta_f^{[0]}$.

We will consider the chain of inclusions
\begin{equation}\label{eq:chain}
\Delta_f^{\mathrm{dis}}
\subseteq
\Delta_f^{[0]}\cap\Delta_f^{[1]}
\subseteq
\Delta_f^{[0]}
\end{equation}
and give geometric descriptions of all the sets appearing in this chain.

First let us explain the geometric model where  roots can be represented by straight arcs.

\begin{figure}[ht]
    \centering
    \includegraphics[width=0.5\linewidth]{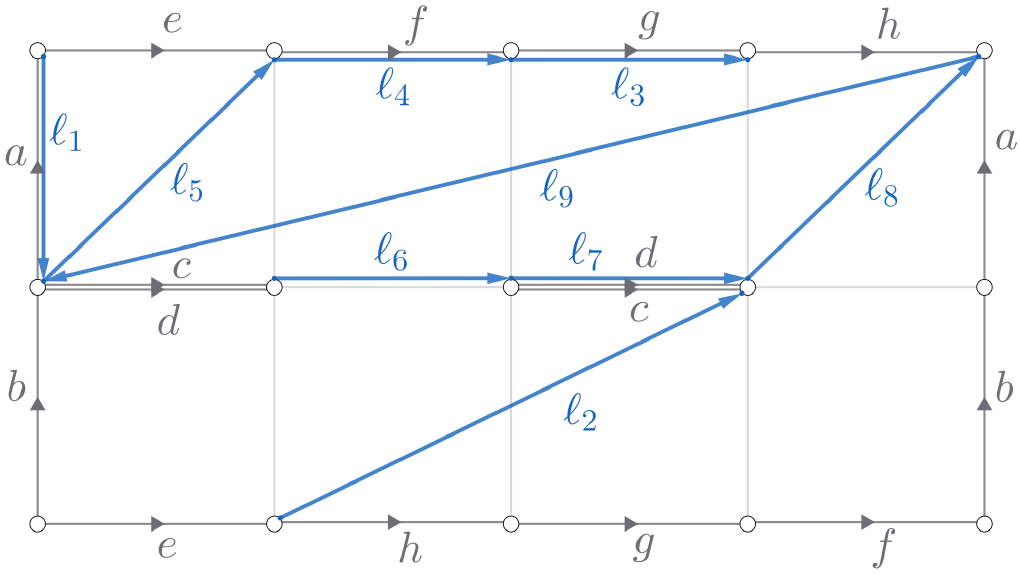}
    \caption{A polygonal model of $M$ and arcs representing a distinguished basis.}
    \label{fig:intro}
\end{figure}

\begin{thm}[Section~\ref{section: polygonal model}]
The Milnor fiber $M$ is diffeomorphic to the surface shown
in Figure~\ref{fig:intro} with indicated edge identifications.
\end{thm}
One important feature of this polygonal model is that the monodromy map
$\rho:M \to M$ of the singularity is a certain rotation of squares 
(see Section \ref{sec:mono}).
Recall that 
$$\var:H_1(M,\partial M;\Z)\rightarrow H_1(M;\Z)$$
 is the variation isomorphism, which sends $[\alpha] \mapsto [\rho'(\alpha) -\alpha]$, where \(\rho'\) is a boundary-fixing representative of the geometric monodromy.
 
The geometric root system is built on the relative homology group $H_1(M,\partial M;\Z)$
(rather than in absolute homology) so that roots are represented by arcs with boundary on $\partial M$ (see \cite{CJK}).
\begin{defn}
On $H_1(M,\partial M;\Z)$, the pairing is defined as
\[
(\alpha,\beta)
=
\var(\alpha)\bullet\beta+\var(\beta)\bullet\alpha
=
I^{[0]}_f (\var(\alpha),\var(\beta) )
\]
\end{defn}
This pairing can be computed pictorially in the polygonal model.

To describe a geometric root system, we will find good families of straight arcs.
An analogue of a Coxeter wheel would be an infinite covering of the above rectangular model. But due to several branch cuts therein, it is not easy to imagine such a covering space.
Rather, we will look at  an 8-fold quotient $N$ of the Milnor fiber, which is represented by a single square tile with opposite sides identified. $N$ is nothing but a once-punctured torus.
Imagine a universal cover of $N$, which projects onto the plane with punctures at lattice points. 

Now, straight arcs in (a universal cover of) $N$ make sense, and will play an important role. 
For example, for any pair of relatively prime integers $(a,b)$, there is an oriented straight arc between lattice points which is $(a,b)$ as a vector. 
In the Milnor fiber, this arc gives in fact 8 different arcs depending on a starting point.  
We will find that these give rise to some of the real roots, but in general, 
we need to consider its multiples (called prolongations) and families (called arcsets).

First of all, an arc is called a \emph{vanishing arc}, if  its image under $\var$ is a vanishing cycle (\cite{BCCJP}).
The usual Coxeter--Dynkin diagram of the $\widetilde E_7$ singularity
can be recovered from a collection of straight vanishing arcs in this polygonal model.

\begin{figure}[ht]
    \centering
    \includegraphics[width=0.4\linewidth]{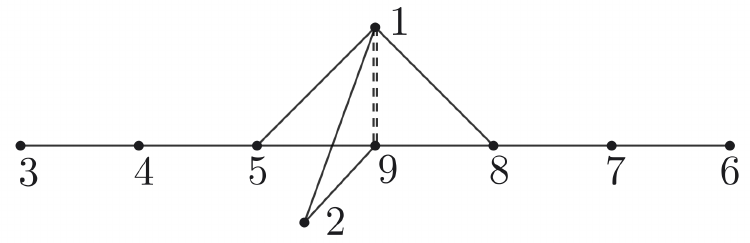}
    \caption{The Coxeter-Dynkin diagram produced by $[\ell_1],\ldots,[\ell_9]$.}
    \label{fig:dynkin}
\end{figure}

\begin{thm}
Let $\ell_1,\ldots,\ell_9$ be properly embedded arcs on $M$ as depicted in Figure~\ref{fig:intro}.
\begin{enumerate}
    \item \textup{(Section~\ref{sec: basis})} 
    The relative homology classes $[\ell_i]$ form a basis of $H_1(M,\partial M;\Z)$, and their pairings 
    $([\ell_i],[\ell_j])$ recover the Coxeter--Dynkin diagram in Figure~\ref{fig:dynkin}.
    \item \textup{(Section~\ref{sec: van and dis})}
    $(\var([\ell_1]),\ldots,\var([\ell_9]))$ is a distinguished basis of vanishing cycles.
\end{enumerate}
\end{thm}
It is well-known that the pairing is positive semi-definite with a two-dimensional radical
\cite{Gab73}. The corresponding generalized root system is called an extended affine $E_7$. 
\subsection{Main result 2: classifications}\label{intro: summary}
To avoid confusion, let us write relative homology class analogues of 
$\Delta_f^{[0]} = H_f(2), 
\Delta_f^{[0]}\cap\Delta_f^{[1]},
\Delta_f^{\mathrm{dis}}$, and the radical and roots.
\begin{defn}\label{def: main sets}
\begin{enumerate}
    \item $\Pre = \{\alpha\in H_1(M,\partial M;\Z) \mid (\alpha,\alpha) = 2 \,\}$
    \item $\Pva = \{\alpha\in \Pre \mid \var(\alpha)\text{ is an (odd) vanishing cycle}\}$
    \item $\Pdi = \{\alpha\in \Pva \mid \var(\alpha)\text{ is a distinguished vanishing cycle}\}$
     \item $\Pim = \{\alpha\in H_1(M,\partial M;\Z)  \mid (\alpha,\alpha) = 0, \alpha \ne 0 \,\}$ 
     \item $\Phi = \Pre \sqcup \Pim$.
\end{enumerate}
\end{defn}
Thus, in $H_1(M,\partial M;\Z)$ the chain of inclusions 
$\Delta_f^{\mathrm{dis}}\subseteq \Delta_f^{[0]}\cap\Delta_f^{[1]}\subseteq \Delta_f^{[0]} $
in \eqref{eq:chain} becomes 
\[
\Pdi\subseteq\Pva\subseteq\Pre.
\]

Here is our main classification theorem.
\begin{thm}\label{thm:maincl}
There exist families of (relative homology classes of) arcs $\Psi\superparen{m}$ and arcsets $\Xi\superparen{m}$ for $m \in \mathbb{N}$, such that  

\begin{eqnarray}
\Pre
&=&
\left(\textstyle\bigcup_{4\nmid m}\Psi\superparen{m}\right)
\cup
\left(\textstyle\bigcup_{2\nmid m}\Xi\superparen{m}\right) \\
\Pva
&=&
\left(\textstyle\bigcup_{4\nmid m}\Psi\superparen{m}\right)
\cup
\Xi\superparen{1} \\
\Pdi
&=&
\Psi\superparen{1}
\cup
\Psi\superparen{2}
\cup
\Psi\superparen{3}
\cup
\Xi\superparen{1}. \\
\Pim
&=&
\textstyle\bigcup_{4\mid m}\Psi\superparen{m}
=
\textstyle\bigcup_{2\mid m}\Xi\superparen{m},
\end{eqnarray}
\end{thm}
Here $\Psi^{(1)}$ is the family of straight arcs corresponding to each relatively prime $(a,b)$
for any $a,b \in \mathbb{Z}$ as explained before. $\Psi^{(m)}$ is an $m$-th prolongation of $\Psi^{(1)}$ obtained by stretching arcs $m$-times.  $\Xi^{(1)}$ is a special family of arcsets
consisting of two straight arcs, and $\Xi^{(m)}$ is its $m$-th prolongation. We will give a more precise description in the next subsection.

\begin{cor}
Both inclusions
\[
\Pdi\subsetneq\Pva\subsetneq\Pre
\]
are strict.
\end{cor}

The main theorem together with the study of the mirror categorical root system in 
\cite{BG12} explicitly answers Question 1 about classifications in three related theories.
(see Section \ref{sec: category} for a brief summary of the mirror theory and explicit correspondences).
\begin{thm} For the singularity $x^4+y^4$, we have the following explicit classifications
where $\Pdi, \Pre, \Phi,\Pim,\Pva$ are described in Theorem \ref{thm:maincl}.
\begin{itemize}
\item $\Delta_f^{\mathrm{dis}} = H_f^{\mathrm{exc}} = \Delta^{\mathrm{re}}_{\mathrm{Schur}} = \var(\Pdi)$
\item $\Delta_f^{[0]}= H_f(2)=\Delta^{\mathrm{re}}=\var(\Pre)$
\item $H_f^{\mathrm{ind}} = H_f(2) \sqcup (H_f(0) \setminus \{0\} ) = \Delta = \var(\Phi)$.
\item $H_f(0) \setminus \{0\} = \Delta^{\mathrm{im}} = \var(\Pim)$.
\item $\Delta_f^{[0]} \cap \Delta_f^{[1]} = \var(\Pva)$ is different from objects from decategorification and Lie theory.
\end{itemize}
 \end{thm}

\subsection{Methods of classification}
In order to obtain the classification, we use both $\SL_2(\Z)$ symmetry from the once-punctured torus and the deck transformation group $K$ of its covering.
\begin{thm}[Section~\ref{section: group action}]
For the Milnor fiber $M$, there is an $8$-fold covering
\[
\pi:M\longrightarrow N
\]
onto a one-holed torus $N$ with deck transformation group $K\cong Q_8$.
Moreover, there is an exact sequence
\[
1\longrightarrow K
\longrightarrow G
\longrightarrow \SL_2(\Z)
\longrightarrow1,
\qquad
G\subset\mathrm{Diff}^+(M),
\]
where the induced action on $H_1(N,\partial N;\Z)$ is the natural
$\SL_2(\Z)$-action.
\end{thm}

\begin{remark}
Upon finishing the paper, it came to our attention that the covering constructed here also appears in the study of extraordinary origamis in \cite{HS08}. An origami is a branch covering map  from a closed surface to a torus, which is unramified away from a single marked point. In this case $\mathrm{SL}_2(\mathbb{Z})$ appears as the Veech group of the particular origami.
\end{remark}

It turns out that the $G$-action is compatible with the variation operator and hence preserves
the pairing. The structure of $G$-orbits of arcs serves as a primary tool for analyzing the sets in Definition~\ref{def: main sets}.

\begin{defn}[Section~\ref{section: straight arcs and arcsets}]
\begin{enumerate}
\item
Let $\gamma$ be an embedded oriented loop on $N$ based at $\partial N$
representing a primitive homology class,
and let $L$ be a lift of $\gamma$ to $M$.
For $m\geq1$, let
\[
\gamma\superparen{m}
=
\gamma*\cdots*\gamma
\]
be the $m$-fold concatenation of $\gamma$, and let
$L\superparen{m}$ be the lift of $\gamma\superparen{m}$ whose initial
point agrees with that of $L$.
We define
\[
\Psi\superparen{m}
:=
G\cdot[L\superparen{m}].
\]
Thus $\Psi\superparen{m}$ is a single $G$-orbit consisting of the
homology classes of $m$-prolonged straight arcs.

\item
Let $\{\ell_1,\ell_2\}$ be the reference arcset consisting of the first
two arcs in Figure~\ref{fig:intro}.
Choose straight arcs \(L_1,L_2\) such that \([L_i]=[\ell_i]\) for \(i=1,2\).
We define
\[
\Xi\superparen{m}
:=
G\cdot
\bigl(
[L_1\superparen{m}]
+
[L_2\superparen{m}]
\bigr).
\]
Thus $\Xi\superparen{m}$ is a single $G$-orbit consisting of the
homology classes of $m$-prolonged arcsets.
\end{enumerate}
\end{defn}

The appearance of arcset $\Xi$ is necessary unlike ADE cases.
Recall the following geometric characterization of roots for ADE.
\begin{thm*}[{\cite[Theorem~1.8]{CJK}}]
For a two-variable simple singularity $f$, one has
\begin{align*}
H_f(2)
=
\left\{
u\in H_f
\;\middle| \right. &
\var^{-1}(u)
\text{ has an embedded connected arc representative } L\subset M \\
 & \left. \text{ such that } L\cap\rho(L)=\varnothing \right\}.
\end{align*}

\end{thm*}

In our case, the variation inverse images of distinguished vanishing cycles are not  always represented by single embedded arcs. Namely, we will find that arcsets are strictly necessary (see Proposition \ref{prop: arcset not single arc}).

We have also constructed a geometric model of the Milnor fiber
of the two-variable simple elliptic singularity $x^3+y^6$ of type
$\widetilde E_8$ and obtained an analogous classification of roots
and vanishing cycles using this model.
For reasons of length, we plan to present
these results in a separate paper.

\subsection{Organization of the paper}

The paper is organized as follows.
In Section~2, we construct the polygonal model of the
$\widetilde E_7$ Milnor fiber and describe its geometric monodromy.
In Section~3, we construct the $Q_8$-covering $M\to N$ and lift
the $\SL_2(\Z)$-action from the quotient torus $N$ to $M$.
In Section~4, we introduce straight arcs, arcsets, and their
prolongations to study the geometric root system in
$H_1(M,\partial M;\Z)$.
In Section~5, we classify all real and imaginary roots.
In Section~6, we determine which real roots correspond to vanishing
cycles and which of them occur in distinguished bases.
In Section~7, we give a categorical interpretation of our results
via homological mirror symmetry and compare our geometric root system
with the root system associated with the weighted projective line
$\mathbb P^1_{4,4,2}$.
Finally, in Appendix~A, we review the stabilization of isolated
hypersurface singularities, with particular attention to the sign
conventions for the Seifert form and Picard--Lefschetz transformations.

\subsection{Acknowledgement}
We would like to thank Atsushi Takahashi for suggesting a relation of distinguished vanishing cycles to real Schur roots.
We would like to thank Wonbo Jeong for his collaboration on our previous paper and for his interest and helpful discussions regarding this work.

AI disclosure: 
All mathematical ideas and results in this paper are from the authors not from AI.
ChatGPT was only used to review the mathematical arguments,  to improve the English
and the exposition.

\section{Geometric descriptions of \texorpdfstring{$\widetilde{E}_7$}{E7} Milnor fiber}\label{section: polygonal model}

\subsection{A polygonal model of \texorpdfstring{$\widetilde{E}_7$}{E7} Milnor fiber}
The Milnor fiber of $f$ is given by
$$ M := \{(x,y) \in \C^2 \mid x^4+y^4 = 1, \, |x|^2+|y|^2 \le R^2 \} $$
in $\C^2$ for some $R\gg 1$, and  \(M\) is a compact surface with boundary.
Since $f$ has 4 irreducible factors, $\partial M$ has 4 connected components.

Consider the projection
\(
p:M\to \mathbb C,\; p(x,y)=y.
\)
Away from the four points $y= \pm 1, \pm i$, the equation \(x^4=1-y^4\) has four distinct solutions
$x=\zeta(1-y^4)^{1/4},\quad \zeta\in \{\pm1,\pm i\}$.

\begin{figure}[ht]
    \centering
    \includegraphics[width=0.99\linewidth]{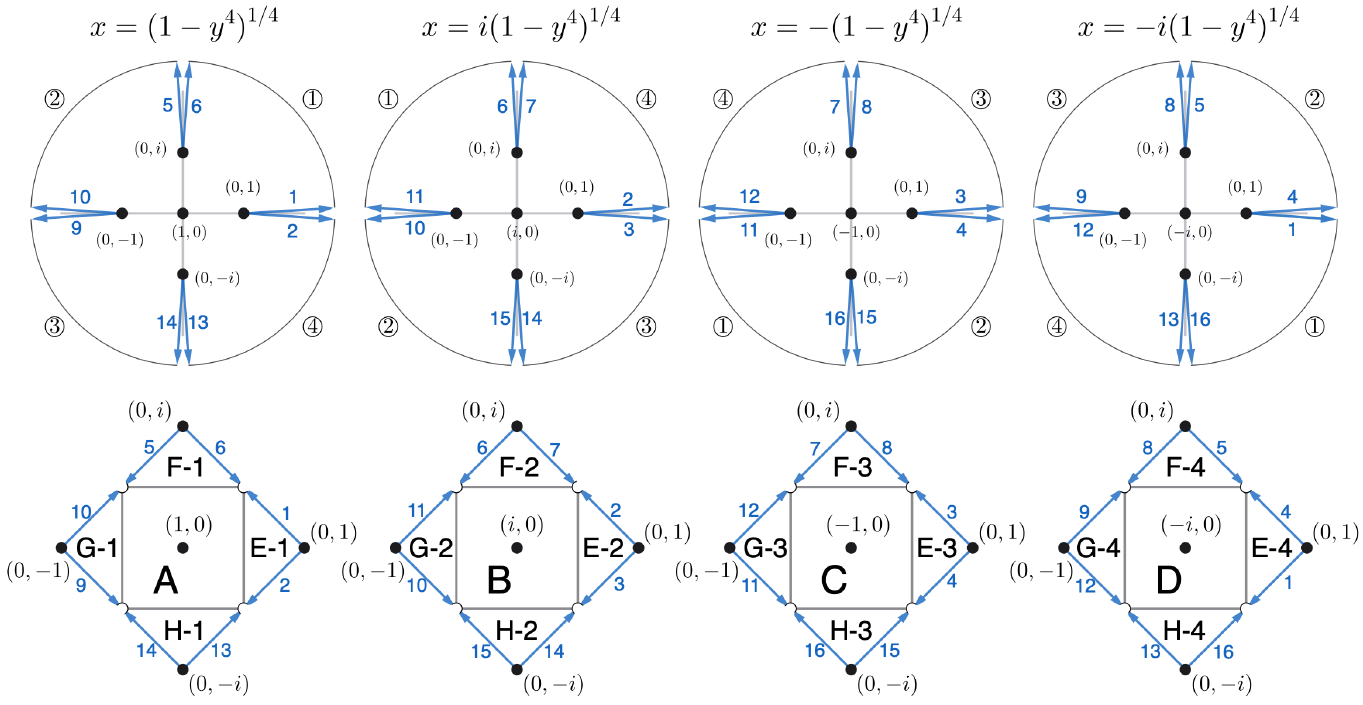}
    \caption{A polygonal model for the Milnor fiber}
    \label{fig:four-sheets}
\end{figure}

Thus \(M\) can be described as a four-sheeted branched cover of the \(y\)-plane, branched over the four points \(\{\pm1,\pm i\}\).
The top row of Figure~\ref{fig:four-sheets} gives a planar representation of the four sheets after the branch cuts are made. 
The numbered blue labels indicate how the sides of the cuts are glued together, with the arrows specifying the corresponding orientations.
The outer circle of each cut sheet represents the points satisfying
\(
|x|^2+|y|^2=R^2,
\)
which form the boundary of \(M\). 
The circled numbers, \encircle{j}, on an outer arc indicate that this arc lies on the \(j\)-th component of \(\partial M\).
 
The bottom row of Figure~\ref{fig:four-sheets} redraws these cut sheets in a polygonal form.
We keep the ramification points $(0,1),\, (0,i),\, (0,-1),\, (0,-i)$ fixed, arrange the branch cuts into outer edges of the polygonal pieces, and shrink the original outer circles (boundary of $M$) to small circles. 
The shrunk circles are placed at the midpoints of the outer edges of the corresponding polygonal pieces.
The edge labels and orientations are preserved during this process, so the lower row carries exactly the same gluing data as the upper row.

\begin{figure}[ht]
    \centering
    \includegraphics[width=0.7\linewidth]{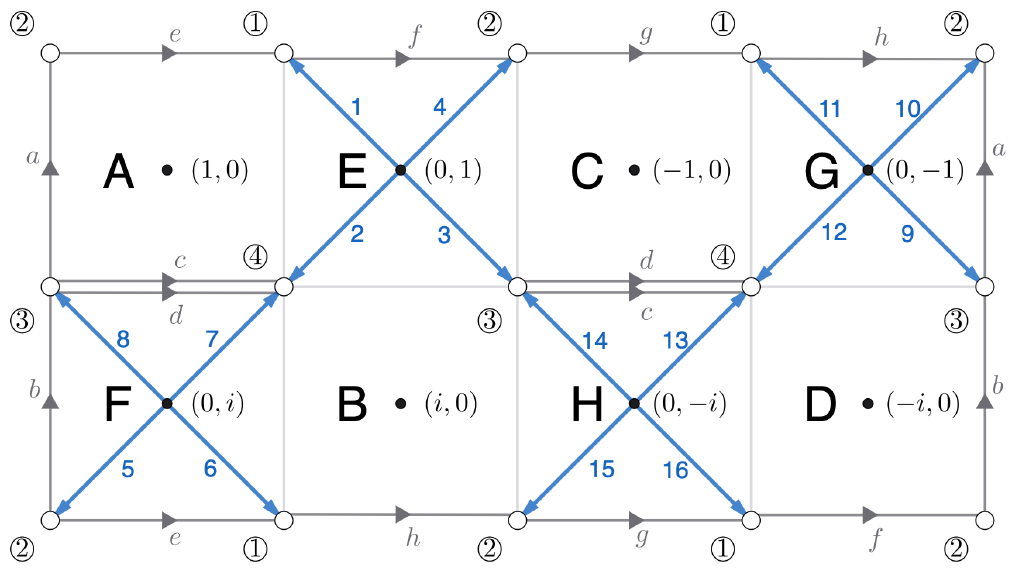}
    \caption{Rectangular model of the Milnor fiber}
    \label{fig:polygonal-model}
\end{figure}

Now we decompose the Milnor fiber into eight squares labeled by $\{A,B,C,D,E,F,G,H\}$ as shown in the bottom row of Figure~\ref{fig:four-sheets}.
The vertices of each square correspond to the boundary of $M$.
We then rearrange the eight squares as described in Figure~\ref{fig:polygonal-model}.
The lower-case letters $\{a,b,c,d,e,f,g,h\}$ indicate the edge identifications between the squares. 
The rounded numbers at the vertices of Figure~\ref{fig:polygonal-model} indicate the corresponding  boundary components of \(M\) as before.

Thus our Milnor fiber is drawn conveniently in a rectangle. Note that in the interior, there are cuts given by edges $c,d$, and we call them
branch cuts for convenience.  Also, it is instructive to compare the edge identifications with
the standard identifications that make a rectangle into a torus.
In Figure~\ref{fig:polygonal-model}, vertical sides $a,b$ of the rectangle are identified in a standard way. 
Horizontal sides $e,g$ of the rectangle are also identified in a standard way, but neither the sides labeled \(f\) nor those labeled \(h\) are opposite to each other.
One may regard that  along the sides $f,h$, there are branch cuts like that of $c,d$.

Throughout the paper, Figure~\ref{fig:polygonal-model} will serve as our basic polygonal model for the Milnor fiber of $\widetilde{E}_7$.
(For combinatorial models of general two-variable invertible singularity, we refer readers to  \cite{CCJ2}.
For the polygonal models of ADE singularities, see \cite{CJK}).

\subsection{Monodromy action on the polygonal model}\label{sec:mono}
The geometric monodromy of the Milnor fiber $M$ is given by the diffeomorphism
\[
\rho : M\to M,\qquad \rho(x,y)=\left( e^{\frac{2\pi i}{4}} x , e^{\frac{2\pi i}{4}} y \right) =(ix,iy).
\]
In terms of the four-sheeted presentation in Figure~\ref{fig:four-sheets}, the map $\rho$ rotates the $y$-plane counterclockwise by $90^\circ$. 
At the same time, the $x$-coordinate is multiplied by $i$, so each sheet is carried to the next sheet. 
Thus, in the upper-row picture of Figure~\ref{fig:four-sheets}, the monodromy rotates each piece counterclockwise by $90^\circ$ and moves it to the adjacent sheet.

In the polygonal model of Figure~\ref{fig:polygonal-model}, the geometric monodromy is thus given as follows.
It cyclically permutes
\[
A\rightarrow B\rightarrow C\rightarrow D\rightarrow A, \qquad E\rightarrow F\rightarrow G\rightarrow H\rightarrow E.
\]
Each time a square is moved to the next one in these cycles, it is rotated by $180^\circ$. 

Equivalently, one may decompose the rectangle into two larger squares, \(AEBF\) and \(CGDH\).
On each of these larger squares, the geometric monodromy is realized as a
\(180^\circ\) rotation, together with the effect of the branch cuts.
For example, \(180^\circ\) rotation of the \(AEBF\)-square sends $A$ to $B$ and $E$ to $F$. 
However, because of the branch cut,
$B$ is sent to $C$ (not $A$), and  $F$ is sent to $G$ (not $E$). 
The same rule applies to the $CGDH$-square as well.

This gives a realization of the geometric monodromy on our polygonal model.
Note that $\rho^2$ is a  horizontal translation which moves each square two steps to the right 
(or equivalently, to the left). Hence $\rho^2$ is an involution.

\section{Quaternion group action, \texorpdfstring{$\SL_2(\Z)$}{SL2(Z)} and the Milnor fiber}\label{section: group action}
The rectangular model consists of eight square tiles.
We first define an action of the quaternion group \(Q_8\) on \(M\), under which all eight tiles are identified; the quotient is a torus with one boundary component.
We then construct an extension group \(G\) of \(\mathrm{SL}_2(\Z)\) by \(Q_8\), whose action on \(M\) lifts the natural \(\mathrm{SL}_2(\Z)\)-action on the quotient torus.
This \(G\)-action will be one of the main tools for studying the root system.

\subsection{Quaternion group action}
Recall that the quaternion group $Q_8$ is the group of order 8, given by the unit quaternions
$$\{\mathbf{1},\mathbf{i},\mathbf{j},\mathbf{k},-\mathbf{1},-\mathbf{i},-\mathbf{j},-\mathbf{k}\}.$$
We shall use the equivalent two-generator presentation
\[
Q_8
=
\left\langle
\mathbf{i},\mathbf{j}
\ \middle|\
\mathbf{i}^2=\mathbf{j}^2=(\mathbf{i}\mathbf{j})^2,\ 
\mathbf{i}^4=\mathbf{1}
\right\rangle,
\qquad
\text{where \(\mathbf{i}\mathbf{j}=\mathbf{k}\,\) and $\,\mathbf{i}^2=-\mathbf{1}$.}
\]
In the rectangular model, the two generators of \(Q_8\)-action will be realized by horizontal and vertical motions of the square tiles. 
These motions identify all eight square tiles.
\begin{defn}
Define two diffeomorphisms \(h,v:M\to M\) by
\begin{align*}
    h : (x,y)\;\mapsto\;( -y , x) \qquad,\qquad v: (x,y) \;\mapsto\; (iy,ix).
\end{align*}
\end{defn}
Both maps preserve the equation \(x^4+y^4=1\) and the condition \(|x|^2+|y|^2\le R^2\), and hence define diffeomorphisms of \(M\).
Moreover, both $h$ and $v$ are orientation-preserving, since they are restrictions of complex linear isomorphisms of $\C^2$.

In the polygonal model of Figure~\ref{fig:polygonal-model}, the map \(h\) is realized as a horizontal motion: it moves each square in the upper row one step to the right, and each square in the lower row one step to the left. 
Namely, $h$ cyclically permutes the squares by
\[
A\rightarrow E\rightarrow C \rightarrow G \rightarrow A \quad,\quad F\rightarrow D \rightarrow H \rightarrow B \rightarrow F
\]
without rotations.

The map \(v\) is realized as a vertical motion along the edge identifications: it moves the squares in the odd-numbered columns one step upward and the squares in the even-numbered columns one step downward. 
Here, moving a square upward or downward means moving it to the square adjacent to it along the corresponding identified edge. 
For example, moving the square \(F\) upward means moving it to the square \(C\), which is adjacent to \(F\) along the edge labeled \(d\), rather than to the square \(A\). 
One checks that  $v$ cyclically permutes the squares by
\[
A\rightarrow F \rightarrow C \rightarrow H \rightarrow A \quad,\quad E \rightarrow B \rightarrow G \rightarrow D \rightarrow E
\]
without rotations.
 \begin{thm}
Let \(K\) be the subgroup of \(\operatorname{Diff}^+(M)\) generated by \(h\) and \(v\). 
Then,  \(K\) is isomorphic to the quaternion group \(Q_8\). Namely, we have
\[
K = \langle h,v \mid h^2=v^2=(hv)^2, h^4=1\rangle.
\]
\end{thm}
\begin{proof}
A direct computation gives
\(h^2(x,y)=v^2(x,y)=(h\circ v)^2(x,y)=(-x,-y)=\rho^2(x,y)\),
where \(\rho(x,y)=(ix,iy)\) is the geometric monodromy.
Since \(\rho^4=1\), we have \(h^2=v^2=(hv)^2\) and \(h^4=1\).
These relations imply \(vh=h^{-1}v\), so every element of \(K\) is of the form \(h^n\) or \(h^n v\), \(0\leq n\leq 3\).
Since \(h\) has order \(4\) and \(v\notin\langle h\rangle\), these eight elements are distinct.
Hence \(K\cong Q_8\).
\end{proof}

Note that we have $h^2=v^2=(hv)^2=\rho^2$, but neither \(\rho\) nor \(\rho^3\) belongs to \(K\). 

\begin{defn}
The action of \(K\) on \(M\) is free.
We denote the quotient $M/K$ by $N$.  
Then \(N\) is a torus with one boundary component.
The quotient map
\(
\pi:M\to N
\)
is an \(8\)-fold covering map.
\end{defn}
Indeed, under the action of \(K=\langle h,v\rangle\), the eight squares
\(A,B,C,D,E,F,G,H\) in Figure~\ref{fig:polygonal-model} are identified with one another.
The resulting edge identifications on the quotient give the standard side identifications of a torus.
Moreover, the vertices of the square, which come from the boundary arcs of \(M\), are identified to form a single boundary component.
Therefore \(N\) is a torus with one boundary component.

\subsection{Lifting \texorpdfstring{$\SL_2(\Z)$}{SL2(Z)}-action on $N$ to diffeomorphisms of \texorpdfstring{$\widetilde{E}_7$}{E7} Milnor fiber}

The quotient \(N=M/K\) is a torus with one boundary component, and hence \(H_1(N,\partial N;\Z)\cong \Z^2\).
We consider the standard action of
\[
\mathrm{SL}_2(\Z)
=
\operatorname{Aut}^+\bigl(H_1(N,\partial N;\Z)\bigr)
\]
on this relative homology lattice.
The goal of this subsection is to realize this action geometrically from the Milnor fiber \(M\).
We construct a group of diffeomorphisms of \(M\) whose quotient by the deck transformation group \(K\) induces the above \(\mathrm{SL}_2(\Z)\)-action on \(H_1(N,\partial N;\Z)\).

\begin{thm}\label{thm: G extension}
There exists a subgroup \(G\subset \operatorname{Diff}^+(M)\) containing \(K\) as a normal subgroup such that
\begin{equation}\label{eq:SLEX}
1\longrightarrow K\longrightarrow G\longrightarrow \mathrm{SL}_2(\Z)\longrightarrow 1
\end{equation}
is exact.
\end{thm}

Recall the standard presentation
\[
\SL_2(\Z)=\langle S,T\mid S^2=(ST)^3,\ S^4=\id\rangle,
\]
where
\[
S=\begin{psmallmatrix}0&-1\\ 1&0\end{psmallmatrix},
\qquad
T=\begin{psmallmatrix}1&1\\ 0&1\end{psmallmatrix}.
\]
Equivalently, setting \(s:=S^{-1}\) and \(t:=(ST)^{-1}\), we shall use the presentation
\begin{equation}\label{eq:SL}
\SL_2(\Z)
=
\langle s,t\mid s^2=t^3,\ s^4=\id\rangle .
\end{equation}
Here \(s\) is the clockwise \(90^\circ\) rotation, and \(t\) is obtained by applying  \(s\) and then a horizontal shear.

To prove Theorem~\ref{thm: G extension}, we construct diffeomorphisms
\(\sigma,\tau\in\operatorname{Diff}^+(M)\) satisfying
\(\sigma^2=\tau^3=\rho\).
Then \(\sigma^4=\rho^2\in K\), so \(\sigma\) has order \(4\) in the quotient by \(K\).
The desired group is
\[
G:=\langle h,v,\sigma,\tau\rangle\subset \operatorname{Diff}^+(M).
\]
We will show that the images of \(\sigma\) and \(\tau\) in \(G/K\) correspond to
\(s\) and \(t\), respectively.

\begin{figure}
    \centering
    \includegraphics[width=1\linewidth]{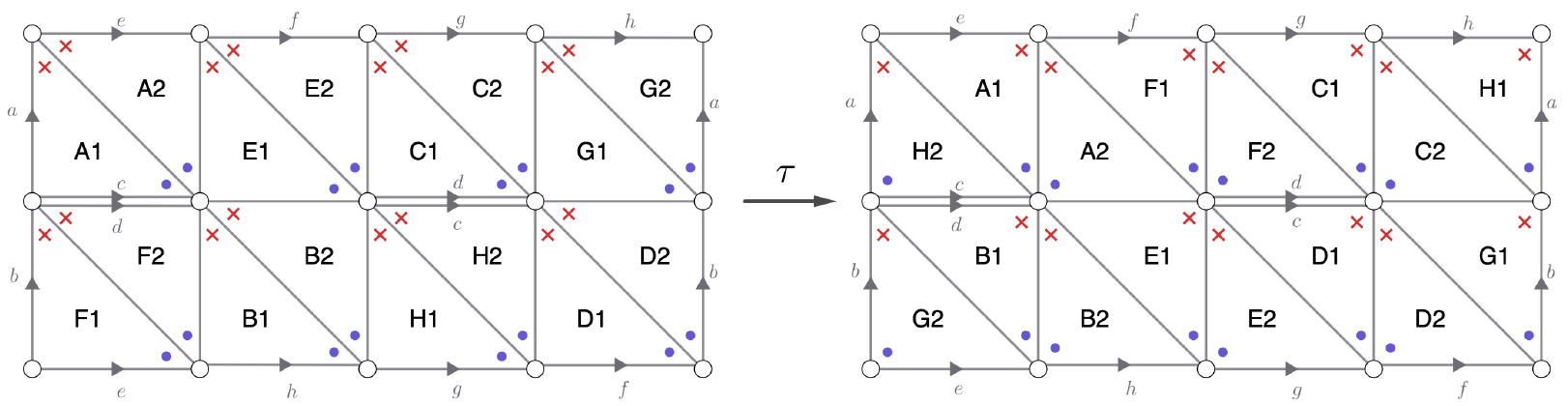}
    \caption{ $\tau$-action on the Milnor fiber}
    \label{fig:tau}
\end{figure}

We first define \(\sigma\).
Recall that $\rho$ is a $180^\circ$ rotation in two big squares (incorporating branch cuts) as explained in Section \ref{sec:mono}.
Hence its `square root' $\sigma$ can be taken as a $90^\circ$ rotation (like $s$ above) in two big squares of the rectangular model. 
In fact, $\sigma:M \rightarrow M$ can be algebraically defined by
\[
\sigma(x,y) \, = \, (iy,x).
\]
Hence $\sigma^2=\rho$. One can check that in Figure~\ref{fig:polygonal-model}, the map $\sigma$ is realized by rotating the squares clockwise by $90^\circ$ as explained. It cyclically permutes the squares by $90^\circ$ rotation as follows:
\[
A\rightarrow E\rightarrow B\rightarrow F\rightarrow C\rightarrow G\rightarrow D\rightarrow H\rightarrow A.
\]

We now define \(\tau\in\operatorname{Diff}^+(M)\) with \(\tau^3=\rho\).
We will define it directly using the polygonal model without an algebraic formula.  
Recall that the generator \(t\in\SL_2(\Z)\) is a composition of $90^\circ$ rotation and the horizontal shear.
Inspired by this, we define $\tau$ as follows. We first subdivide each square in Figure~\ref{fig:polygonal-model} into two triangles by drawing a diagonal and obtain Figure~\ref{fig:tau}. 
We denote the two triangular pieces of a square \(X\) by \(X1\) and \(X2\). 
The diffeomorphism \(\tau\) is then defined piecewise linearly by sending each triangular piece on the left-hand side of Figure~\ref{fig:tau} to the corresponding triangular piece on the right-hand side. 
These affine maps have the same linear part and respect the edge identifications, 
and thus define an orientation-preserving diffeomorphism of $M$.

The same figure shows that \(\tau^3\) agrees with the geometric monodromy \(\rho\).
For instance,
\[
\tau^3(A_1)=\tau^2(A_2)=\tau(E_1)=B_2=\rho(A_1).
\]
Thus \(\tau\) may be regarded as a cubic root of the geometric monodromy.

The diffeomorphisms \(\sigma\) and \(\tau\) are compatible with the covering structure in the following sense. 
\begin{lemma}
$K$ is a normal subgroup of $G$.
\end{lemma}
\begin{proof}
A direct computation gives
\[
\sigma h\sigma^{-1}=v,\qquad
\sigma v\sigma^{-1}=h,\qquad
\tau h\tau^{-1}=vh,\qquad
\tau v\tau^{-1}=h.
\]
Thus both \(\sigma\) and \(\tau\) preserve \(K=\langle h,v\rangle\) under conjugation, and hence \(K\vartriangleleft G\).
\end{proof}

It remains to identify the quotient \(G/K\) with \(\SL_2(\Z)\). Let \(\Gamma:=G/K\).
Since \(K\triangleleft G\), the action of \(G\) on \(M\) descends to an action of
\(\Gamma\) on \(N=M/K\).
Thus we obtain a homomorphism
\[
    \Gamma\longrightarrow \operatorname{Aut}^+\bigl(H_1(N,\partial N;\Z)\bigr).
\]

\begin{prop}\label{prop: lift SL2Z action}
The above homomorphism is an isomorphism. In particular,
\[
\Gamma
\cong
\operatorname{Aut}^+\bigl(H_1(N,\partial N;\Z)\bigr)
\cong
\SL_2(\Z).
\]
\end{prop}

\begin{proof}
Let $H:=\langle \sigma,\tau \rangle$ be the subgroup of $G$ generated by $\sigma$ and $\tau$.
Since $G=HK$, we have $\Gamma = HK/K \cong H/(H\cap K)$.
Thus, to identify \(\Gamma\), it suffices to understand the action induced by the subgroup \(H\) on the quotient surface \(N\).
Each element of \(H\) descends to a diffeomorphism of \(N\), and hence acts on \(H_1(N,\partial N;\mathbb Z) \).
This gives a homomorphism
\[
\psi:H\longrightarrow
\operatorname{Aut}^+\bigl(H_1(N,\partial N;\mathbb Z)\bigr)
\cong
\mathrm{SL}_2(\mathbb Z).
\]
We will show that \(\psi\) is surjective and that $\ker \psi = H \cap K$.

We first prove surjectivity. 
The quotient surface \(N\) is represented by a single square obtained from the polygonal model in Figure~\ref{fig:polygonal-model}.
Let $e_1= \begin{psmallmatrix} 1\\0 \end{psmallmatrix}$, $ e_2= \begin{psmallmatrix} 0\\1 \end{psmallmatrix} $ be the standard basis of \(H_1(N,\partial N;\mathbb Z) \cong \Z^2\), where \(e_1\) is represented by the horizontal arc and \(e_2\) by the vertical arc.
From the definitions of \(\sigma\) and \(\tau\) on the polygonal model, their
induced actions are
\[
\psi(\sigma)=
\begin{psmallmatrix}
0&1\\
-1&0
\end{psmallmatrix},
\qquad
\psi(\tau)=
\begin{psmallmatrix}
1&1\\
-1&0
\end{psmallmatrix}.
\]
These are exactly the generators \(s,t \in \SL_2(\Z)\) denoted in \eqref{eq:SL}.
Therefore \(\psi\) is surjective.

We now prove that $\ker \psi = H \cap K$. For this purpose, define a group
\[
\widetilde{\SL}_2(\Z) = \langle \Tilde{s},\Tilde{t} \mid \Tilde{s}^2 = \Tilde{t}^3 , \Tilde{s}^8=\id \rangle.
\]
\begin{lemma}\label{lem:tildeSL2}
The homomorphism $\widetilde{\SL}_2(\Z) \to \SL_2(\Z)$ sending $\Tilde{s} \to s, \Tilde{t} \to t$ is surjective and
its kernel is \( \{\mathrm{id},\Tilde{s}^{4}\} \).
\end{lemma}
\begin{proof}
From the relation $ \Tilde{s}^2 = \Tilde{t}^3$ we have $ \Tilde{s}^4 = \Tilde{t}^6$, and hence \(\Tilde{s}^{4}\) commutes with both \(\Tilde{s}\) and \(\Tilde{t}\).
Hence,  \( \{\mathrm{id},\Tilde{s}^{4}\} \) is a normal subgroup of $\widetilde{\SL}_2(\Z)$, and the quotient by this subgroup is precisely \(\SL_2(\Z)\).
\end{proof}
Define a surjective homomorphism $\phi: \widetilde{\SL}_2(\Z) \to H$, by $\phi(\Tilde{s})=\sigma, \phi(\Tilde{t})=\tau$. 
This is well-defined because \(\sigma^2=\tau^3=\rho\) and \(\sigma^8=\id\).
By construction, the following diagram commutes:
$$
\begin{tikzcd}
H  \arrow[rd,"\psi"']  & \arrow[l, "\phi"'] \widetilde{\SL}_2(\Z) \arrow[d,"\psi \circ \phi"] \\
& \SL_2(\Z)
\end{tikzcd}
$$
Here \(\psi\circ\phi\) is the homomorphism considered in Lemma~\ref{lem:tildeSL2}.

We first observe that $\phi$ is an isomorphism.
Indeed, the kernel of $\phi$ is a subgroup of $\ker \psi \circ \phi = \{\mathrm{id},\Tilde{s}^{4}\}$, but $\phi (\Tilde{s}^{4}) = \rho^2$ does not vanish in $H$.
Thus, $\phi$ is injective, and it provides an isomorphism $ \widetilde{\SL}_2(\Z) \cong H$.
Hence $\ker \psi=\{\mathrm{id},\rho^2\} \subseteq H$.

Finally, we compare this subgroup with \(H\cap K\).
Since every element of \(K\) is a deck transformation of the covering \(\pi: M\rightarrow N\), it acts trivially on the quotient surface \(N\). Hence $ H\cap K\subseteq \ker\psi $.
Conversely, we have \(\rho^2=\sigma^4\in H\) and \(\rho^2=h^2\in K\), so
\(\ker\psi=\{\id,\rho^2\}\subseteq H\cap K\). 
Therefore it follows that $\ker\psi=H\cap K$.
\end{proof}

\begin{remark}
The automorphism group
$\operatorname{Aut}(H_f,L_f)$
of a Milnor lattice \(H_f\) with Seifert form \(L_f\) has been studied
in relation to monodromy groups in \cite{Her11,GauHer17,GauHer18}. In
particular, for simple elliptic singularities, the action of \(\,\operatorname{Aut}(H_f,L_f)\)
on the rank-two radical of the even intersection form gives a natural surjective
homomorphism to \(\mathrm{SL}_2(\mathbb Z)\), with finite kernel; see \cite{GauHer17}.

Our construction gives a geometric counterpart of this structure. The
\(\mathrm{SL}_2(\mathbb Z)\)-action is obtained not from the radical, but from
the explicit covering \(\pi:M\to N\) and the topology of the one-holed torus
\(N\). This viewpoint will later be related to the radical; see Section~\ref{sec: im roots}.
\end{remark}

\section{The geometric root system of \texorpdfstring{$\widetilde{E}_7$}{E7} Singularity}\label{section: straight arcs and arcsets}
The goal of this section is to describe \(\Phi\), \(\Pre\), and \(\Pim\) (see Definition~\ref{def: main sets}) geometrically in the
rectangular model of Figure~\ref{fig:polygonal-model}.
Using the covering \(\pi:M\to N\) and the \(G\)-action constructed in
Section~\ref{section: group action}, we organize them into explicit
\(G\)-orbits represented by straight arcs and arcsets.
Recall that the symmetric pairing on \(H_1(M,\partial M;\Z)\) is defined as
$(\alpha,\beta)
=
\var(\alpha)\bullet\beta+\var(\beta)\bullet\alpha.
$

\subsection{The pairing and the $G$-action}
We first show that the $G$-action preserves the pairing $(\cdot,\cdot)$, and hence
sends roots to roots. This allows us to analyze the root system by decomposing it into the $G$-orbits.

\begin{lemma}\label{lem: invariance under G}
Let $g \in G$. Then
\begin{itemize}
    \item [(i)] $g \circ \rho = \rho \circ g$,
    \item [(ii)] $g_* \circ \var = \var \circ  g_*$, and
    \item [(iii)] $(g_*\alpha,g_*\beta) = (\alpha,\beta)$ for every $\alpha,\beta \in H_1(M,\partial M;\Z)$.
\end{itemize}
By (iii), in particular, if $\alpha$ is in $\Pre$ or $\Pim$, then $g_* \alpha$ is also in $\Pre$ or $\Pim$, respectively.
\end{lemma}
\begin{proof}
    \begin{itemize}
        \item [(i)] 
        It suffices to show that the generators $h,v,\sigma,\tau$ of $G$ commute with $\rho$.
        The diffeomorphisms $h$ and $v$ commute with $\rho$, since they are restrictions of some linear transformations on $\C^2$ and $\rho$ is a scalar multiplication on $\C^2$.
        In addition, $\sigma$ and $\tau$ commute with $\rho$, since $\sigma^2 = \rho$ and $\tau^3 = \rho$.
        \item [(ii)]    
        Recall that
        \[
            \var(\alpha)=[\rho'(\alpha)-\alpha]\in H_1(M;\Z),
        \]
        where \(\rho':M\to M\) is a boundary-fixing representative of the geometric monodromy.
        The map \(\rho'\) is obtained from \(\rho\) by a boundary untwist.
        For an arc representative of \(\alpha\) with endpoints \(x_0,x_1\), this untwist is represented by boundary arcs
        \(\delta_{i,\alpha}\) joining \(x_i\) to \(\rho(x_i)\) along \(\partial M\).
        In the polygonal model, these arcs appear as half-circles on the small boundary circles around the vertices, and one checks on the generators of \(G\) that they can be chosen \(G\)-equivariantly:
        \(
            g(\delta_{i,\alpha})=\delta_{i,g(\alpha)}.
        \)
        Thus \(\rho'(g(\alpha))\) is isotopic to \(g(\rho'(\alpha))\), and hence
        \[
        \var(g_*\alpha) = [\rho'(g(\alpha)) - g(\alpha)] = [g(\rho'(\alpha)) - g(\alpha)] = g_*\var(\alpha).
        \]
        \item [(iii)]
        It immediately follows from (ii) together with the fact that the diffeomorphism $g \in G$ is orientation-preserving.
        Indeed, the generators $h,v,\sigma,\tau$ of $G$ are constructed to be orientation-preserving.
        \qedhere
    \end{itemize}
\end{proof}

\begin{figure}[ht]
    \centering
    \includegraphics[width=0.5\linewidth]{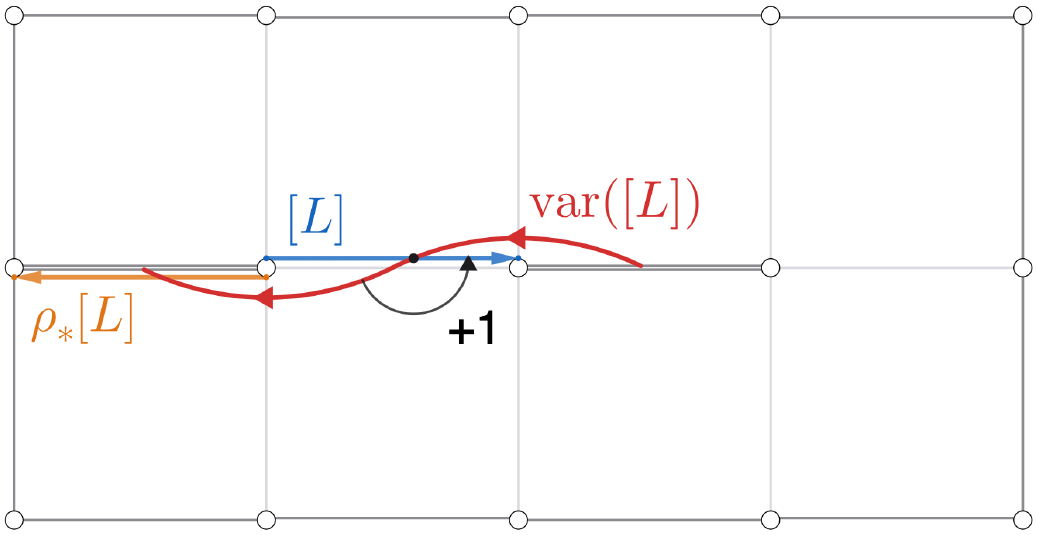}
    \caption{Computation of the pairing}
    \label{fig:var for reference arc}
\end{figure}

Next, we illustrate how to compute the pairing in the rectangular model.
From the description of the geometric monodromy \(\rho\), one can draw the variation image of a given arc.
For example, Figure~\ref{fig:var for reference arc} shows the computation
\(\var([L])\bullet L=1\). Hence
\begin{equation}\label{ll2}
([L],[L])=2.
\end{equation}

The following classical lemma is also helpful in computations.
\begin{lemma}[\cite{Ebe07}, Proposition~5.1(ii)]\label{lem:paircom} 
For two arcs \(L_1\) and \(L_2\), we have
\begin{align*}
    \var([L_2])\bullet [L_1] = \var([L_1]) \bullet (\rho_* [L_2]).
\end{align*}
In particular,
\(
    ([L_1],[L_2]) = \var([L_1]) \bullet ([L_2]+\rho_* [L_2]).
\)
\end{lemma}

\subsection{Straight arcs as real roots}
We begin with the simplest type of geometric roots, namely those represented by straight arcs.

Choose two relatively prime integers \(a,b\). 
Consider the tiling of \(\mathbb{R}^2\) by copies of the rectangular model of the Milnor fiber; see Figure~\ref{fig:polygonal-model}.
This covering may be viewed as \(\mathbb{R}^2\setminus\mathbb{Z}^2\), with branch cuts between neighboring punctures.
Starting from a puncture, travel in the direction \((a,b)\) until another puncture is reached.
We call such trajectories \emph{straight arcs}.
The simplest examples, namely those contained in a single rectangular tile, are shown in Figure~\ref{fig: dist basis}.

Such a trajectory is a straight line segment unless it crosses branch cuts; in that case, it becomes a union of line segments with the same direction \((a,b)\), continued across the cuts.
In either case, it defines a relative homology class.
For each primitive direction \((a,b)\), there are \(8\) such classes, depending on the starting puncture; see Proposition~\ref{prop: count straight arcs}.

We now give a \(G\)-invariant formulation of the same notion.
Since every primitive vector \((a,b)\in\Z^2\) can be sent to \((1,0)\) by an element of \(\SL_2(\Z)\), and since the \(\SL_2(\Z)\)-action on \(N\) lifts to the \(G\)-action on \(M\), it is enough to define straight arcs as \(G\)-translates of a reference \((1,0)\)-arc.

\begin{figure}[ht]
    \centering
    \includegraphics[width=1\linewidth]{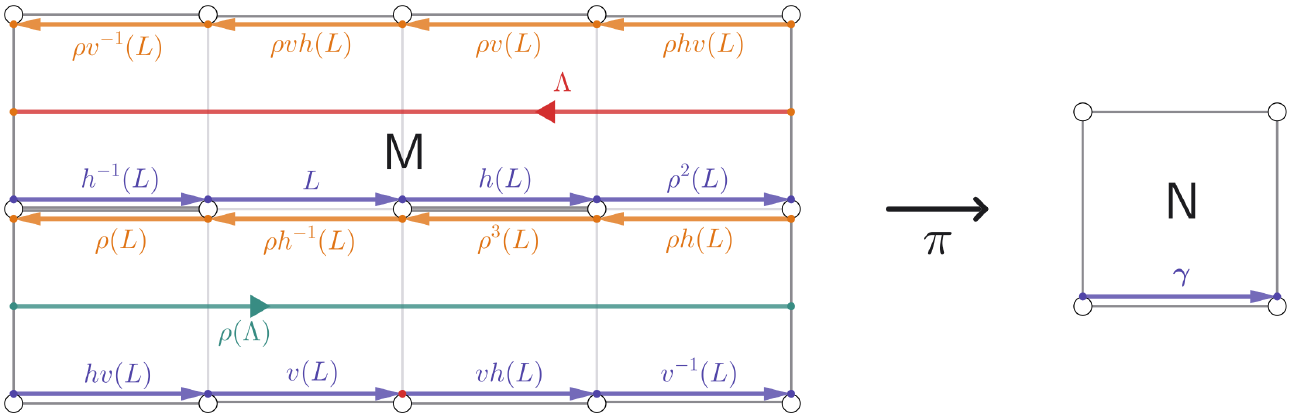}
    \caption{Lifts of \(\gamma\) and its monodromy images}
    \label{fig:straight lines}
\end{figure}

\begin{defn}\label{def:straight arcs}
Let \(\gamma:[0,1]\to N\) be the embedded oriented loop shown as the blue curve in Figure~\ref{fig:straight lines}, based at \(\partial N\), and choose a lift \(L\) of \(\gamma\) to \(M\).
We fix this lift \(L\) once and for all.
All lifts of \(\gamma\) are of the form \(k(L)\), \(k\in K\); see the blue arcs in Figure~\ref{fig:straight lines}.

An oriented arc \(\ell\) on \(M\) is called a straight arc if \(\ell=g(L)\) for some \(g\in G\).
We denote by \(\Psi\superparen{1}\) the set of homology classes of straight arcs in \(H_1(M,\partial M;\Z)\).
Equivalently,
\[
    \Psi\superparen{1}=G\cdot [L].
\]
\end{defn}

This \(G\)-orbit definition indeed agrees with the slope description above.
Let
\[
    W:=\{(a,b)\in H_1(N,\partial N;\Z)\cong\Z^2 \mid \gcd(a,b)=1\} = \SL_2(\Z)\cdot [\gamma]
\]
be the set of primitive relative homology classes on \(N\).

\begin{lemma}\label{lem:straight arcs project to primitive classes}
We have
\[
    \pi_*\bigl(\Psi\superparen{1}\bigr)=W.
\]
\end{lemma}

\begin{proof}
By Proposition~\ref{prop: lift SL2Z action}, the \(G\)-action on \(M\) lifts the
\(\SL_2(\Z)\)-action on \(N\). Hence
\begin{equation*}
    \pi_*\bigl(\Psi\superparen{1}\bigr)
    =
    \pi_*\bigl(G\cdot[L]\bigr)
    =
    \SL_2(\Z)\cdot [\gamma]
    =
    W. \qedhere
\end{equation*}
\end{proof}

As an immediate consequence of the \(G\)-invariance of the pairing, every straight arc gives a real root.
\begin{prop}\label{prp: straight arcs are real roots}
For every \(\alpha\in\Psi\superparen{1}\), we have \((\alpha,\alpha)=2\).
Hence \(\Psi\superparen{1}\subseteq \Pre\).
\end{prop}

\begin{proof}
Since \(\Psi\superparen{1}=G\cdot[L]\), this follows from
Lemma~\ref{lem: invariance under G} and the identity \(([L],[L])=2\) from \eqref{ll2}.
\end{proof}

Although \(\Psi\superparen{1}\) is infinite, we can count the classes lying over each primitive class on \(N\).
Fix \(w\in W\).
The next proposition shows that the fiber
\[
    \{\alpha\in\Psi\superparen{1}\mid \pi_*\alpha=w\} = \pi^{-1}_*(w)\cap \Psi\superparen{1}
\]
has exactly \(8\) elements.

\begin{lemma}
    $\pi^{-1}_*(e_1)\cap \Psi\superparen{1} = K \cdot [L] = \{[k(L)] \in H_1(M,\partial M;\Z) \mid k \in K \}$
\end{lemma}
\begin{proof}
Let $\alpha = g_*[L] \in \Psi\superparen{1}$ with $\pi_*(\alpha) = e_1$, and let
$\bar g \in \mathrm{SL}_2(\mathbb Z)$ be the image of $g$. Every element of $G$ acts on
the polygonal model by an affine map whose linear part is its image in
$\mathrm{SL}_2(\mathbb Z)$ ($h,v$ are translations, $\sigma$ is the rotation by $90^\circ$,
and $\tau$ is affine with linear part $t$ on each triangle). Hence $g(L)$ is a straight line
segment of unit length starting at a vertex, in the direction
$\bar g e_1 = \pi_*(g_*[L]) = e_1$. Thus $g(L)$ is a lift of $\gamma$, i.e.
$g(L) = k(L)$ for some $k \in K$.
\end{proof}

\begin{prop}\label{prop: count straight arcs}
    $K=Q_8$ acts freely and transitively on $\pi^{-1}_*(w)\cap \Psi\superparen{1}$, and hence $|\pi^{-1}_*(w)\cap \Psi\superparen{1}| = 8$.
\end{prop}
\begin{proof}
    We first prove the proposition for the case $w = e_1$.
    We can easily see that $\pi^{-1}_*(e_1)\cap \Psi\superparen{1} = K \cdot [L] = \{[k(L)] \in H_1(M,\partial M;\Z) \mid k \in K \}$, since $\pi_*(\alpha) \ne e_1$ for every $\alpha \in \Psi\superparen{1} \setminus (K \cdot [L])$.
    The set $\{k(L) \mid k \in K \}$ consists of $8$ distinct arcs, but we need to check whether the set $\{[k(L)] \mid k \in K\}$ of their homology classes also contains $8$ elements.
    To prove this, it suffices to show that $k_*[L] \ne [L]$ for every $k \in K\setminus\{\id\}$, 
  or show that $([L],k_*[L]) \ne 2$ for every $k \in K \setminus \{\id\}$ since  $([L],[L])=2$.
  
    The series of pairings $([L],k_*[L])$, $k\in K$, can be readily calculated by Lemma \ref{lem:paircom}
\begin{lemma}\label{lem: computation}
    (i) $\; ([L],h_*[L]) = ([L],h^{-1}_*[L]) = -1$, and (ii)$\; ([L],k_*[L]) = 0 \;\;\text{ for } k\in K \setminus\{\id,h,h^{-1}\}$.
\end{lemma}

    We describe the example of calculation for the cases $k=h$ and $k=v$. (See Figure \ref{fig:straight lines} for the arcs $k(L),k \in K$.)
    For $k=h$, we can see that the representing curve for $\var([L])$ in Figure \ref{fig:var for reference arc} intersects the arc $h(L)$ once and does not intersect $\rho(h(L))$, and the sign of the intersection between them is -1.
    For $k=v$, the curve for $\var([L])$ intersects neither $v(L)$ nor $\rho(v(L))$.
    The calculation for the other $k \in K$ proceeds in the same manner.
    Therefore, we proved that the action of $K$ on $\pi^{-1}_*(e_1)\cap \Psi\superparen{1}$ is free and transitive.

    We now prove it for general $w$.
    Fix a primitive element $w \in H_1(N,\partial N;\Z)$ and choose a straight arc $\ell$ such that $\pi_*[\ell]=w$.
    Again, we have $\pi^{-1}_*(w)\cap \Psi\superparen{1} = K \cdot [\ell]$, and we need to prove that $k_*[\ell] \ne [\ell]$ for every $k \in K\setminus\{\id\}$.
    
    Assume that $k_*[\ell] = [\ell]$ for some $k \in K\setminus\{\id\}$. 
    Since $\ell$ is a straight arc, $[\ell] = g_*[L]$ for some $g \in G$. 
    Then $k_*[\ell] = k_*g_*[L] = g_*k'_*[L]$ for some $k'\in K\setminus\{\id\}$, since $K$ is a normal subgroup of $G$ and $k \ne \id$.
    Using Lemma \ref{lem: invariance under G} and the calculation above, it follows that
    \begin{align*}
        ([\ell],k_*[\ell]) = (g_*[L],g_*k'_*[L]) = ([L],k'_*[L]) \ne 2 = ([\ell],[\ell]),
    \end{align*}
    which gives a contradiction.
    Therefore $k_*[\ell] = [\ell]$ only for $k =\id$, and hence the action of $K$ on $\pi^{-1}_*(w)\cap \Psi\superparen{1}$ is free and transitive.
\end{proof}

\subsection{A straight-arc basis and the \texorpdfstring{\(\widetilde E_7\)}{E7} Coxeter-Dynkin diagram}\label{sec: basis}

In the previous subsection, we have introduced straight arcs and shown that their
homology classes form real roots.
We now choose a particular finite collection of straight arcs
\[
    \alpha_1,\ldots,\alpha_9\in\Psi\superparen{1}
\]
and show that they form a basis of \(H_1(M,\partial M;\Z)\).
Computing the Seifert form in this basis, we recover the standard
\(\widetilde E_7\) Coxeter--Dynkin diagram; see Figure~\ref{fig:dynkin}.
This gives a direct link between the polygonal model and the standard
lattice-theoretic picture of the \(\widetilde E_7\) root system.

In Section~\ref{sec: van and dis}, we will further show that the
variation images of these basis elements form a distinguished basis of vanishing cycles.

\begin{defn}\label{def:straight arc basis}
Let $\ell_1,\ldots,\ell_9$ be the properly embedded arcs on $M$
depicted in Figure~\ref{fig:intro}, and set
\[
\alpha_i=[\ell_i]\in\Psi\superparen{1},
\qquad i=1,\ldots,9.
\]
Here the displayed arcs $\ell_i$ need not themselves be straight arcs;
the statement $\alpha_i\in\Psi\superparen{1}$ means that each
$\alpha_i$ admits a straight-arc representative.
\end{defn}

\begin{figure}[ht]
    \centering
    \includegraphics[width=0.5\linewidth]{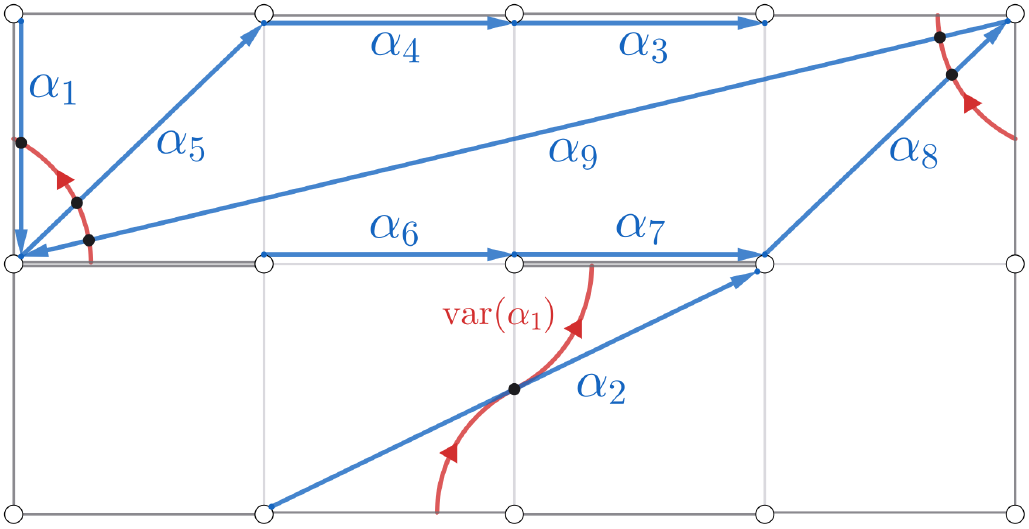}
    \caption{The variation image of $\alpha_1$.}
    \label{fig: dist basis}
\end{figure}

Using the computation method shown in Figure~\ref{fig:var for reference arc}, one can verify the following.

\begin{prop}\label{prop: straight arc basis seifert matrix}
Let \(S=(S_{ij})\) be the matrix defined by
\(
    S_{ij}:=\var(\alpha_i)\bullet\alpha_j.
\)
Then
\begin{center}
    $S=\;${\scriptsize
    \(
    \begin{pmatrix}
 1 & -1 &  0 &  0 & -1 &  0 &  0 & -1 &  2 \\
 0 &  1 &  0 &  0 &  0 &  0 &  0 &  0 & -1 \\
 0 &  0 &  1 & -1 &  0 &  0 &  0 &  0 &  0 \\
 0 &  0 &  0 &  1 & -1 &  0 &  0 &  0 &  0 \\
 0 &  0 &  0 &  0 &  1 &  0 &  0 &  0 & -1 \\
 0 &  0 &  0 &  0 &  0 &  1 & -1 &  0 &  0 \\
 0 &  0 &  0 &  0 &  0 &  0 &  1 & -1 &  0 \\
 0 &  0 &  0 &  0 &  0 &  0 &  0 &  1 & -1 \\
 0 &  0 &  0 &  0 &  0 &  0 &  0 &  0 &  1
\end{pmatrix}
    \)
    }.
\end{center}

\end{prop}

\begin{proof}
The entries of \(S\) are computed from Figure~\ref{fig: dist basis}.
We illustrate the computation with the first row.
The red curve in the figure represents \(\var(\alpha_1)\).
It intersects the arc representatives of
\(\alpha_1,\alpha_2,\alpha_5,\alpha_8,\alpha_9\), and is disjoint from the remaining arc representatives.
The intersections with \(\alpha_1\) contribute \(1\), those with
\(\alpha_2,\alpha_5,\alpha_8\) contribute \(-1\), and the two intersections with
\(\alpha_9\) contribute \(2\).
Thus the first row is
\[
    (1,-1,0,0,-1,0,0,-1,2).
\]
The other rows are computed in the same way.
\end{proof}

\begin{cor}
    The ordered tuple \((\alpha_1,\ldots,\alpha_9)\) is an integral basis of \(H_1(M,\partial M;\Z)\).
\end{cor}

\begin{proof}
Since \(S\) is upper triangular with diagonal entries \(1\), we have \(\det S=1\).
As the variation map is an isomorphism and the intersection pairing
\(H_1(M;\Z)\otimes H_1(M,\partial M;\Z)\to\Z\) is nondegenerate, it follows that
\((\alpha_1,\ldots,\alpha_9)\) is an integral basis of
\(H_1(M,\partial M;\Z)\).
\end{proof}

\begin{cor}
    The basis \((\alpha_1,\ldots,\alpha_9)\) gives the Coxeter--Dynkin diagram in Figure~\ref{fig:dynkin}.
\end{cor}

\begin{proof}
By definition of the pairing, its matrix in this basis is \(S+S^{\mathsf T}\), 
and direct comparison gives the Coxeter--Dynkin diagram in Figure~\ref{fig:dynkin}.
Here a solid edge has incidence \(1\), while a double dotted edge has incidence \(-2\).
\end{proof}

\subsection{Prolongation of straight arcs}

We now extend the definition of straight arcs to non-primitive directions.
Let \((a,b)\in\Z^2\) be primitive and let \(m\geq 1\).
An arc corresponding to the direction \((ma,mb)\) will be called an
\emph{\(m\)-prolonged straight arc}.
We denote by \(\Psi\superparen{m}\) the set of homology classes of
\(m\)-prolonged straight arcs.
\(\Psi\superparen{1}\) is precisely the set of homology classes of straight arcs.

The main result of this subsection is the following classification.
\begin{thm}\label{thm: prolonged arcs are roots}
    If $4 \nmid m$, then $\Psi^{(m)} \subseteq \Pre$.
    If $4 \mid m$, then $\Psi^{(m)} \subseteq \Pim$. 
\end{thm}

Let us now formally define prolonged straight arcs. Recall that the loop
\(\gamma\subset N\) and its lift \(L\subset M\) were fixed in
Definition~\ref{def:straight arcs}.

\begin{defn}\label{def:prolonged straight arcs}
Let
\[
    \gamma\superparen{m}:=\gamma*\cdots *\gamma
\]
be the \(m\)-fold concatenation of \(\gamma\), and choose the lift
\(L\superparen{m}\) of \(\gamma\superparen{m}\) whose initial point agrees with that of \(L\).
We fix this lift \(L\superparen{m}\) once and for all.
All lifts of \(\gamma\superparen{m}\) are of the form
\(k(L\superparen{m})\), \(k\in K\).

An oriented arc \(\ell\) on \(M\) is called an \(m\)-prolonged straight arc if
\(\ell=g(L\superparen{m})\) for some \(g\in G\).
We denote by \(\Psi\superparen{m}\) the set of homology classes of
\(m\)-prolonged straight arcs in \(H_1(M,\partial M;\Z)\).
Equivalently,
\[
    \Psi\superparen{m}=G\cdot [L\superparen{m}].
\]
\end{defn}

If \(\ell=g(L)\) is a straight arc, we write
\(
    \ell\superparen{m}:=g(L\superparen{m}).
\)
The following properties follow directly from the definition.

\begin{lemma}\label{lem:projection of prolonged straight arcs}
Let \(m\geq 1\).
\begin{enumerate}
    \item[\textup{(i)}] $\pi_*[\ell\superparen{m}] = m \, \pi_*[\ell]$ for every straight arc $\ell$.
    \item[\textup{(ii)}] $\pi_*(\Psi\superparen{m}) = m W := \{mw \in H_1(N,\partial N;\Z) \mid w \in W\}$.
    \item[\textup{(iii)}] The sets \(\Psi\superparen{m}\), \(m\geq 1\), are pairwise disjoint.
\end{enumerate}
\end{lemma}

It is cumbersome to compute the pairings directly for prolonged straight arcs.
We therefore use the operator
\[
C:=-\rho_*.
\]
By Proposition~\ref{prop: stab formula}(\textup{ii}), under the identification
of the Milnor lattices of \(f\) and \(f\boxplus z^2\), the monodromy operator
of the stabilization is identified with $C$.
We therefore use \(C\) as the Coxeter transformation of the root system.

This operator is also compatible with geometric prolongation.
For the reference straight arc \(L\), its prolongation continues along \(h(L)\), and the branch-cut identifications give
\[
h_*[L]=-\rho_*[L]=C[L].
\]

\begin{lemma}\label{lem: prolong}
    The relative homology class of the $m$-prolonged straight arc $\ell^{(m)}$ is given by
    \[
    [\ell^{(m)}] = [\ell] + C[\ell] + C^2[\ell] + \cdots + C^{m-1}[\ell]
    \]
    where $C:=-\rho_*$.
\end{lemma}
\begin{proof}
For the reference straight arc \(L\), we have
\(L\superparen{m}=L*h(L)*\cdots*h^{m-1}(L)\). By the preceding observation,
\(h_*[L]=C[L]\), and since \(h_*\) commutes with \(C=-\rho_*\), we get
\((h^j)_*[L]=C^j[L]\) for every \(j\geq0\). Therefore
\[
    [L\superparen{m}]
    =
    [L]+C[L]+\cdots+C^{m-1}[L].
\]
For a general straight arc \(\ell=g(L)\), we have
\(\ell\superparen{m}=g(L\superparen{m})\). Since \(g_*\) commutes with \(C\),
applying \(g_*\) to the above identity proves the claim.
\end{proof}

For convenience, we introduce the following notation.
\begin{defn}\label{def: prolongation of homology class}
    For $\alpha\in \Psi^{(1)}$, we denote $\alpha^{(m)} = \alpha + C\alpha + \cdots + C^{m-1}\alpha \in \Psi^{(m)}$.
    In particular, $[\ell\superparen{m}] = [\ell]\superparen{m}$.
\end{defn}
Since $C = -\rho_*$ commutes with $g_*$ for every $g \in G$, we obtain $$\Psi^{(m)} = \{\alpha^{(m)} \mid \alpha \in \Psi^{(1)}\}.$$
We record a computational lemma to prove Theorem \ref{thm: prolonged arcs are roots}.

\begin{lemma}\label{lem: C alpha calculation}
    For every $\alpha\in \Psi^{(1)}$, we have \textup{(i)} $(C\alpha,C\alpha)=2$, \textup{(ii)} $(\alpha,C\alpha)=-1$, and \textup{(iii)} $(\alpha,C^2\alpha)=0$.
\end{lemma}
\begin{proof}
    Since $\alpha \in \Psi\superparen{1}$, $\alpha = g_*[L]$ for some $g \in G$.
    \begin{itemize}
        \item [(i)] $(Cg_*[L],Cg_*[L]) = (\rho_*g_*[L],\rho_*g_*[L]) = ([L],[L])=2$.
        \item [(ii)] $(g_*[L],Cg_*[L]) = (g_*[L],g_*C[L]) = (g_*[L],g_*h_*[L]) = ([L],h_*[L]) = -1$.
        \item [(iii)] $(g_*[L],C^2g_*[L]) = (g_*[L],g_*C^2[L]) = (g_*[L],g_*\rho^2_*[L]) = ([L],\rho^2_*[L]) = 0$.
    \end{itemize}
    The last identities of (ii) and (iii) follow from Lemma \ref{lem: computation}.
\end{proof}

\begin{proof}[Proof of Theorem \ref{thm: prolonged arcs are roots}]
    Let $\Tilde{\alpha} \in \Psi\superparen{m}$. 
    We can choose $\alpha \in \Psi\superparen{1}$ such that $\Tilde{\alpha} = \alpha\superparen{m}$.
    Since $C^4 = \id$, we have $\Tilde{\alpha} = n_0 \alpha + n_1 C \alpha + n_2 C^2 \alpha + n_3 C^3 \alpha$ for some $n_0,n_1,n_2,n_3 \in \Z_{\ge 0}$ with $n_0 \ge n_1 \ge n_2 \ge n_3 \ge n_0 -1$.
    Applying Lemma \ref{lem: C alpha calculation}, we get
    \begin{align*}
        (\Tilde{\alpha},\Tilde{\alpha}) & = 2n_0^2 + 2n_1^2 + 2n_2^2 + 2n_3^2 - 2n_0n_1 - 2n_1n_2 - 2n_2n_3 - 2n_3n_0 \\
        & = (n_1-n_0)^2 + (n_2-n_1)^2 + (n_3-n_2)^2 + (n_0-n_3)^2.
    \end{align*}
    If $4 \mid m$, then $n_3 = n_0$, and it follows that $(\Tilde{\alpha},\Tilde{\alpha})=0$.
    If $4 \nmid m$, then $n_3 = n_0 - 1$, and it follows that $(\Tilde{\alpha},\Tilde{\alpha})=2$.
\end{proof}

\subsection{Arcsets}
We have shown that the homology classes of prolonged straight arcs are roots, and each of them is represented by a single connected arc.
It is therefore natural to ask whether every root admits such a representative.
For ADE root systems, this is indeed the case; see \cite{CJK}.
In contrast, for the \(\widetilde E_7\) singularity, the answer is negative.
Thus, to describe further roots geometrically, we need to consider arcsets.

The notion of an arcset was introduced in \cite{BCCJP}.
We recall the definition of a linear arcset.
Let $(L_1,\ldots,L_n)$ be an ordered collection of pairwise
disjoint properly embedded arcs.
Suppose that $\rho'(L_i)$ and $L_i$ intersect only at their
endpoints, and that, for $i\neq j$, $\rho'(L_i)$ intersects
$L_j$ transversely in one point if $j=i+1$ and is disjoint
from $L_j$ otherwise.
Such an arcset is called a \emph{linear arcset}.
We are particularly interested in linear arcsets consisting
of straight arcs. Each $[L_i]$ has square $2$.

Linear arcsets are useful for constructing real roots.
Indeed, after choosing the orientations of the arcs inductively, we may assume that
\[
    ([L_i],[L_{i+1}])=-1
\]
for every \(i=1,\ldots,n-1\).
With these orientations, the sum of the relative homology classes of the arcs has square \(2\).
The only nonzero off-diagonal pairings occur between consecutive arcs, and hence
\[
    \left(\textstyle\sum_{i=1}^n [L_i],\textstyle\sum_{i=1}^n [L_i]\right)
    =
    \textstyle\sum_{i=1}^{n}([L_i],[L_{i}])+2\textstyle\sum_{i=1}^{n-1}([L_i],[L_{i+1}])
    =
    2n-2(n-1)
    =
    2.
\]
Thus linear arcsets naturally give candidates for real roots.

\begin{remark}
Arcsets are also closely related to the study of vanishing cycles.
Indeed, it was shown in \cite{BCCJP} that every vanishing cycle arising from A'Campo's divide model admits the homology class of a linear arcset as an inverse image under the variation map.
\end{remark}

We first examine a basic example of a linear arcset in the
\(\widetilde E_7\) Milnor fiber.
Recall the relative homology classes \(\alpha_j\) introduced in
Definition~\ref{def:straight arc basis}.
Let \(\ell_1\) and \(\ell_2\) be the oriented arc representatives of
\(\alpha_1\) and \(\alpha_2\), respectively, shown in
Figure~\ref{fig:intro}.

\begin{lemma}\label{lem:reference arcset root}
The pair \((\ell_1,\ell_2)\) is a linear arcset, and $\alpha_1+\alpha_2$ is a real root.
\end{lemma}

\begin{figure}
    \centering
    \includegraphics[width=0.5\linewidth]{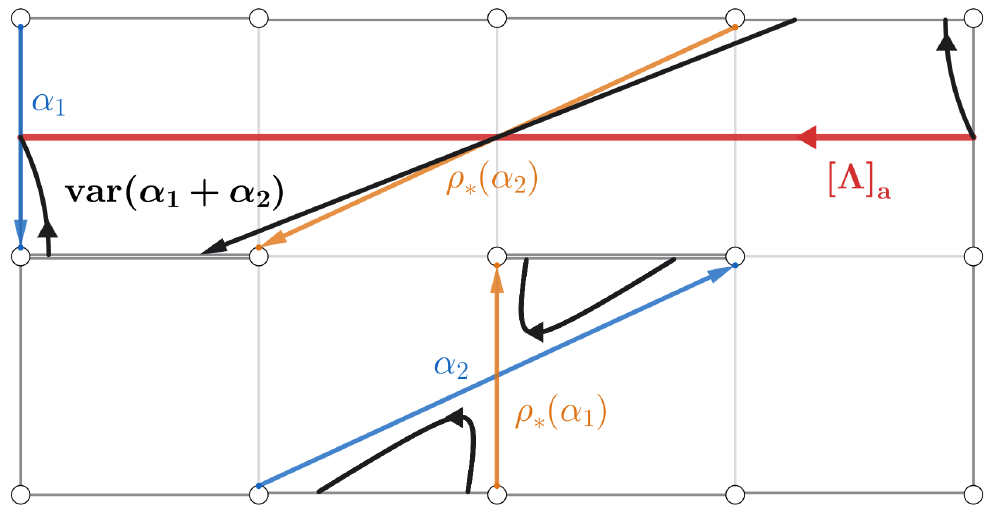}
    \caption{The reference arcset and its variation image}
    \label{fig:var for reference loop}
\end{figure}

\begin{proof}
The intersection pattern shown in Figure~\ref{fig:var for reference loop} is precisely that of a linear arcset.
More explicitly, \(\rho(\ell_1)\) intersects \(\ell_2\) in one point, while
\(\rho(\ell_2)\) and $\ell_2$ are disjoint from \(\ell_1\).
(Since the four endpoints lie on distinct boundary components,
the boundary untwist introduces no additional interior intersections.)
Therefore, by the preceding discussion, the class \(\alpha_1+\alpha_2\) has square \(2\), and hence lies in \(\Pre\).
\end{proof}

This example is the starting point for a whole family of arcsets.
For the \(\widetilde E_7\) singularity, the arcset families appearing in our classification will be obtained from this example by the \(G\)-action and by prolongation.

The variation image of \(\alpha_1+\alpha_2\) is represented by the black loop drawn in Figure~\ref{fig:var for reference loop}.
It is isotopic to the loop \(\Lambda\) shown in Figure~\ref{fig:straight lines}, and hence
\[
    \var(\alpha_1+\alpha_2)=[\Lambda]_a.
\]
Here \([\cdot]_a\) denotes absolute homology classes, in contrast to relative homology classes, which are denoted by \([\cdot]\).
The loop \(\Lambda\) will serve as the reference object for the arcset family.

\begin{defn}\label{def:arcsets}
Let \(\Lambda\) be the loop shown in Figure~\ref{fig:straight lines}.
We define
\[
    \Xi\superparen{1}
    :=
    G\cdot \var^{-1}([\Lambda]_a)
    \subset H_1(M,\partial M;\Z).
\]
We call the elements of \(\Xi\superparen{1}\) the homology classes of arcsets.
Equivalently,
\[
    \Xi\superparen{1}
    =
    \{\alpha\in H_1(M,\partial M;\Z)
    \mid
    \var(\alpha)=g_*[\Lambda]_a
    \text{ for some } g\in G\}.
\]
\end{defn}

Note also from Figure~\ref{fig:straight lines} that \(\overline{L}\superparen{4}\), regarded as a loop, represents the same absolute homology class as the loop \(\Lambda\):
\begin{equation}\label{Lambda is minus L4}
    [\Lambda]_a = -[L\superparen{4}]_a
    \in H_1(M;\Z).
\end{equation}
This observation relates the arcset family to the prolonged straight arcs studied above.
Since \(\Xi\superparen{1}\) is the \(G\)-orbit generated from the class
\(\alpha_1+\alpha_2\), the preceding example immediately gives the following.
\begin{prop}
    $(\alpha,\alpha)=2$ for every $\alpha \in \Xi\superparen{1}$, and hence $\Xi\superparen{1} \subseteq\Pre$.
\end{prop}
\begin{proof}
This follows from Lemma~\ref{lem:reference arcset root} and
Lemma~\ref{lem: invariance under G}.
\end{proof}

We now define prolongations of arcsets, in parallel with the prolongation of straight arcs.
Since $\alpha_1,\alpha_2\in\Psi\superparen{1}$, we choose straight arcs
$L_1$ and $L_2$ such that $\alpha_1=[L_1]$ and $\alpha_2=[L_2]$.
They may be chosen to agree with $\ell_1$ and $\ell_2$, respectively,
away from small neighborhoods of $\partial M$.

For $m\geq1$, let $L_i\superparen{m}$ be the $m$-prolongation of $L_i$
defined in the previous subsection.
\begin{defn}
We define
\[
\Xi\superparen{m} = G \cdot \big( [L_1\superparen{m}] + [L_2\superparen{m}] \big).
\]
Equivalently, $\Xi\superparen{m}$ is the $G$-orbit of the homology class
of the reference $m$-prolonged arcset $\{L_1\superparen{m},L_2\superparen{m}\}$.
Its elements are called the homology classes of
$m$-prolonged arcsets.
\end{defn}

\begin{defn}\label{def:prolonged arcsets}
For $\alpha\in\Xi\superparen{1}$, define
\[
\alpha\superparen{m}
:=
\alpha+C\alpha+\cdots+C^{m-1}\alpha,
\]
in analogy with Definition~\ref{def: prolongation of homology class}.
\end{defn}

The following properties follow directly from the definition.
\begin{lemma}
\begin{enumerate}
\item[\textup{(i)}]
\(
(\alpha_1+\alpha_2)\superparen{m} = [L_1\superparen{m}] + [L_2\superparen{m}].
\)
\item[\textup{(ii)}] 
\(
\Xi\superparen{m}
=
\{\,\alpha\superparen{m}\mid \alpha\in\Xi\superparen{1}\,\}.
\)
\end{enumerate}
\end{lemma}

As an analogue of Theorem~\ref{thm: prolonged arcs are roots}, we obtain the following.

\begin{lemma}\label{lem: C alpha calculation for loop}
For every \(\alpha\in\Xi\superparen{1}\), we have \(C^2\alpha=\alpha\) and \((\alpha,C\alpha)=-2\). In particular, \(C\alpha\neq\alpha\).
\end{lemma}

\begin{proof}
By Lemma~\ref{lem: invariance under G}, it suffices to prove the claim for
\(\alpha=\var^{-1}([\Lambda]_a)=\alpha_1+\alpha_2\).
The identity \(C^2\alpha=\alpha\) follows from the fact that \(\rho^2\) acts as a horizontal translation in the rectangular model; indeed, \(\rho^2(\Lambda)\) is the same loop as \(\Lambda\).
It remains to compute \((\alpha,C\alpha)\). Using Lemma~\ref{lem:paircom}, we get
\[
(\alpha,C\alpha)
=
[\Lambda]_a\bullet
\bigl(C(\alpha_1+\alpha_2)+\rho_*C(\alpha_1+\alpha_2)\bigr)
=
[\Lambda]_a\bullet
\bigl(-\rho_*\alpha_1-\rho_*\alpha_2-\alpha_1-\alpha_2\bigr)
=
0-1-1-0
=
-2.
\]
Since \((\alpha,\alpha)=2\), this also implies \(C\alpha\neq\alpha\).
\end{proof}

\begin{thm}\label{thm: prolonged arcsets are roots}
If \(2\nmid m\), then \(\Xi\superparen{m}\subseteq\Pre\).
If \(2\mid m\), then \(\Xi\superparen{m}\subseteq\Pim\).
\end{thm}

\begin{proof}
Let \(\widetilde{\alpha}\in\Xi\superparen{m}\), and write
\(\widetilde{\alpha}=\alpha\superparen{m}\) for some
\(\alpha\in\Xi\superparen{1}\).
Since \(C^2\alpha=\alpha\), we have
\(\widetilde{\alpha}=n_0\alpha+n_1C\alpha\), where
\(n_0+n_1=m\) and \(|n_0-n_1|\leq 1\).
By Lemma~\ref{lem: C alpha calculation for loop},
\[
    (\widetilde{\alpha},\widetilde{\alpha})
    =
    2(n_0-n_1)^2.
\]
This is \(0\) for even \(m\) and \(2\) for odd \(m\), proving the theorem.
\end{proof}

We close this section with a simple observation showing that the arcset family
cannot be replaced by single embedded arcs.
\begin{prop}\label{prop: arcset not single arc}
Let \(\alpha\in\Xi\superparen{1}\). Then \(\alpha\) cannot be represented by an
embedded connected arc on \(M\).
\end{prop}

\begin{proof}
It suffices to prove the claim for the reference class
$\var^{-1}([\Lambda]_a)=\alpha_1+\alpha_2$, since
$\Xi\superparen{1}=G\cdot\var^{-1}([\Lambda]_a)$ and
elements of $G$ are diffeomorphisms of $M$.

Consider the boundary homomorphism
$\partial:H_1(M,\partial M;\Z)\to H_0(\partial M;\Z) \cong \Z^4$.
By comparing Figure~\ref{fig:var for reference loop}
with the boundary labels in Figure~\ref{fig:polygonal-model},
we see that the four endpoints of $\ell_1$ and $\ell_2$ lie
on four distinct boundary components of $M$.
Hence $\partial(\alpha_1+\alpha_2)$ has four nonzero coordinates
with respect to the standard basis of $H_0(\partial M;\Z)$.
On the other hand, the boundary of the homology class of a single
connected arc has at most two nonzero coordinates.
This proves the claim.
\end{proof}

\begin{remark}
Variation inverse images were studied in \cite{BCCJP}. There it was shown
that the variation inverse image of a non-nullhomologous separating simple closed curve cannot be
represented by a single connected arc. Since vanishing cycles of plane curve
singularities are nonseparating, the corresponding question for vanishing cycles
remained open. Proposition~\ref{prop: arcset not single arc} gives a negative
answer in the present setting; indeed, the class \([\Lambda]_a\) will be shown
in Section~\ref{sec: van and dis} to be a vanishing cycle.
\end{remark}

\section{Classification of all roots}\label{section: classification of roots}

In Section~\ref{section: straight arcs and arcsets}, we constructed two families of \(G\)-orbits in
\(H_1(M,\partial M;\Z)\): the prolonged straight-arc families
\(\Psi\superparen{m}\) and the prolonged arcset families \(\Xi\superparen{m}\).
We also determined, within these families, which classes are real roots and which are imaginary roots.
The purpose of this section is to prove that these families exhaust the root system.

More precisely, we prove
\[
    \Pim
    =
    \textstyle\bigcup_{4\mid m}\Psi\superparen{m}
    =
    \textstyle\bigcup_{2\mid m}\Xi\superparen{m}
\]
and
\[
    \Pre
    =
    \textstyle\left(\bigcup_{4\nmid m}\Psi\superparen{m}\right)
    \cup
    \textstyle\left(\bigcup_{2\nmid m}\Xi\superparen{m}\right).
\]
Thus every root of the \(\widetilde E_7\) Milnor fiber is represented either by a prolonged straight arc or by a prolonged arcset.
The proof proceeds by first analyzing the projections of the families
\(\Psi\superparen{m}\) and \(\Xi\superparen{m}\) to
\(H_1(N,\partial N;\Z)\), and then comparing them with the full root system.

\subsection{Prolonged straight arcs \texorpdfstring{\(\Psi\superparen{m}\)}{Psi(m)}}\label{sec:psarc}
There is a natural surjective map
\[
    \varphi_m:\Psi\superparen{1}\rightarrow \Psi\superparen{m},
    \quad
    \alpha\mapsto \alpha\superparen{m}.
\]
In this subsection we determine the fibers of \(\varphi_m\).
The map is bijective if \(4\nmid m\), while it is eight-to-one if \(4\mid m\).
We first consider the case \(4\mid m\).

\begin{prop}\label{prop:radical is same if direction is same}
    Suppose $\alpha,\beta \in \Psi\superparen{1}$ and $\pi_*(\alpha) = \pi_*(\beta)$.
    If  $4 \mid m$, we have $\alpha\superparen{m} = \beta\superparen{m}$.
\end{prop}
\begin{proof}
    We only need to prove  $\alpha\superparen{4} = \beta\superparen{4}$, because $\alpha\superparen{4d} = d \alpha\superparen{4}$.
    Since the elements of \(G\) commute with \(C\), it suffices to prove the claim for \(\alpha=[L]\).
    Since $\pi_*(\alpha) = \pi_*(\beta)$, $\beta$ is one of 8 different lifts of $\gamma$. 
    If \(\beta\) is one of
    $\{[L]=\alpha,[h(L)]=C\alpha,[\rho^2(L)]=C^2\alpha,[h^{-1}(L)]=C^3\alpha\}$, it is clear that 
    $\alpha\superparen{4}$ and $\beta\superparen{4}$ can be represented by the same arc $L\superparen{4}$. 
    Otherwise, $\beta\superparen{4}$ can be represented by the arc $\widetilde{L} := v(L) * vh(L) * v^{-1}(L) * hv(L)$ in Figure \ref{fig:straight lines}. 
    The arc $\widetilde{L}$ is homologous to $L\superparen{4}$ (with our edge identification rule).     
    Thus, we get $\alpha\superparen{4} = \beta\superparen{4}$.
\end{proof}
Combining Proposition~\ref{prop:radical is same if direction is same} with
Proposition~\ref{prop: count straight arcs}, we obtain the following.
\begin{cor}\label{cor: phi m eight to one}
If \(4\mid m\), the map
\(\varphi_m:\Psi\superparen{1}\to\Psi\superparen{m}\) is eight-to-one.
\end{cor}
Consequently, we get the following parametrization of imaginary roots in the
straight-arc families.
\begin{cor}\label{cor: count imag st arcs}
The projection
$$\pi_*: \bigcup_{4 \mid m} \Psi\superparen{m} \to \Z\langle 4e_1,4e_2 \rangle \setminus\{0\} \subseteq H_1(N,\partial N;\Z)$$
is bijective.
In particular, its restriction to \(\Psi\superparen{4}\) gives a one-to-one correspondence with \(4W\).
\end{cor}
For every nonzero \(b=b_1e_1+b_2e_2\in H_1(N,\partial N;\Z)\), write
\(b=dw\), where \(d=\gcd(b_1,b_2)>0\) and \(w\in W\).
Then there is a unique imaginary root
\(R_b\in\Psi\superparen{4d}\) such that
\[
    \pi_*(R_b)=4b.
\]

\begin{defn}
We call \(R_b\) the imaginary root associated with \(b\).
We write \(R_1:=R_{e_1}\) and \(R_2:=R_{e_2}\).
\end{defn}

Now we consider the case $4 \nmid m$.
\begin{prop}\label{prop: prolongation is one-to-one}
    If $4 \nmid m$, the map $\varphi_m:\Psi\superparen{1} \rightarrow \Psi\superparen{m}$ is bijective.
\end{prop}
\begin{proof}
    We need to show that $\alpha\superparen{m} \ne \beta\superparen{m}$ for two distinct elements $\alpha,\beta \in \pi_*^{-1}(w) \cap \Psi\superparen{1}$.
    The case \(m=1\) is trivial.
    If \(m=m'+4\), then
    \(\alpha\superparen{m}=\alpha\superparen{m'}+\alpha\superparen{4}\).
    By Proposition~\ref{prop:radical is same if direction is same},
    \(\alpha\superparen{4}=\beta\superparen{4}\), and hence
    $\alpha\superparen{m} = \beta\superparen{m}$ if and only if $\alpha\superparen{m'} = \beta\superparen{m'}$.
    Thus it remains to consider \(m=2,3\).
    Note that $\alpha\superparen{3} = \alpha\superparen{4} - C^3\alpha$.
    Since $C = -\rho_*$ is a group isomorphism, we have $C^3\alpha = C^3\beta$ if and only if $\alpha = \beta$, and hence $\alpha\superparen{3} = \beta\superparen{3}$ if and only if $\alpha = \beta$.
    This completes the proof for the case $m=3$.

    We now consider the remaining case $m=2$.
    If $\alpha\superparen{2}=\beta\superparen{2}$, then we must have $(\alpha+C\alpha,\beta+C\beta)=2$.
    We claim that this is impossible unless $\alpha=\beta$.
    Again we can assume $\alpha=[L]$ without loss of generality.
    If $\beta$ is one of $ (K\cdot \alpha) \setminus \{\alpha,C\alpha,C^2\alpha,C^3\alpha\} $, then we can choose a representative of $\var(\alpha + C\alpha)$ which does not intersect with the straight arcs representing $\beta$ and $\rho_*\beta$.
    Thus, $(\alpha+C\alpha,\beta+C\beta)=0$ for those $\beta \in (K\cdot \alpha) \setminus \{\alpha,C\alpha,C^2\alpha,C^3\alpha\}$.
    If $\beta$ is one of $\{C\alpha,C^2\alpha,C^3\alpha\}$, 
    one computes $(\alpha+C\alpha,C\alpha+C^2\alpha) = (\alpha+C\alpha,C^3\alpha + C^4\alpha) = 0 $ and $(\alpha+C\alpha,C^2\alpha+C^3\alpha)=-2$ using Lemma \ref{lem: C alpha calculation}.
    Therefore, we have $\alpha\superparen{2} = \beta\superparen{2}$ if and only if $\alpha = \beta$.
\end{proof}

\begin{cor}\label{cor: count real st arcs}
    For  $4 \nmid m$, the projection
     $$\pi_*: \bigcup_{4 \nmid m} \Psi\superparen{m} \to \Z\langle e_1,e_2 \rangle \setminus \Z\langle 4e_1,4e_2 \rangle \subseteq H_1(N,\partial N;\Z)$$
     is  eight-to-one.
     In particular, its restriction to $\Psi\superparen{m}$ induces an eight-to-one correspondence with $mW$.
\end{cor}

\subsection{Prolonged arcsets \texorpdfstring{\(\Xi\superparen{m}\)}{Xi(m)}}\label{sec:parcset}

We now carry out the analogous analysis for the prolonged arcset families.
There is a natural surjective map
\[
    \varphi_m:\Xi\superparen{1}\rightarrow \Xi\superparen{m},
    \quad
    \alpha\mapsto \alpha\superparen{m}.
\]
In this subsection we determine the fibers of \(\varphi_m\) and the images of
\(\Xi\superparen{m}\) under the projection \(\pi_*\).
The result is similar to the straight-arc case, but the relevant period is \(2\) rather than \(4\).

We first record the basic projection and fiber properties of
\(\Xi\superparen{m}\).
\begin{prop}\label{prop: projection fibers arcsets}
\begin{enumerate}
    \item [\textup{(i)}] $\pi_*(\Xi\superparen{1}) = 2W$, and $\pi_*(\Xi\superparen{m}) = (2m)W$. In particular, the sets \(\Xi\superparen{m}\), \(m\geq 1\), are pairwise disjoint.
    \item [\textup{(ii)}] For each $w \in W$, we have $| \pi_*^{-1}(2w) \cap \Xi\superparen{1} | = 2$. 
    If $\alpha \in \pi_*^{-1}(2w) \cap \Xi\superparen{1}$, then $\pi_*^{-1}(2w) \cap \Xi\superparen{1} = \{\alpha,C\alpha\}$.
    \item [\textup{(iii)}] Suppose $\alpha,\beta \in \Xi\superparen{1}$ and $\pi_*(\alpha) = \pi_*(\beta)$. If $2 \mid m$, then $\alpha\superparen{m} = \beta\superparen{m}$.
\end{enumerate}
\end{prop}
\begin{proof}
\begin{enumerate}
    \item [(i)] 
    We observe that $\pi_*(\var^{-1}([\Lambda]_a)) = \pi_*(\alpha_1+\alpha_2) = 2e_1$.
    Hence $\pi_*(\Xi\superparen{1}) = \SL_2(\Z) \cdot (2e_1) = 2W$, and $\pi_*(\Xi\superparen{m}) = \SL_2(\Z) \cdot (2me_1) = 2mW$.
    
    \item [(ii)]
    We first prove this for the case $w = e_1$.
    As discussed in Proposition \ref{prop: count straight arcs}, we have $\pi_*^{-1}(2e_1) \cap \Xi\superparen{1} = K \cdot (\var^{-1}([\Lambda]_a))$.
    Note that $k(\Lambda) = \Lambda$ for $k\in \{\id,h,h^2,h^3\}$, and $k(\Lambda) = \overline{\rho(\Lambda)}$ for $k\in K \setminus \{\id,h,h^2,h^3\}$. 
    This implies that $K \cdot [\Lambda]_a = \{ [\Lambda]_a, -\rho_*[\Lambda]_a\}$, and hence 
    \[
    \pi_*^{-1}(2e_1) \cap \Xi\superparen{1} = K \cdot (\var^{-1}([\Lambda]_a)) = \var^{-1}(K \cdot [\Lambda]_a) = \left\{ \var^{-1}([\Lambda]_a),\var^{-1}(C[\Lambda]_a)\right\}
    \]
    has two elements.
    Suppose that $\alpha$ is one of the elements in $\pi_*^{-1}(2e_1) \cap \Xi\superparen{1}$.
    Then we have $\pi_*^{-1}(2e_1) \cap \Xi\superparen{1} = \{\alpha,C\alpha\}$ by Lemma \ref{lem: C alpha calculation for loop}.

    We now prove it for general $w\in W$.
    Choose a straight loop $\lambda=g(\Lambda)$ such that $\pi_*(\var^{-1}([\lambda]_a))=2w$.
    We have $\pi_*^{-1}(2w) \cap \Xi\superparen{1} = K \cdot (\var^{-1}([\lambda]_a))$.
    Since $K$ is a normal subgroup of $G$, it follows that
    $$
    \pi_*^{-1}(2w) \cap \Xi\superparen{1} = g_* ( K \cdot ( \var^{-1}([\Lambda]_a) )) = \{g_*\alpha,g_*C\alpha\}.
    $$
    Thus, it suffices to prove that $g_*\alpha \ne g_*C\alpha$ for every $g \in G$ and $\alpha \in \pi_*^{-1}(2e_1) \cap \Xi\superparen{1}$.
    This is true by Lemma \ref{lem: C alpha calculation for loop}.
    
    \item [(iii)]
    By (ii), we have \(\beta=\alpha\) or \(\beta=C\alpha\).
    Thus, using \(C^2\alpha=\alpha\) from
    Lemma~\ref{lem: C alpha calculation for loop}, we get
    \(\alpha\superparen{2}=\beta\superparen{2}\).
    Since \(\alpha\superparen{2d}=d\alpha\superparen{2}\) for
    \(\alpha\in\Xi\superparen{1}\), we conclude that
    \(\alpha\superparen{m}=\beta\superparen{m}\) for every \(m\geq1\) with \(2\mid m\).
    \qedhere
\end{enumerate}
\end{proof}

As in the straight-arc case, these fiber computations give the following parametrization of the prolonged arcset families.

\begin{cor}\label{cor: count arcsets}
The map
\[
    \varphi_m:\Xi\superparen{1}\rightarrow\Xi\superparen{m}
\]
is two-to-one if \(2\mid m\), and one-to-one if \(2\nmid m\).
Moreover, the projection \(\pi_*\) restricts to a bijection
\[
    \pi_*:
    \bigcup_{2\mid m}\Xi\superparen{m}
    \rightarrow
    \Z\langle 4e_1,4e_2\rangle\setminus\{0\},
\]
and to a two-to-one map
\[
    \pi_*:
    \bigcup_{2\nmid m}\Xi\superparen{m}
    \rightarrow
    \Z\langle 2e_1,2e_2\rangle
    \setminus
    \Z\langle 4e_1,4e_2\rangle .
\]
\end{cor}

We close this subsection by comparing the prolonged arcsets with the straight-arc families, beginning with the even prolongations.
\begin{prop}
    $\Xi\superparen{2d} = \Psi\superparen{4d}$ for every $d \ge 1$.
    In particular, $\,\bigcup_{2 \mid m} \Xi\superparen{m} = \bigcup_{4 \mid m} \Psi\superparen{m}$.
\end{prop}
\begin{proof}
    By the definition of variation operator and \eqref{Lambda is minus L4}, we have $\var([L\superparen{4}]) = [-\rho(\Lambda)+\Lambda]_a = C[\Lambda]_a + [\Lambda]_a$.
    This implies that $\Psi\superparen{4} = \Xi\superparen{2}$, since every element of \(G\) commutes with both \(C\) and the variation operator.
    From $\Psi\superparen{4d} = d \, \Psi\superparen{4}$ and $\Xi\superparen{2d} = d \, \Xi\superparen{2}$, we conclude that \(\Xi\superparen{2d}=\Psi\superparen{4d}\) for every \(d\geq1\).
\end{proof}
We also record the following disjointness property between the two remaining families.
\begin{prop}
    $\left( \bigcup_{2 \nmid m} \Xi\superparen{m} \right) \cap \left( \bigcup_{4 \nmid m} \Psi\superparen{m} \right) = \varnothing$.
\end{prop}
\begin{proof}
    If $\alpha \in \bigcup_{2 \nmid m} \Xi\superparen{m}$, then $C^2\alpha = \alpha$.
    On the other hand, if $\alpha \in \bigcup_{4 \nmid m} \Psi\superparen{m}$, then $C^2\alpha \ne \alpha$.
\end{proof}

\subsection{Determination of all imaginary roots}\label{sec: im roots}

In the previous subsection, we observed that $\,\bigcup_{2 \mid m} \Xi\superparen{m} = \bigcup_{4 \mid m} \Psi\superparen{m} \subseteq \Pim$.
In this subsection, we show that $\Pim=\bigcup_{4 | m}\Psi\superparen{m}$. 
Equivalently, every imaginary root arises from a unique
\(4d\)-prolonged straight-arc class for some \(d\geq1\).

The imaginary roots are precisely the nonzero integral vectors in the kernel of
the matrix \(S+S^{\mathsf T}\), where \(S\) is the Seifert matrix computed in
Proposition~\ref{prop: straight arc basis seifert matrix}.
A direct computation shows that this kernel has dimension \(2\), and that it contains the following two linearly independent integral vectors:
\begin{align*}
    \mathrm{(i)}\;\; \delta_1 = \alpha_1-\alpha_9 \;,\quad \mathrm{(ii)}\;\; \delta_2 = 2\alpha_2 + \alpha_3 + 2\alpha_4 + 3\alpha_5 + \alpha_6 + 2\alpha_7 + 3\alpha_8 + 4\alpha_9.
\end{align*}

\begin{lemma}\label{lem:im1}
The radical of the pairing $(\cdot,\cdot)$ is $\Z\langle \delta_1,\delta_2 \rangle$.
Namely,
$\Pim = \Z\langle \delta_1,\delta_2 \rangle \setminus \{0\}$.
\end{lemma}
\begin{proof}
\(\delta_1,\delta_2\) form a rational basis of
\(\ker(S+S^{\mathsf T})\). Since replacing \(\alpha_1,\alpha_3\) with
\(\delta_1,\delta_2\) gives an integral basis of \(H_1(M,\partial M;\Z)\), the
integral points in the kernel are exactly
\(\Z\langle\delta_1,\delta_2\rangle\).
\end{proof}

\begin{figure}[ht]
    \centering
    \includegraphics[width=0.5\linewidth]{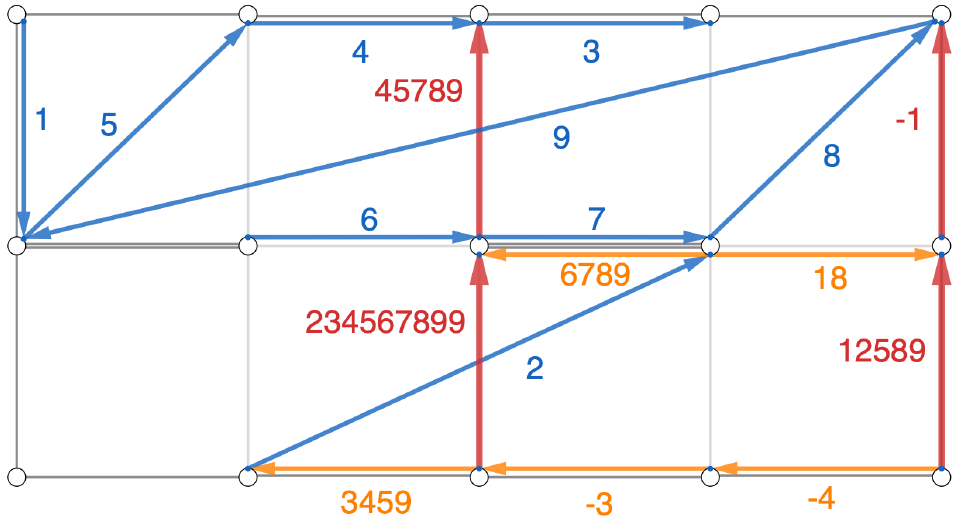}
    \caption{Imaginary root $\delta_2$ and $(-\alpha_1)\superparen{4}$ }
    \label{fig: imaginary roots explanation}
\end{figure}

\begin{lemma}\label{lem:im2}
The generators $\delta_1$ and $\delta_2$ of the radical are represented by 4-prolonged straight arcs. 
More precisely, we have
$\delta_1= (\alpha_3)^{(4)}$ and $\delta_2 = (-\alpha_1)^{(4)}$.
\end{lemma}
\begin{proof}
From Figure~\ref{fig: dist basis}, one sees that $\delta_1=\alpha_1-\alpha_9 = (\alpha_3)^{(4)}$.
The identity \(\delta_2=(-\alpha_1)\superparen{4}\) requires a slightly longer computation.
For compactness, we encode a sum of basis elements by a word in the indices, with multiplicities.
Thus we write $\delta_2= 2\alpha_2 + \alpha_3 + 2\alpha_4 + 3\alpha_5 + \alpha_6 + 2\alpha_7 + 3\alpha_8 + 4\alpha_9$ as $223445556778889999.$

With this convention, \(\delta_2\) can be written as the sum of the four classes
$$45789,\quad 234567899,\quad 12589,\quad -1.$$
where \(-1\) denotes \(-\alpha_1\).
We claim that these four classes are represented by vertical arcs which are the successive \(C\)-translates of a representative of \(-\alpha_1\).
For example, in Figure~\ref{fig: imaginary roots explanation}, the red arc labeled \(45789\) is obtained by a vector sum of $\alpha_7,\alpha_8,\alpha_9,\alpha_5,\alpha_4$.
The remaining classes can be checked in the same way using the edge identifications.
Therefore \(\delta_2=(-\alpha_1)\superparen{4}\).
\end{proof}

\begin{cor}\label{cor: im2}
The projection \(\pi_*\) restricts to a one-to-one correspondence
\[
    \pi_*:\Pim
    \longrightarrow
    \Z\langle 4e_1,4e_2\rangle\setminus\{0\}.
\]
Moreover, we have
\(
    \pi_*(\delta_1)=4e_1,
\) and \(
    \pi_*(\delta_2)=4e_2,
\)
and hence \(\delta_1=R_1\) and \(\delta_2=R_2\).
\end{cor}

\begin{thm}
    We have \[\Pim =\textstyle\bigcup_{4 \mid m}\Psi\superparen{m}.\]
\end{thm}
\begin{proof}
    From Corollary~\ref{cor: im2}, we have $| \pi_*^{-1}(b) \cap \Pim | = 1$ for every $b \in \Z \langle 4e_1,4e_2 \rangle\setminus \{0\}$.
    On the other hand, we also have $| \pi_*^{-1}(b) \cap \left(\bigcup_{4 \mid m} \Psi\superparen{m}\right) | = 1$ by Corollary~\ref{cor: count imag st arcs}. 
    Then the inclusion $\bigcup_{4 \mid m} \Psi\superparen{m} \subseteq \Pim$ implies
    \[
    \pi_*^{-1}(b) \cap \Pim = \pi_*^{-1}(b) \cap \left(\textstyle\bigcup_{4 \mid m} \Psi\superparen{m}\right)
    \]
    for every $b \in \Z \langle 4e_1,4e_2 \rangle\setminus \{0\}$.
    Since $\pi_*(\Pim) = \Z \langle 4e_1,4e_2 \rangle\setminus \{0\}$, we can conclude that $\Pim =\bigcup_{4 \mid m}\Psi\superparen{m}$.
\end{proof}

\subsection{Determination of all real roots}

We denote
\[
    \Psi:=\textstyle\bigcup_{4\nmid m}\Psi\superparen{m},
    \qquad
    \Xi:=\textstyle\bigcup_{2\nmid m}\Xi\superparen{m}.
\]
In the previous subsections, we have shown the inclusion $\Psi\cup\Xi\subseteq\Pre$.
The goal of this subsection is to show that this inclusion is in fact an equality.
 
\begin{defn}
Given the $\widetilde{E}_7$ root lattice $H_1(M,\partial M;\Z)$, we take a quotient by the radical $\Z\langle R_1,R_2 \rangle$ to form another root lattice
$$Q := H_1(M,\partial M;\Z) / \Z\langle R_1,R_2 \rangle .$$
Since the radical is the kernel of the pairing, the pairing descends to a well-defined pairing on \(Q\).
We denote the image of \(\alpha\in H_1(M,\partial M;\Z)\) in \(Q\) by \(\overline{\alpha}\).
Let \(\overline{\Phi}=p(\Phi)\subseteq Q\) be the quotient image of the root system \(\Phi\).
We define the notation similarly for other subsets of
\(H_1(M,\partial M;\Z)\), such as \(\Pre\), \(\Pim\), \(\Psi\), and \(\Xi\).
\end{defn}
The induced pairing on \(Q\) makes \(\oPre = p(\Pre)\) into a root system.
\begin{lemma}\label{lem: quotient E7}
The root system \(\oPre\subset Q\) is isomorphic to the \(E_7\)-root system.
\end{lemma}
\begin{proof}
Since $(R_1,R_2,\alpha_2,\alpha_4,\alpha_5,\alpha_6,\alpha_7,\alpha_8,\alpha_9)$ is an integral basis of $H_1(M,\partial M;\Z)$, 
the quotient $Q$ is isomorphic to  $\Z \langle \alpha_2,\alpha_4,\cdots,\alpha_9 \rangle \cong \Z^7$.
Removing the vertices \(\alpha_1\) and \(\alpha_3\) from the Coxeter--Dynkin
diagram in Figure~\ref{fig:dynkin}, we obtain the Dynkin diagram of type \(E_7\).
\end{proof}

\begin{prop}\label{prop: quotient basic properties}
The quotient images satisfy
\[
    \overline{\Phi}
    =
    \oPre\sqcup\oPim,
    \qquad
    |\oPre|=126,
    \qquad
    \oPim=\{\overline{0}\}.
\]
Moreover,
\[
    \overline{\Psi}\cup\overline{\Xi}\subseteq\oPre,
    \qquad
    \overline{\Psi}\cap\overline{\Xi}=\varnothing.
\]
\end{prop}
\begin{proof}
The first statement follows from Lemma~\ref{lem: quotient E7} and the definition of the quotient by the radical.
The inclusion
\(\overline{\Psi}\cup\overline{\Xi}\subseteq\oPre\)
follows from \(\Psi\cup\Xi\subseteq\Pre\).

It remains to prove the disjointness.
Suppose \(\overline{\alpha}=\overline{\beta}\) with
\(\alpha\in\Psi\) and \(\beta\in\Xi\).
Then \(\alpha=\beta+\delta\) for some
\(\delta\in\Z\langle R_1,R_2\rangle\).
But \(C^2\) fixes both \(\beta\) and \(\delta\), while it does not fix
\(\alpha\), a contradiction.
\end{proof}

\begin{figure}[ht]
    \centering
    \includegraphics[width=0.3\linewidth]{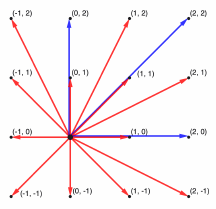}
    \caption{The set  $B$ and its subset $B_2$ (blue) in $\Z\langle e_1,e_2 \rangle$}
    \label{fig: basic vectors}
\end{figure}

We now count the number of elements in $\overline{\Psi}$ and $\overline{\Xi}$.
For this purpose, we use the following set:
\[
B:=
    \left\{
    b_1e_1+b_2e_2 \in \Z\langle e_1,e_2\rangle
    \,\middle|\,
    (b_1,b_2)\neq(0,0),\
    -1\leq b_1,b_2\leq 2
    \right\}.
\]
This is a complete set of representatives for the nonzero residue classes
modulo \(\Z\langle 4e_1,4e_2\rangle\) in \(\Z\langle e_1,e_2\rangle\).
Let
\[
    B_2:=\{2e_1,2e_2,2e_1+2e_2\}\subset B
\]
be the subset of \(B\) consisting of even vectors.
See Figure~\ref{fig: basic vectors}.

\begin{prop}\label{prop: count quotient roots}
We have
\[
    |\overline{\Psi}|\geq 120,
    \qquad
    |\overline{\Xi}|\geq 6.
\]
\end{prop}
\begin{proof}
We first record two consequences of the description of the imaginary roots.
\begin{itemize}
    \item If $\pi_*(\alpha) - \pi_*(\beta) \notin \Z \langle 4e_1,4e_2 \rangle$ for some $\alpha,\beta \in H_1(M,\partial M;\Z)$, then we have $\overline{\alpha} \ne \overline{\beta}$.
    \item If $\pi_*(\alpha) = \pi_*(\beta)$ but $\alpha \ne \beta$, then we have $\overline{\alpha} \ne \overline{\beta}$.
\end{itemize}
By Corollary~\ref{cor: count real st arcs}, there are \(8\) elements in
\(\pi_*^{-1}(b)\cap\Psi\) for each \(b\in B\).
The second observation shows that these \(8\) elements remain distinct in the
quotient.
Moreover, \(|B|=15\), and
\(
    b-b'\notin\Z\langle 4e_1,4e_2\rangle
\)
for distinct \(b,b'\in B\).
By the first observation, the sets
\(
    \overline{\pi_*^{-1}(b)\cap\Psi},
    \; b\in B,
\)
are pairwise disjoint.
Thus \(\overline{\Psi}\) contains at least \(8\cdot 15=120\) elements.

Similarly, by Corollary~\ref{cor: count arcsets}, there are \(2\) elements in
\(\pi_*^{-1}(b)\cap\Xi\) for each \(b\in B_2\).
Since \(|B_2|=3\), the same argument shows that \(\overline{\Xi}\) contains at
least \(2\cdot 3=6\) elements.
\end{proof}

Since \(120+6=126\), which is the number of roots in the \(E_7\)-root system,
we obtain the following.
\begin{cor}\label{cor: important for quotient roots}
    We have $| \overline{\Psi} | = 120$, $| \overline{\Xi} | = 6$, and $\,\oPre = \overline{\Psi} \sqcup \overline{\Xi}$.
    Moreover, $$\overline{\Psi} = \bigsqcup_{b \in B} \overline{\pi_*^{-1}(b) \cap \Psi} \qquad\text{and}\qquad \overline{\Xi} = \bigsqcup_{b \in B_2} \overline{\pi_*^{-1}(b) \cap \Xi} .$$
\end{cor}

Now we are ready to prove the main theorem of this section.
\begin{thm}\label{thm: real root classification}
    We have 
    \[\Pre = \Psi \cup \Xi.\]
\end{thm}
\begin{proof}
    We claim that $$p^{-1}(\overline{\Psi}) = \Psi \quad\text{and}\quad p^{-1}(\overline{\Xi}) = \Xi.$$
    Since $p: \Pre \rightarrow \oPre = \overline{\Psi} \sqcup \overline{\Xi}$ is surjective, the theorem follows immediately from this claim.

    We prove \(p^{-1}(\overline{\Psi})=\Psi\). Let
    \(u\in\Z\langle e_1,e_2\rangle\setminus\Z\langle4e_1,4e_2\rangle\), and let
    \(b_u\in B\) be the unique element such that
    \(u-b_u\in\Z\langle4e_1,4e_2\rangle\). Suppose
    \(\alpha\in\pi_*^{-1}(u)\cap p^{-1}(\overline{\Psi})\). By
    Corollary~\ref{cor: important for quotient roots}, we have
    \(\alpha=\beta+\delta\) for some
    \(\beta\in\pi_*^{-1}(b_u)\cap\Psi\) and
    \(\delta\in\Z\langle R_1,R_2\rangle\). Since
    \(\pi_*(\delta)=\pi_*(\alpha)-\pi_*(\beta)=u-b_u\), Corollary~\ref{cor: im2}
    shows that \(\delta\) is uniquely determined by \(u\); denote it by
    \(\delta_u\). Hence
    \[
        \pi_*^{-1}(u)\cap p^{-1}(\overline{\Psi})
        \subseteq
        \{\beta+\delta_u \mid \beta\in\pi_*^{-1}(b_u)\cap\Psi\}.
    \]
    The right-hand side has at most \(8\) elements, while
    \(|\pi_*^{-1}(u)\cap\Psi|=8\) by Corollary~\ref{cor: count real st arcs}.
    Since \(\Psi\subseteq p^{-1}(\overline{\Psi})\), the set
    \(\pi_*^{-1}(u)\cap\Psi\) is contained in the left-hand side.
    Thus the two sets have the same cardinality, and we get
    \[\pi_*^{-1}(u)\cap p^{-1}(\overline{\Psi}) = \pi_*^{-1}(u)\cap\Psi.\] 
    As this holds for every such \(u\), we conclude that
    \(p^{-1}(\overline{\Psi})=\Psi\).

    The proof of \(p^{-1}(\overline{\Xi})=\Xi\) is identical, with
    \(u\in\Z\langle2e_1,2e_2\rangle\setminus\Z\langle4e_1,4e_2\rangle\) and
    \(b_u\in B_2\) in place of \(b_u\in B\).
\end{proof}

\section{Classification of vanishing cycles in the root system}\label{section: classification of vanishing cycles}

Having classified the real roots in the previous section, we now determine which of them correspond to vanishing cycles, and which of these occur in distinguished bases of vanishing cycles. 
We use the notation introduced in Section~\ref{intro: summary} and consider the
inclusions
\[
\Pdi \subseteq \Pva \subseteq \Pre .
\]
Our goal is to give an explicit geometric description of each set in terms of
the prolonged straight-arc families \(\Psi\superparen{m}\) and the prolonged
arcset families \(\Xi\superparen{m}\).

To study vanishing cycles, we use Picard--Lefschetz transformations.
We denote by \(h_\alpha(\beta)\) the relative homology class obtained from the
Picard--Lefschetz transformation of \(\var(\beta)\) with respect to
\(\var(\alpha)\), via the inverse of the variation map. 
It is given by
\begin{equation}\label{eq:PLarc}
h_{\alpha}(\beta)
=
\beta-(\var(\beta)\bullet\var(\alpha))\alpha
=
\beta+(\var(\beta)\bullet\alpha-\var(\alpha)\bullet\beta)\alpha .
\end{equation}
Then \(\var(h_\alpha(\beta))\) is again a vanishing cycle.

We also recall that, for singularities with an even number of variables,
Picard--Lefschetz transformations do not necessarily preserve the symmetrized
Seifert form. Thus they preserve vanishing cycles, but they need not preserve
roots; in this sense they differ from Weyl group actions.

\subsection{Distinguished bases of \texorpdfstring{$\widetilde{E}_7$}{E7} Milnor fiber}\label{sec: van and dis}

In this subsection, we prove 
\begin{thm}\label{thm: candidate of Pdi}
    We have
    \[
    \Psi\superparen{1} \cup
    \Psi\superparen{2} \cup
    \Psi\superparen{3} \cup
    \Xi\superparen{1}
    \subseteq \Pdi.
    \]
\end{thm}
We first show that the variation image of the basis $(\alpha_1,\ldots,\alpha_9)$ of $H_1(M,\partial M;\Z)$ depicted in Figure \ref{fig: dist basis} forms a distinguished basis of vanishing cycles.  This will be based on the following lemma whose proof (which relies on the result of Kluitmann \cite{Klu87}) is  postponed until the
end of this subsection.
\begin{lemma}\label{lem: same dynkin then distinguished}
Let $M$ be the Milnor fiber of $\widetilde{E}_7$ singularity $f$.
   Let $A=(a_1,\ldots,a_9)$ and $A'=(a'_1,\ldots,a'_9)$ be two bases of  $H_1(M;\Z)$ whose Seifert matrices coincide.
            Namely,
    \[
        a_i\bullet\var^{-1}(a_j)
        =
        a'_i\bullet\var^{-1}(a'_j) \;\;\; \textrm{for all} \; \; 1 \leq i,j \leq 9.
    \]
    If $A$ is  a distinguished basis of
    vanishing cycles of $f$, so is $A'$.
\end{lemma}

Together with Lemma \ref{lem: invariance under G}, it immediately implies that $\Pdi$ is invariant under the $G$-action.
\begin{cor}\label{cor: G invariance of dist basis}
    Let $A=(a_1,\ldots,a_9)$ be a distinguished basis of vanishing cycles
    of $f$.
    Then
    \[
        g\cdot A=(g_*a_1,\ldots,g_*a_9)
    \]
    is also a distinguished basis of vanishing cycles for every $g\in G$.
    In particular, if $\alpha\in\Pdi$, then $g_*\alpha\in\Pdi$ for every $g\in G$.
\end{cor}

Another application of Lemma \ref{lem: same dynkin then distinguished} is the following.
\begin{prop}\label{prop: figure 7 is distinguished basis}
    The tuple
    \[
        \big( \var(\alpha_1),\ldots,\var(\alpha_9) \big)
    \]
    is a distinguished basis of vanishing cycles.
\end{prop}

\begin{proof}
By Lemma~\ref{lem: same dynkin then distinguished}, it suffices to compare our
Coxeter--Dynkin diagram with that of a known distinguished basis.
Figure~2 of \cite{Ebe18} gives a distinguished basis whose Coxeter--Dynkin
diagram agrees with Figure~\ref{fig:dynkin}, with the same ordering and
convention.
\end{proof}

\begin{cor}\label{cor: Psi1 in Pdi}
    $\Psi\superparen{1} \subseteq \Pdi$.
\end{cor}
\begin{proof}
    By Proposition~\ref{prop: figure 7 is distinguished basis}, each \(\alpha_i\) is contained in \(\Pdi\).
    Since the classes \(\alpha_i\) are straight arcs and \(\Pdi\) is \(G\)-invariant by Corollary~\ref{cor: G invariance of dist basis}, the whole \(G\)-orbit \(\Psi\superparen{1}\) is contained in \(\Pdi\).
\end{proof}

\begin{prop}\label{prop: Psi2 Psi3 Xi1 in Pdi}
    $\Psi\superparen{2},\Psi\superparen{3},\Xi\superparen{1} \subseteq \Pdi$.
\end{prop}
\begin{proof}
    We use the braid group action on distinguished bases.
    If \(\var(\alpha_i)\) and \(\var(\alpha_{i+1})\) occur consecutively
    in a distinguished basis, then a Hurwitz move gives another
    distinguished basis in which \( \var(h_{\alpha_i}(\alpha_{i+1})) \) appears.     
    Hence \(h_{\alpha_i}(\alpha_{i+1})\in\Pdi\).

    Applying this to the distinguished basis from Proposition~\ref{prop: figure 7 is distinguished basis}, we obtain
    \[
        h_{\alpha_1}(\alpha_2)=\alpha_1+\alpha_2,\qquad
        h_{\alpha_6}(\alpha_7)=\alpha_6+\alpha_7,\qquad
        h_{\alpha_8}(\alpha_9)=\alpha_8+\alpha_9.
    \]
    From Figure~\ref{fig: dist basis}, we see that
    \(\alpha_6+\alpha_7\in\Psi\superparen{2}\) and
    \(\alpha_8+\alpha_9\in\Psi\superparen{3}\).
    Moreover, Figure~\ref{fig:var for reference loop} shows that
    \(\var(\alpha_1+\alpha_2)=[\Lambda]_a\), and hence
    \(\alpha_1+\alpha_2\in\Xi\superparen{1}\).

    Thus each of the three \(G\)-orbits $\Psi\superparen{2},\Psi\superparen{3},\Xi\superparen{1}$ contains an element of \(\Pdi\).
    Since \(\Pdi\) is \(G\)-invariant by Corollary~\ref{cor: G invariance of dist basis}, the whole orbits are contained in \(\Pdi\).
\end{proof}

\begin{proof}[Proof of Theorem~\ref{thm: candidate of Pdi}]
    The result follows immediately from Corollary~\ref{cor: Psi1 in Pdi} and Proposition~\ref{prop: Psi2 Psi3 Xi1 in Pdi}.
\end{proof}

It remains only to prove Lemma~\ref{lem: same dynkin then distinguished}.

\begin{proof}[Proof of Lemma~\ref{lem: same dynkin then distinguished}]
    We recall the notations introduced in Section~\ref{intro: backgrounds}.
    Let 
    \[
    \mathcal{B}:= \big\{ (u_1,\ldots,u_\mu) \in (\Delta_f^{[0]})^\mu \; \big| \; \Z \langle u_1,\ldots,u_\mu \rangle = H_1(M;\Z), \text{ and }\, s_{u_1}\cdots s_{u_\mu} = C \big\}
    \]
    where $s_u$ denotes the reflection with respect to the symmetric bilinear form $I_f^{[0]}$, and $C$ denotes the Coxeter element, or equivalently the even global monodromy.
    Let $\mathcal{B}^\mathrm{dist}$ denote the set of distinguished bases of vanishing cycles.
    Then there is a natural inclusion $\mathcal{B}^\mathrm{dist} \subseteq \mathcal{B}$.
    Kluitmann proved that this inclusion is an equality for simple elliptic singularities \cite{Klu87}.

    By assumption, \(A=(a_1,\ldots,a_9)\) is in \(\mathcal{B}^{\mathrm{dist}}\), and \(A'=(a'_1,\ldots,a'_9)\) is a basis of \(H_1(M;\Z)\) with the same Seifert matrix as \(A\).
    We claim that \(A'\in\mathcal{B}\).

    Since \(A\) and \(A'\) have the same Seifert matrix, the associated symmetrized forms also coincide.
    Hence each \(a'_i\) has square \(2\).
    For simple elliptic singularities, the even vanishing cycles coincide with the square-2 vectors \cite{Klu83}, so \(a'_i\in\Delta_f^{[0]}\) for every \(i\).
    
    It remains to check the Coxeter element condition.
    Let \(T:H_1(M;\Z)\to H_1(M;\Z)\) be the basis-change automorphism defined by \(T(a_i)=a'_i\).
    Since the Seifert matrices of \(A\) and \(A'\) coincide, \(T\) preserves the Seifert form, i.e., $V(a,b) = V(Ta,Tb)$ where $V$ denotes the Seifert form.
    Therefore 
    \[
        T s_{a_i} T^{-1}=s_{a'_i}
    \]
    for every \(i\).

    Moreover, the monodromy matrix is determined by the Seifert matrix; see, for example, \cite[Proposition 5.9]{Ebe07}.
    Hence the global monodromy has the same matrix with respect to the ordered bases \(A\) and \(A'\), which is equivalent to
    \[
        TCT^{-1}=C.
    \]
    Since \(A\in\mathcal{B}^{\mathrm{dist}}\subseteq\mathcal{B}\), we have $s_{a_1}\cdots s_{a_9}=C$.
    Thus
    \[
        s_{a'_1}\cdots s_{a'_9}
        =
        T(s_{a_1}\cdots s_{a_9})T^{-1}
        =
        TCT^{-1}
        =
        C.
    \]
    Therefore \(A'\in\mathcal{B}\).
    By Kluitmann's theorem, \(\mathcal{B}=\mathcal{B}^{\mathrm{dist}}\), and hence \(A'\) is a distinguished basis of vanishing cycles.
\end{proof}    

\subsection{Vanishing cycles in the root system of \texorpdfstring{$\widetilde{E}_7$}{E7} Milnor fiber}\label{van}

In the previous subsection, we proved that
\[
\Psi\superparen{1} \cup \Psi\superparen{2} \cup \Psi\superparen{3} \cup \Xi\superparen{1}
\subseteq \Pdi \subseteq \Pva.
\]
In this subsection, we determine the full set \(\Pva\). 
Recall from Theorem~\ref{thm: real root classification} that the real roots are given by
\[
\Pre = \Psi \cup \Xi \qquad 
\text{where } \Psi = \textstyle\bigcup_{4 \nmid m} \Psi\superparen{m} \;\;\text{and}\;\; \Xi = \textstyle\bigcup_{2 \nmid m} \Xi\superparen{m}.
\]
Thus it remains to decide which of these real roots correspond to vanishing cycles.

\begin{thm}\label{thm: Pva classification}
We have
\[
\Pva
=
\Psi \cup \Xi\superparen{1}.
\]
\end{thm}

The proof is divided into two parts. 
First, we show that all real roots in the straight-arc families correspond to vanishing cycles. 
Then we show that, among the arcset families, only the unprolonged family \(\Xi\superparen{1}\) contributes vanishing cycles.

\begin{prop}\label{prop: Psi in Pva}
    We have
    \[
    \Psi\superparen{m} \subseteq \Pva
    \]
    for every \(m\geq 1\) with \(4\nmid m\).
\end{prop}

\begin{proof}
Let \(\alpha \in \Psi\superparen{1}\). 
The cases \(m=1,2,3\) have already been obtained in Theorem~\ref{thm: candidate of Pdi}, and we prove the remaining cases by induction.
We first record the intersection numbers
\[
\var(\alpha)\bullet \alpha = 1,\qquad
\var(\alpha)\bullet C\alpha = -1,\qquad
\var(\alpha)\bullet C^2\alpha
=
\var(\alpha)\bullet C^3\alpha
=
0.
\]
Using these and the Picard--Lefschetz formula~\eqref{eq:PLarc}, we obtain for $d \ge 1$
\begin{align*}
    h_{C^3\alpha + \alpha}(\alpha\superparen{4d-1})
    &=
    \alpha\superparen{4d-1}
    +(0-(-1))(C^3\alpha+\alpha)
    =
    \alpha\superparen{4d+1}, \\
    h_{\alpha\superparen{4d+1}}(C\alpha)
    &=
    C\alpha +(0-(-1))\alpha\superparen{4d+1}
    =
    \alpha\superparen{4d+2}, \\
    h_{\alpha\superparen{4d+2}}(C^2\alpha)
    &=
    C^2\alpha +(0-(-1))\alpha\superparen{4d+2}
    =
    \alpha\superparen{4d+3}.
\end{align*}
Here \(C^3\alpha+\alpha\in\Psi\superparen{2}\subseteq\Pva\), and \(C\alpha,C^2\alpha\in\Psi\superparen{1}\subseteq\Pva\). 
Picard--Lefschetz transformations preserve the set of vanishing cycles. 
Starting from the base case \(\alpha\superparen{3}\in\Psi\superparen{3}\subseteq\Pva\), this proves inductively that
\(
\alpha\superparen{m}\in\Pva
\)
for every \(m\geq 1\) with \(4\nmid m\). 
Hence \(\Psi\superparen{m}\subseteq\Pva\) for every \(m\geq 1\) with \(4\nmid m\).
\end{proof}

\begin{prop}\label{prop: Xi not Pva}
    We have
    \[
    \Xi\superparen{m}\cap \Pva=\varnothing
    \]
    for every \(m\geq 2\).
\end{prop}

\begin{proof}
    A vanishing cycle of a two-variable singularity admits a simple closed curve representative.
    We show that, for every \(\alpha\in\Xi\superparen{1}\), the absolute homology class
    \(\var(\alpha\superparen{m})\) cannot have such a representative when \(m\geq 2\).

    Let \(\widetilde{M}\) be the closed surface obtained by gluing disks to the boundary components of \(M\), and let $ i:M\rightarrow \widetilde{M}$ be the inclusion.
    If \(\var(\alpha)\in H_1(M;\Z)\) is represented by a simple closed curve, then
    \(i_*\var(\alpha)\in H_1(\widetilde{M};\Z)\) is represented by the same curve.

    We claim that
    \[
    i_*\var(\alpha\superparen{m})
    =
    m\,i_* \var(\alpha) \ne 0
    \]
    in \(H_1(\widetilde{M};\Z)\) for every $\alpha \in \Xi\superparen{1}$, $m \ge 1$.
    Indeed, after capping the boundary components of \(M\), the oriented \(1\)-cycle \(\Lambda + \rho(\Lambda)\) bounds a subsurface of \(\widetilde{M}\); see Figure~\ref{fig:straight lines}. 
    Hence
    \(
    i_*\bigl([\Lambda]_a+\rho_*[\Lambda]_a \bigr)=0,
    \)
    which gives 
    \(
    i_*[\Lambda]_a=i_*(C[\Lambda]_a).
    \)
    Since the \(G\)-action commutes with \(C\) and with \(\var\), the first equality follows.
    Moreover, \(i_*[\Lambda]_a\) is represented by a nonseparating simple closed
    curve in \(\widetilde{M}\), and hence is nonzero. By \(G\)-invariance, this
    implies \(i_*\var(\alpha)\neq0\) for every \(\alpha\in\Xi\superparen{1}\), and
    therefore \(m\,i_*\var(\alpha)\neq0\).

    We recall that a nonzero first homology class \(u\) of a closed oriented surface can be represented by a simple closed curve if and only if \(u\) is primitive \cite{Mey76,Sch76}.
    In our case, \(i_*\var(\alpha\superparen{m})=m\,i_*\var(\alpha)\) is nonzero and non-primitive
    for \(m\geq2\). Therefore it cannot be represented by a simple closed curve.
    Consequently, \(\var(\alpha\superparen{m})\) is not a vanishing cycle, and hence
    \(
    \Xi\superparen{m}\cap\Pva=\varnothing
    \)
    for every \(m\geq 2\).
\end{proof}

\begin{proof}[Proof of Theorem~\ref{thm: Pva classification}]
    The inclusion
    \[
    \left( \textstyle\bigcup_{4\nmid m}\Psi\superparen{m} \right)
    \cup
    \Xi\superparen{1}
    \subseteq
    \Pva
    \]
    follows from Proposition~\ref{prop: Psi in Pva} and Theorem~\ref{thm: candidate of Pdi}.
    The reverse inclusion follows from the classification of real roots together with Proposition~\ref{prop: Xi not Pva}, which excludes all arcset families \(\Xi\superparen{m}\) with \(m\geq 2\).
\end{proof}

As a byproduct of the proof of Proposition~\ref{prop: Xi not Pva},
we obtain the following corollary.
\begin{cor}
No element of $\;\var(\Pim)$ is an odd vanishing cycle.
\end{cor}

\subsection{The vanishing cycles that occur in some distinguished basis}\label{dis}

In Section~\ref{sec: van and dis}, we have observed that
\[
    \Psi\superparen{1}\cup\Psi\superparen{2}\cup\Psi\superparen{3}
    \cup\Xi\superparen{1}
    \subseteq\Pdi.
\]
In this subsection, we prove that this inclusion is an equality.
\begin{thm}\label{thm: main of em section}
We have
\[
    \Pdi
    =
    \Psi\superparen{1}\cup\Psi\superparen{2}\cup\Psi\superparen{3}
    \cup\Xi\superparen{1}.
\]
\end{thm}

In Section~\ref{van}, we have already shown that the elements of
\(\var(\Xi\superparen{m})\) with \(m\geq2\) are not vanishing cycles.
Thus it remains to prove that
\(\Psi\superparen{m}\cap\Pdi=\varnothing\) for every \(m\geq5\) with
\(4\nmid m\).
It is enough to show that \([L]\superparen{m}\notin\Pdi\) for every such \(m\):
indeed, if \([L]\superparen{m}\in\Pdi\), then
\(\Psi\superparen{m}\subseteq\Pdi\) by Corollary~\ref{cor: G invariance of dist basis}.

We begin with a simple necessary condition for a class to lie in \(\Pdi\).

\begin{prop}\label{prop: strategy for dis}
Suppose \(\beta\in\Pdi\).
Then there exist \(\zeta_1,\ldots,\zeta_8\in\Pva\) such that
\(\zeta_1,\ldots,\zeta_8\) are linearly independent in
\(H_1(M,\partial M;\Z)\), and
\[
    \var(\beta)\bullet\zeta_i=0
    \quad
    \text{for every } i=1,\ldots,8.
\]
\end{prop}
\begin{proof}
Since \(\beta\in\Pdi\), there is a distinguished basis of vanishing cycles
which contains \(\var(\beta)\) as one of its members.
After applying a braid group action, we may assume that \(\var(\beta)\) is the
last element of the basis.
Write the resulting distinguished basis as
\(
    A=(a_1,\ldots,a_8,\var(\beta)),
\)
and set \(\zeta_i:=\var^{-1}(a_i) \in \Pva\).
Since \(\var\) is an isomorphism and \(A\) is a basis of \(H_1(M;\Z)\),
the elements \(\zeta_1,\ldots,\zeta_8\) are linearly independent in
\(H_1(M,\partial M;\Z)\).
Since the basis is distinguished, we have
\(\var(\beta)\bullet\zeta_i=0\) for every \(i=1,\ldots,8\).
\end{proof}

We now collect the possible candidates for the elements \(\zeta_i\) in
Proposition~\ref{prop: strategy for dis}.
For \(m\geq1\), define
\[
    Z_m:=
    \{\alpha\in\Pva \mid \var([L]\superparen{m})\bullet\alpha=0\}.
\]
We will prove that, for every \(m\geq5\) with \(4\nmid m\), there exist
\(\zeta_1,\ldots,\zeta_7\in Z_m\) such that
\(Z_m\subseteq\Z\langle\zeta_1,\ldots,\zeta_7\rangle\).
Then Proposition~\ref{prop: strategy for dis} implies that
\([L]\superparen{m}\notin\Pdi\).

The following lemma is the first step: it rules out all straight-arc candidates
whose projection has a nonzero \(e_2\)-component.

\begin{lemma}\label{lem: non-horizontal straight arcs}
Let \(\alpha\in\Psi\cap\pi_*^{-1}(b)\), where
\(b=b_1e_1+b_2e_2\) with \(b_2\neq0\). Then
\begin{enumerate}
    \item[\textup{(i)}]
    \(\var([L]\superparen{4d})\bullet\alpha\neq0\) for every \(d\geq1\).

    \item[\textup{(ii)}]
    \(\var([L]\superparen{m})\bullet\alpha\neq0\) for every \(m\geq5\) with
    \(4\nmid m\).
\end{enumerate}
\end{lemma}

\begin{figure}
    \centering
    \includegraphics[width=1\linewidth]{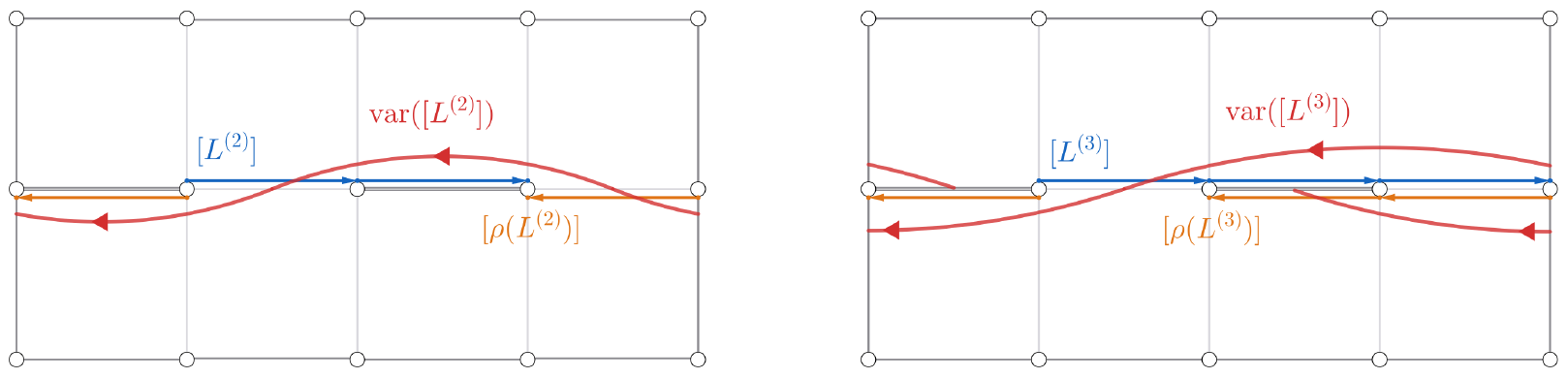}
    \caption{Variation images of $L\superparen{2}$ and $L\superparen{3}$.}
    \label{fig: var image of proloned arc}
\end{figure}

\begin{proof}
For \textup{(i)}, recall that
\(\var([L]\superparen{4})=[\Lambda]_a\superparen{2}
=-\rho_*[\Lambda]_a+[\Lambda]_a\).
Choose an arc \(\ell\subset M\) representing \(\alpha\) such that \(\ell\)
intersects \(\Lambda\cup\overline{\rho(\Lambda)}\) transversely and all
intersection signs are the same. Since \(\Lambda\cup\overline{\rho(\Lambda)}\)
passes horizontally through all eight squares of the polygonal model and
\(b_2\neq0\), the arc \(\ell\) cannot be disjoint from it. Hence
\(\var([L]\superparen{4})\bullet\alpha\neq0\). Since
\(\var([L]\superparen{4d})=d\,\var([L]\superparen{4})\), this proves
\textup{(i)}.

For \textup{(ii)}, write \(m=4d+j\), where \(d\geq1\) and
\(j\in\{1,2,3\}\). Then
\(\var([L]\superparen{m})=d[\Lambda]_a\superparen{2}
+\var([L]\superparen{j})\). We can choose a loop \(\lambda\subset M\)
representing \(\var([L]\superparen{j})\) in an arbitrarily narrow region near
the middle horizontal line of the polygonal model, so that its intersections
with \(\ell\) have the same sign as those of
\(\Lambda\cup\overline{\rho(\Lambda)}\) with \(\ell\); see
Figure~\ref{fig: var image of proloned arc}. Therefore
\(\var([L]\superparen{4d+j})\bullet\alpha\) is a nonzero sum of intersection
numbers of the same sign. This proves \textup{(ii)}.
\end{proof}

We next prove the analogous exclusion for arcsets.

\begin{lemma}\label{lem: non-horizontal arcsets}
Let \(\alpha\in\Xi\superparen{1}\cap\pi_*^{-1}(b)\), where
\(b=b_1e_1+b_2e_2\) with \(b_2\neq0\). Then
\begin{enumerate}
    \item[\textup{(i)}]
    \(\var([L]\superparen{4d})\bullet\alpha\neq0\) for every \(d\geq1\).

    \item[\textup{(ii)}]
    \(\var([L]\superparen{m})\bullet\alpha\neq0\) for every \(m\geq5\) with
    \(4\nmid m\).
\end{enumerate}
\end{lemma}

\begin{proof}
Since \(\alpha\in\Xi\superparen{1}\), it is more convenient to compute the
intersection number using Lemma~\ref{lem:paircom}:
\[
    \var([L]\superparen{m})\bullet\alpha
    =
    \var(\alpha)\bullet\rho_*[L]\superparen{m}.
\]

For \textup{(i)}, choose a loop \(\lambda\subset M\) representing
\(\var(\alpha)\) such that \(\lambda\) intersects
\(\Lambda\cup\overline{\rho(\Lambda)}\) transversely and all intersection signs
are the same. Since \(b_2\neq0\), this intersection is nonempty. Also,
\([\Lambda]=-[\rho(\Lambda)]=\rho_*[L]\superparen{4}\) in relative homology.
Hence \(\var(\alpha)\bullet\rho_*[L]\superparen{4}\neq0\), and therefore
\(\var([L]\superparen{4d})\bullet\alpha\neq0\) for every \(d\geq1\).

For \textup{(ii)}, write \(m=4d+j\), where \(d\geq1\) and
\(j\in\{1,2,3\}\). We keep the loop \(\lambda\) fixed. In the polygonal model,
\(\rho(L\superparen{4d+j})\) is obtained from \(\rho(L\superparen{4d})\) by
continuing the same prolonged arc, and the newly added intersections with
\(\lambda\) all have the same sign as the previous ones. Hence
\[
    \left|
    \var(\alpha)\bullet\rho_*[L]\superparen{4d}
    \right|
    \leq
    \left|
    \var(\alpha)\bullet\rho_*[L]\superparen{4d+j}
    \right|.
\]
Since the left-hand side is nonzero by \textup{(i)}, so is the right-hand side. 
Thus we get
\(\var([L]\superparen{m})\bullet\alpha\neq0\).
\end{proof}

The previous two lemmas imply the following useful restriction on \(Z_m\).

\begin{cor}\label{cor: property of Zm}
Let \(m\geq4\). If \(\alpha\in Z_m\), then
\(\pi_*(\alpha)\in\Z\langle e_1\rangle\).
In particular,
\[
    Z_m
    \subseteq
    \Z\langle K\cdot [L],\var^{-1}([\Lambda]_a),C\,\var^{-1}([\Lambda]_a)\rangle .
\]
\end{cor}

\begin{proof}
By the description of \(\Pva\) in Subsection~\ref{van}, every element of
\(Z_m\subseteq\Pva\) lies in \(\Psi\cup\Xi\superparen{1}\).
The previous two lemmas rule out all such elements whose projection has a
nonzero \(e_2\)-component. Hence \(\pi_*(\alpha)\in\Z\langle e_1\rangle\).
The second statement follows from the description of the horizontal classes in
Section~\ref{section: classification of roots}; in particular, the horizontal
radical direction is generated by the classes in \(K\cdot[L]\).
\end{proof}

For notational simplicity, set
\[
\begin{gathered}
\beta_1=[h^{-1}(L)],\quad
\beta_2=[L],\quad
\beta_3=[h(L)],\quad
\beta_4=[\rho^2(L)],\\
\beta_5=[hv(L)],\quad
\beta_6=[v(L)],\quad
\beta_7=[vh(L)],\quad
\beta_8=[v^{-1}(L)],\\
\beta_9=\var^{-1}([\Lambda]_a),\quad
\beta_{10}=C\,\var^{-1}([\Lambda]_a).
\end{gathered}
\]
Then Corollary~\ref{cor: property of Zm} says that
\[
    Z_m\subseteq\Z\langle\beta_1,\ldots,\beta_{10}\rangle .
\]
We now prove the key proposition needed for Theorem~\ref{thm: main of em section}.

\begin{prop}\label{prop: rank bound for Zm}
Let \(d\geq1\). Then
\[
\begin{aligned}
Z_{4d+1}
&\subseteq
\Z\langle\beta_1,\beta_4,\beta_5,\beta_6,\beta_7,\beta_8,\beta_9\rangle,\\
Z_{4d+2}
&\subseteq
\Z\langle\beta_1,\beta_3,\beta_5,\beta_6,\beta_7,\beta_8,\beta_9\rangle,\\
Z_{4d+3}
&\subseteq
\Z\langle\beta_3,\beta_4,\beta_5,\beta_6,\beta_7,\beta_8,\beta_9\rangle.
\end{aligned}
\]
\end{prop}
\begin{proof}
A direct computation gives
\[
\begin{gathered}
\var([L])\bullet\beta_2=1,\quad
\var([L])\bullet\beta_3=-1,\\
\var([L]\superparen{2})\bullet\beta_2=1,\quad
\var([L]\superparen{2})\bullet\beta_4=-1,\\
\var([L]\superparen{3})\bullet\beta_2=1,\quad
\var([L]\superparen{3})\bullet\beta_1=-1,
\end{gathered}
\]
and all the other intersections with the \(\beta_j\)'s are zero.
We also use the following observations:
\begin{itemize}
    \item[(i)] $\var(R_1) \bullet \beta_j = 0$ for each $j=1,\ldots,10$.
    \item[(ii)] $R_1 = \beta_1 + \beta_2 + \beta_3 + \beta_4 = \beta_5 + \beta_6 + \beta_7 + \beta_8 = \beta_9 + \beta_{10}$.
\end{itemize}
Let \(\eta\in Z_{4d+1}\). By Corollary~\ref{cor: property of Zm}, write
\(\eta=\sum_{j=1}^{10}c_j\beta_j\). Since the \(4d\)-part contributes only a
multiple of \(\var(R_1)\), the condition
\(\var([L]\superparen{4d+1})\bullet\eta=0\) is equivalent to
\(\var([L])\bullet\eta=0\) by (i), hence to \(c_2=c_3\). Therefore
\[
    \eta\in
    \Z\langle
    \beta_1,\beta_2+\beta_3,\beta_4,\beta_5,\ldots,\beta_{10}
    \rangle.
\]
Note that $\beta_2 +\beta_3 = \beta_5 + \beta_6 + \beta_7 + \beta_8 - \beta_1 - \beta_4$ and $\beta_{10} = \beta_5 + \beta_6 + \beta_7 + \beta_8 - \beta_9$ by observation (ii). Thus, we obtain
$Z_{4d+1} \subseteq \Z \langle \beta_1,\beta_4,\beta_5,\beta_6,\beta_7,\beta_8,\beta_9 \rangle$.

The cases \(Z_{4d+2}\) and \(Z_{4d+3}\) are identical. The corresponding
conditions are \(c_2=c_4\) and \(c_2=c_1\), respectively. Using \textup{(ii)}
again, these give the remaining two inclusions.
\end{proof}

\begin{cor}\label{cor: high straight arcs not distinguished}
For every \(m\geq5\) with \(4\nmid m\), we have
\[
    \Psi\superparen{m}\cap\Pdi=\varnothing .
\]
\end{cor}

\begin{proof}
By Proposition~\ref{prop: rank bound for Zm}, the set \(Z_m\) is contained in a
\(\Z\)-module generated by seven elements.
If \([L]\superparen{m}\in\Pdi\), then Proposition~\ref{prop: strategy for dis}
would give eight linearly independent elements of \(Z_m\), a contradiction.
Thus \([L]\superparen{m}\notin\Pdi\).
Since \(\Psi\superparen{m}=G\cdot [L]\superparen{m}\) and \(\Pdi\) is
\(G\)-invariant (Corollary~\ref{cor: G invariance of dist basis}), the result follows.
\end{proof}

\begin{proof}[Proof of Theorem~\ref{thm: main of em section}]
We already know that
\(\Psi\superparen{1}\cup\Psi\superparen{2}\cup\Psi\superparen{3}
\cup\Xi\superparen{1}\subseteq\Pdi\).
Conversely, since \(\Pdi\subseteq\Pva=\Psi\cup\Xi\superparen{1}\), the only
remaining possible elements are those in \(\Psi\superparen{m}\) with
\(m\geq5\) and \(4\nmid m\). These are excluded by
Corollary~\ref{cor: high straight arcs not distinguished}.
\end{proof}

\section{Categorical interpretation through mirror}\label{sec: category}

\subsection{Tubular weighted projective lines}

We briefly recall the notation and results on tubular weighted projective
lines that will be used below, following \cite[Section~2]{BG12}.
For further details and proofs, we refer the reader to \cite{GL87} and \cite{LM93}.

Let
\[
\mathbb X=\mathbb P^1_{4,4,2}.
\]
The category \(\operatorname{Coh}(\mathbb X)\) of coherent sheaves on \(\mathbb X\) is hereditary abelian, 
and its Grothendieck group is a free abelian group of rank
\[
\mathrm{rank}\, K_0(\mathbb X)
=
2+(4-1)+(4-1)+(2-1)
=
9.
\]
The Euler form is
\[
\langle [E],[F]\rangle
=
\dim\Hom_{\mathbb X}(E,F)
-
\dim\Ext^1_{\mathbb X}(E,F).
\]

Let \(\tau\) denote the
Auslander--Reiten translation on \(\operatorname{Coh}(\mathbb X)\).
It is given by
\(
\tau E=E(\vec\omega)=E\otimes\mathcal O(\vec\omega),
\)
where \(\vec\omega\) is the dualizing element. 
We also write \(\tau\) for the induced automorphism of \(K_0(\mathbb X)\). 
In the tubular case, rank and degree of $\mathbf{e}$ are given by
\[
\rk \mathbf e
=
\langle \mathbf e,\mathbf h_\infty\rangle,
\qquad
\deg \mathbf e
=
\langle \mathbf h_0,\mathbf e\rangle,
\]
where \(\mathbf h_\infty\in K_0(\mathbb X)\) denotes the class of a simple
sheaf supported at an ordinary point, and
\(
\mathbf h_0
=
\textstyle\sum_{m=0}^{3}[\mathcal O(m\vec\omega)].
\)
These determine the positivity convention
\[
\mathbf e\succ0
\quad \Longleftrightarrow\quad
\rk\mathbf e>0
\quad\text{or}\quad
\bigl(\rk\mathbf e=0\text{ and }\deg\mathbf e>0\bigr),
\]
as well as the slope
\[
\operatorname{slope}(\mathbf e)
=
\frac{\deg\mathbf e}{\rk\mathbf e}
\in \mathbb{Q}_\infty := \mathbb Q\cup\{\infty\}.
\]

For \(q\in\mathbb Q_\infty\), let \(\mathcal C_q\) denote the subcategory of
semistable coherent sheaves of slope \(q\).
Since \(\mathbb X\) is tubular, each \(\mathcal C_q\) is preserved by
\(\tau\) and is equivalent to the category \(\mathcal C_\infty\).
Every indecomposable coherent sheaf belongs to one of the
\(\mathcal C_q\).
A positive class \(\mathbf e\in K_0(\mathbb X)\) is called a positive root if
\(\mathbf e=[E]\) for some indecomposable
\(E\in\operatorname{Coh}(\mathbb X)\).
We call \(\mathbf e\in K_0(\mathbb X)\) a root if either
\(\mathbf e\) or \(-\mathbf e\) is a positive root.

In the tubular case, positive roots admit the following numerical
characterization.
\begin{thm}[{\cite[Theorem~2.5]{BG12}}]
A positive class \( \mathbf{e} \in K_0(\mathbb X)\) is a root if and only if \(\langle \mathbf{e} , \mathbf{e} \rangle \in \{0,1\}\).
\end{thm}

A root \(\mathbf e\) is called real or isotropic according as
\(
\langle\mathbf e,\mathbf e\rangle=1
\)
or
\(
\langle\mathbf e,\mathbf e\rangle=0,
\)
respectively.
A root \(\mathbf e\) is called a Schur root if
\(\mathbf e=\pm[E]\) for some indecomposable \(E\) satisfying
\(\operatorname{End}_{\mathbb X}(E)\cong\mathbb C\).
For a root $\mathbf e$ of slope $q$, let
$\tau^{\mathbb Z}\mathbf e=\{\tau^i\mathbf e\mid i\in\mathbb Z\}$.
Its cardinality divides $4$.
If $\mathbf e$ is positive, its quasi-length
$\operatorname{ql}(\mathbf e)$ is defined by
\[
\sum_{\mathbf e'\in\tau^{\mathbb Z}\mathbf e}\mathbf e'
=\operatorname{ql}(\mathbf e)\mathbf h_q,
\]
where $\mathbf h_q=b(q)\mathbf h_0+a(q)\mathbf h_\infty$,
with $q=a(q)/b(q)$, $\gcd(a(q),b(q))=1$, and $b(q)\geq0$.
By convention, a negative root $-\mathbf e$ has the same slope
and quasi-length as the corresponding positive root $\mathbf e$.

\begin{prop}[{\cite[Proposition~2.9]{BG12}}]
For a positive class \(\mathbf e\in K_0(\mathbb X)\), the following are
equivalent:
\begin{enumerate}
    \item \(\mathbf e\) is a real Schur root.
    \item \(\mathbf e=[E]\) for some indecomposable rigid
    \(E\in\operatorname{Coh}(\mathbb X)\).
    \item \(\langle\mathbf e,\mathbf e\rangle=1\) and
    \(\mathrm{ql}(\mathbf e)<|\tau^{\mathbb Z}\mathbf e|\).
\end{enumerate}
\end{prop}

\subsection{Comparison of the two root systems}

The preceding discussion allows us to compare the structure of
the root system arising from the tubular weighted projective line
\(\mathbb X=\mathbb P^1_{4,4,2}\) (B-side) and from the simple elliptic singularity
\(f(x,y)=x^4+y^4\) (A-side). The main correspondences are summarized in
Table~\ref{tab:comparison}.

\begin{table}[ht]
\centering
\small
\renewcommand{\arraystretch}{1.3}
\setlength{\tabcolsep}{4pt}

\begin{tabular}{
|>{\raggedright\arraybackslash}
p{0.19\textwidth}
|>{\centering\arraybackslash}
p{0.37\textwidth}
|>{\centering\arraybackslash}
p{0.37\textwidth}|}
\hline

\textbf{Feature}
&
B-side 
&
A-side 
\tabularnewline
\hline \hline

Category
&
 \(D^b\operatorname{Coh}(\mathbb{X})\)
&
 \(D^bFS(f)\)
\tabularnewline
\hline

Grothendieck group
&
 \(K_0(\mathbb{X})\)
&
 \(H_1(M;\mathbb Z) \xrightarrow[\simeq]{\var^{-1}} H_1(M,\partial M;\mathbb Z)\)
\tabularnewline
\hline

Rank of \(K_0\)
&
 \(9 = 2 + (4-1) +(4-1) + (2-1)\)
&
 \(9 = \) Milnor number of \(f\)
\tabularnewline
\hline

Euler form
&
 \(\langle [E],[F]\rangle = \dim \Hom(E,F) - \dim \Ext^1(E,F) \)
&
 \(
\langle\alpha,\beta\rangle
= \var(\alpha) \bullet \beta
\)
\tabularnewline
\hline

Translation in \(K_0\)
&
 \(\tau\)
&
 \(C=-\rho_*\)
\tabularnewline
\hline

Positivity in \(K_0\)
&
 \(
\mathbf{e} \succ 0 :\Leftrightarrow \; \rk \mathbf{e}>0 \,\text{ or }\, (\rk \mathbf{e}=0 \;\&\; \deg \mathbf{e} >0)
\)
&
 ---
\tabularnewline
\hline

Roots
&
 \(
\{\mathbf{e} = \pm [E] \mid E \text{ indecomposable} \}
\)
&
 ---
\tabularnewline
\hline

Real roots
&
 \(
\{ \mathbf{e} \mid \langle \mathbf{e},\mathbf{e} \rangle = 1  \}
\)
&
 \(
\Pre = \Gamma_{[0]} \cdot \{\alpha_1,\ldots,\alpha_9\} =  \{ \alpha \mid \langle \alpha,\alpha \rangle = 1 \}
\)
\tabularnewline
\hline

Radical 
&
 \(
\{ \mathbf{e} \mid \langle \mathbf{e},\mathbf{e} \rangle = 0  \} \cong \Z^2
\)
&
 \(\Pim \cup \{0\} = \{ \alpha \mid \langle \alpha,\alpha \rangle = 0 \} \cong \Z^2 \)
\tabularnewline
\hline

Basis of radical
&
 \(
 \mathbf{h}_0, \mathbf{h}_\infty  
\)
&
 \( R_1, R_2 \)
\tabularnewline
\hline

Lattice projection
&
 \(
\mathbf{e} \mapsto ( \rk \mathbf{e} , \deg \mathbf{e} ) \in \Z^2
\)
&
 \(\alpha \mapsto \pi_*(\alpha) \in H_1(N,\partial N ;\Z) =\Z\langle e_1,e_2\rangle\) 
\tabularnewline
\hline

Slope
&
 \( \deg \mathbf{e} / \rk \mathbf{e} \in \mathbb Q \cup \{\infty\} \)
&
 slope of arcs on the torus \(N\)
\tabularnewline
\hline

Length of \newline a real root
&
 \(\mathrm{ql}(\mathbf{e})\)
&
 \(\operatorname{length}(\alpha)=m\;\)
if \(\alpha\in\Psi\superparen{m}\) or \(\alpha\in\Xi\superparen{m}\)
\tabularnewline
\hline

Translation period
&
 \(|\tau^{\mathbb Z}\mathbf{e}|\) divides \( 4=\operatorname{lcm}(4,4,2)\), and
\newline
\(|\tau^{\mathbb Z}\mathbf{e}|=1\) only for radical classes. $\hspace{4mm}$
&
 \(4\) for \(\Psi\), \(2\) for \(\Xi\), and \(1\) for \(\Pim\).
\tabularnewline
\hline

Classes of \newline exceptional objects
&
 Real Schur roots  \newline
\(
= \{ \mathbf{e} = \pm [E] \mid \langle \mathbf{e},\mathbf{e} \rangle =1,\; \Ext^1(E,E) = 0 \} 
\)
&
 \(\Phi_{\mathrm{dis}}\)
\tabularnewline
\hline

Classification of \newline exceptional classes
&
 \(\left\{
\mathbf{e} \mid
\langle \mathbf{e},\mathbf{e}\rangle=1,\;
\mathrm{ql}(\mathbf{e})<|\tau^{\mathbb Z}\mathbf{e}|
\right\}\)
&
 \(\Psi^{(1)}\cup\Psi^{(2)}
 \cup\Psi^{(3)}\cup\Xi^{(1)}\)
\tabularnewline
\hline

Geometric \newline representatives
&
 --- 
&
 \(
\Psi^{(1)}:\ \alpha=[\ell] \text{ for some arc }\ell\hookrightarrow M,
\)

\(
\Xi^{(1)}:\ \alpha\neq[\ell] \text{ for any arc }\ell\hookrightarrow M\;\;\;\;\;
\)
\tabularnewline
\hline

Odd vanishing cycles
&
 ---
&
 \(\Phi_{\mathrm{dis}}
 \subsetneq\Phi_{\mathrm{van}}
 \subsetneq\Phi_{\mathrm{re}}\)
\tabularnewline
\hline

\end{tabular}

\caption{Correspondence between the tubular structure of coherent sheaves on
\(\mathbb X=\mathbb P^1_{4,4,2}\) and the geometric description of
the root system of \(f(x,y)=x^4+y^4\).}
\label{tab:comparison}
\end{table}

The first point to note is the parallel role of slope on the two sides.
On the B-side, a slope \(q=a/b\in\mathbb Q_\infty\) determines the primitive isotropic class
\[
\mathbf h_q=b\mathbf h_0+a\mathbf h_\infty
\]
in the rank-two radical. In our polygonal model, the same parameter
space \(\mathbb Q_\infty\) is realized geometrically by primitive directions in
\(H_1(N,\partial N;\mathbb Z)\cong\mathbb Z^2\).
Thus the notion of slope on the B-side has a natural geometric
counterpart on the A-side, namely the slope of an arc on the quotient torus.

The A-side, however, carries additional geometric information
which is not visible in the tube-theoretic description on the B-side.
Every root is represented either by a prolonged straight arc or by a prolonged arcset.
Moreover, the two orbit types are distinguished not only by their $C$ periods,
but also by the topology of their geometric representatives:
the classes in \(\Psi^{(1)}\) are represented by embedded
straight arcs, whereas no class in \(\Xi^{(1)}\) can be represented by a
single embedded connected arc. 

The translation and length structures also agree closely.
The class of an indecomposable object of quasi-length \(m\)
in a tube is obtained by summing \(m\) consecutive
\(\tau\)-translates of the class of a simple object in the tube.
This is the categorical counterpart of the
prolongation formula
\[
[\ell^{(m)}]
=
[\ell]+C[\ell]+\cdots+C^{m-1}[\ell].
\]
It is important that the prolongation is defined geometrically.
If \(\ell\) is a lift of a loop \(\gamma\) on \(N\), then
\(\ell^{(m)}\) is obtained by lifting the \(m\)-fold concatenation
\(\gamma^{(m)}\). Thus the prolongation is defined geometrically, 
and the formula above follows from this construction.

This parallelism becomes particularly transparent for real Schur roots.
In a tube of rank \(r\), a real Schur root is represented by an
indecomposable object of quasi-length strictly smaller than \(r\).
Hence, at each slope, the two rank-\(4\) tubes contribute quasi-lengths
\(1,2,3\), while the rank-\(2\) tube contributes only quasi-length
\(1\). This agrees precisely with our classification
\[
\Phi_{\mathrm{dis}}
=
\Psi^{(1)}\cup\Psi^{(2)}\cup\Psi^{(3)}\cup\Xi^{(1)}.
\]
There is, however, additional information on the singularity side.
The intermediate set
\[
\Phi_{\mathrm{dis}}
\subsetneq
\Phi_{\mathrm{van}}
\subsetneq
\Phi_{\mathrm{re}}
\]
records which real roots correspond to odd vanishing cycles of the
original two-variable Milnor fiber. This distinction is not visible
from the root-theoretic structure of \(K_0(\mathbb X)\) alone.

There is one subtle point in the above identification with real Schur roots.
A distinguished basis of vanishing cycles determines a full exceptional
collection in the Fukaya--Seidel category, and hence every class in
\(\Phi_{\mathrm{dis}}\) is represented by an exceptional object.
The converse, however, does not follow straightforwardly from definitions: an exceptional object in a
triangulated category need not a priori occur in a full exceptional
collection. 
In the present case, the equivalence with $D^b\operatorname{Coh}(\mathbb X)$
allows us to use the completion property for exceptional objects
on a weighted projective line \cite{Mel95}.
Moreover, the braid group action together with shifts is transitive
on full exceptional collections.
Since mutations of exceptional collections correspond on $K_0$
to braid moves on distinguished bases up to signs, we obtain
\[
\Phi_{\mathrm{dis}}
=
\{\var^{-1}([E])\mid E\in D^bFS(f)\text{ is exceptional}\}.
\]
Thus the real Schur roots on the B-side correspond precisely to
the distinguished vanishing cycles in our geometric model.

We also emphasize that the root system on the A-side is defined from
the monodromy group action of the stabilized even singularity, rather
than from classes of indecomposable objects of the Fukaya--Seidel
category. For the present simple elliptic singularity, the resulting
set of real roots coincides with the set of square-\(2\) classes,
and the comparison above shows that these real roots are represented
by indecomposable objects under mirror symmetry. 
This raises, for a general isolated singularity, the natural question of whether 
such real roots are always categorical roots in this sense.

\appendix
\section{Stabilization and sign conventions}\label{appendix: stabilization}

The identification of the Milnor lattices of $f$ and $f\boxplus z^2$
is standard in singularity theory.
We briefly recall it here to clarify the sign conventions.
The main references of this appendix are Section~2.7 of \cite{AGV2} and Section~10.1 of \cite{HerLar26}. 

Let $f\colon(\mathbb C^n,0)\to(\mathbb C,0)$ be an isolated hypersurface
singularity and let $g=f\boxplus z^2$ be its stabilization.
Write $H_f=\widetilde H_{n-1}(M_f;\mathbb Z)$ and denote the classical
Seifert form by $\mathcal L_f(a,b)=\var^{-1}(a)\bullet b$.
Note that the Milnor fiber $M_{z^2}$ consists of two points,
and the join $M_f*M_{z^2}$ is the suspension $\Sigma M_f$ of $M_f$.
Fix a generator $\delta$ of $\widetilde H_0(M_{z^2};\mathbb Z)$.

\begin{prop}\label{prop: stab formula}
\textup{(i)} 
There exists an inclusion
\[
\iota\colon \Sigma M_f=M_f*M_{z^2}\hookrightarrow M_g
\]
which is a homotopy equivalence and induces an isomorphism
\[
H_f\xrightarrow{\sim}H_g,\qquad
a\longmapsto\widetilde a:=\iota_*(a\otimes\delta).
\]
\textup{(ii)} 
Under this identification, the Seifert form and the monodromy
operator satisfy
\[
 \mathcal L_g(\widetilde a,\widetilde b)=(-1)^{n+1}\mathcal L_f(a,b),
 \qquad
 (\rho_g)_*\widetilde a=-\widetilde{(\rho_f)_*a}.
\]
\end{prop}

\begin{proof}
For $z^2$ we have $\mathcal L_{z^2}(\delta,\delta)=-1$ and
$(\rho_{z^2})_*\delta=-\delta$. The result follows from the
Thom--Sebastiani formulas \cite[Theorems~2.9, 2.10 and 2.13]{AGV2}.
In particular, to see how the sign in the first identity of
\textup{(ii)} arises, we compute
\[
\mathcal L_g(\widetilde a,\widetilde b)= (-1)^{n \cdot 1} \mathcal{L}_f(a,b) \; \mathcal{L}_{z^2}(\delta,\delta) = (-1)^{n+1}\mathcal L_f(a,b).\qedhere
\]
\end{proof}

We define the normalized Seifert form by
$L_f=(-1)^{n(n+1)/2}\mathcal L_f$.
By Proposition~\ref{prop: stab formula}\textup{(ii)},
$L_g(\widetilde a,\widetilde b)=L_f(a,b)$.
Thus repeated stabilization preserves the normalized Seifert form.

Let $f_\lambda$ be a morsification of $f$. Its stabilization has the same
critical values. For a common distinguished system of paths, Gabrielov's
theorem \cite[Theorem~1]{Gab73} identifies the two distinguished bases
via $b_i\mapsto\widetilde b_i$.

By \cite[Theorem~2.4]{AGV2}, the intersection form on $H_f$ satisfies
\begin{equation}\label{eq:intersection-seifert}
 a\bullet b=-\mathcal L_f(a,b)+(-1)^n\mathcal L_f(b,a).
\end{equation}
Set $I_f^{[0]}=L_f+L_f^T$ and $I_f^{[1]}=L_f-L_f^T$.
If $b$ is the vanishing cycle associated with a path $\omega$,
let $\epsilon\in\{0,1\}$ be the parity of $n-1$. The Picard--Lefschetz
formula \cite[Section~1.3]{AGV2} then becomes
\[
 (h_{f,\omega})_*a
 =a+(-1)^{n(n+1)/2}(a\bullet b)b
 =a-I_f^{[\epsilon]}(a,b)b.
\]

\begin{prop}\label{rem:euler-seifert}
Let $\mathcal L$ and $L$ be the classical and normalized Seifert matrices
with respect to a distinguished basis of vanishing cycles, and let
$\mathcal E$ be the Euler matrix of the corresponding collection
$(V_1,\ldots,V_\mu)$ in the Fukaya--Seidel category. Then
\[
 \mathcal E=(-1)^{n(n+1)/2}\mathcal L^T=L^T.
\]
\end{prop}

\begin{proof}
By directedness, $\mathcal E_{ii}=1$, while
$\mathcal L_{ii}=(-1)^{n(n+1)/2}$ by \cite[Lemma~2.5]{AGV2}.
For $i>j$, we have $\mathcal E_{ij}=\mathcal L_{ji}=0$.

For $i<j$, we have
\[
 \mathcal E_{ij}=\chi(HF^*(V_i,V_j)).
\]
Since $\dim_{\mathbb R}M_f=2(n-1)$, it follows from
\cite[equation~(1.1)]{SS12} that
\[
 \mathcal E_{ij}
 =(-1)^{n(n-1)/2}[V_i]\bullet[V_j]
 =(-1)^{n(n+1)/2}\mathcal L_{ji},
\]
where the last equality follows from \cite[Theorem~2.4]{AGV2}
and $\mathcal L_{ij}=0$.
\end{proof}

In particular, for $n=2$ the Euler form on $H_f$ is
$\langle a,b\rangle= -\var^{-1}(b) \bullet a =a\bullet\var^{-1}(b)$. Thus on relative homology
it is given by $\langle\alpha,\beta\rangle=\var(\alpha)\bullet\beta$.

{\footnotesize
\bibliographystyle{amsalpha}
\bibliography{simple_elliptic}

@article {Ser01,
    AUTHOR = {Serizawa, Hidehiro},
     TITLE = {Distinguished bases of non-simple singularities},
   JOURNAL = {Tokyo J. Math.},
    VOLUME = {24},
      YEAR = {2001},
    NUMBER = {1},
     PAGES = {19--38},
       DOI = {10.3836/tjm/1255958309},
       URL = {https://doi.org/10.3836/tjm/1255958309},
}

@mastersthesis{Klu83,
  author   = {Paul Kluitmann},
  title    = {{Geometrische Basen des Milnorgitters einer einfach elliptischen Singularit{\"a}t}},
  school   = {Rheinische Friedrich-Wilhelms-Universit{\"a}t Bonn},
  year     = {1983},
  type     = {Diploma thesis},
  note     = {116 Seiten, Bonn}
}

@phdthesis{Klu87,
  author    = {Paul Kluitmann},
  title     = {{Ausgezeichnete Basen erweiterter affiner Wurzelgitter}},
  school    = {Rheinische Friedrich-Wilhelms-Universit{\"a}t Bonn},
  year      = {1987},
  type      = {Dissertation},
  series    = {Bonner Mathematische Schriften},
  number    = {185},
  address   = {Bonn},
  publisher = {Universit{\"a}t Bonn, Mathematisches Institut}
}

@book{HerLar26,
  title={Triangular Bases of Unimodular Bilinear Lattices and Induced Structures: Automorphism Groups, Vanishing Cycles, Monodromy Groups, Braid Group Actions and Moduli Spaces},
  author={Hertling, Claus and Larabi, Khadija},
  series    = {Lecture Notes in Mathematics},
  volume    = {2398},
  publisher = {Springer Nature Switzerland},
  year      = {2026},
  pages     = {382},
  isbn      = {978-3-032-25996-7},
  doi       = {10.1007/978-3-032-25997-4},
}

@article{CJK,
      title={Geometric models of simple {Lie} algebras via singularity theory}, 
      author={Cho, Cheol-Hyun and Jeong, Wonbo and Kim, Beom-Seok},
      year={2025},
      journal = {arXiv preprint arXiv:2507.22836}, 
}

@article{BCCJP,
      title={Vanishing arcs for isolated plane curve singularities}, 
      author={Bae, Hanwool and Cho, Cheol-Hyun and Choa, Dongwook and Jeong, Wonbo and Portilla Cuadrado, Pablo},
      year={2025},
      journal = {arXiv preprint arXiv:2506.04917}, 
}

@article{CCJ2,
    title={Berglund-{H}\"ubsch mirrors of invertible curve singularities via {F}loer theory}, 
    author={Cho, Cheol-Hyun and Choa, Dongwook and Jeong, Wonbo},
    year={2024},
    journal = {arXiv preprint arXiv:2410.14678},
}

@article{GZ80,
  title={Distinguished bases of simple singularities},
  author={Gusein{-}Zade, Sabir Medgidovich},
  journal={Functional Analysis and Its Applications},
  volume={14},
  number={4},
  pages={307--308},
  year={1980},
  publisher={Springer}
}

@article {Ebe84,
    AUTHOR = {Ebeling, Wolfgang},
     TITLE = {An arithmetic characterisation of the symmetric monodromy
              groups of singularities},
   JOURNAL = {Invent. Math.},
  FJOURNAL = {Inventiones Mathematicae},
    VOLUME = {77},
      YEAR = {1984},
    NUMBER = {1},
     PAGES = {85--99},
      ISSN = {0020-9910,1432-1297},
   MRCLASS = {14B05 (11H06 14D05)},
  MRNUMBER = {751132},
MRREVIEWER = {Autorreferat},
       DOI = {10.1007/BF01389136},
       URL = {https://doi.org/10.1007/BF01389136},
}

@book {Ebe87,
    AUTHOR = {Ebeling, Wolfgang},
     TITLE = {The monodromy groups of isolated singularities of complete
              intersections},
    SERIES = {Lecture Notes in Mathematics},
    VOLUME = {1293},
 PUBLISHER = {Springer-Verlag, Berlin},
      YEAR = {1987},
     PAGES = {xiv+153},
      ISBN = {3-540-18686-7},
   MRCLASS = {32G11 (11E39 14B07 14M10 32B30 58C27)},
  MRNUMBER = {923114},
MRREVIEWER = {Alexandru\ Dimca},
       DOI = {10.1007/BFb0078929},
       URL = {https://doi.org/10.1007/BFb0078929},
}

@book {Ebe07,
    AUTHOR = {Ebeling, Wolfgang},
     TITLE = {Functions of several complex variables and their
              singularities},
    SERIES = {Graduate Studies in Mathematics},
    VOLUME = {83},
      NOTE = {Translated from the 2001 German original by Philip G. Spain},
 PUBLISHER = {American Mathematical Society, Providence, RI},
      YEAR = {2007},
     PAGES = {xviii+312},
      ISBN = {0-8218-3319-7},
   MRCLASS = {32-01 (32S10 32S55 58K40 58K60)},
  MRNUMBER = {2319634},
       DOI = {10.1090/gsm/083},
       URL = {https://doi.org/10.1090/gsm/083},
}

@article {Ebe18,
    AUTHOR = {Ebeling, Wolfgang},
     TITLE = {A note on distinguished bases of singularities},
   JOURNAL = {Topology Appl.},
  FJOURNAL = {Topology and its Applications},
    VOLUME = {234},
      YEAR = {2018},
     PAGES = {259--268},
      ISSN = {0166-8641,1879-3207},
   MRCLASS = {32S30 (14B05 14B07 14J17 57R45 58K40)},
  MRNUMBER = {3739470},
MRREVIEWER = {J.\ G.\ Timourian},
       DOI = {10.1016/j.topol.2017.11.015},
       URL = {https://doi.org/10.1016/j.topol.2017.11.015},
}

@article{Gab73,
    AUTHOR = {Gabri\`elov, A. M.},
     TITLE = {Intersection matrices for certain singularities},
   JOURNAL = {Funkcional. Anal. i Prilo\v zen.},
  FJOURNAL = {Akademija Nauk SSSR. Funkcional\cprime nyi Analiz i ego
              Prilo\v zenija},
    VOLUME = {7},
      YEAR = {1973},
    NUMBER = {3},
     PAGES = {18--32},
      ISSN = {0374-1990},
   MRCLASS = {32C40 (14E15)},
  MRNUMBER = {324066},
MRREVIEWER = {A.\ H.\ Wallace},
}

@article {Her11,
    AUTHOR = {Hertling, Claus},
     TITLE = {{$\mu$}-constant monodromy groups and marked singularities},
   JOURNAL = {Ann. Inst. Fourier (Grenoble)},
  FJOURNAL = {Universit\'e{} de Grenoble. Annales de l'Institut Fourier},
    VOLUME = {61},
      YEAR = {2011},
    NUMBER = {7},
     PAGES = {2643--2680},
      ISSN = {0373-0956,1777-5310},
   MRCLASS = {32S40 (14D22 32S15 32S25 58K70)},
  MRNUMBER = {3112503},
MRREVIEWER = {Jan\ Stevens},
       DOI = {10.5802/aif.2789},
       URL = {https://doi.org/10.5802/aif.2789},
}

@incollection {GauHer17,
    AUTHOR = {Gauss, Falko and Hertling, Claus},
     TITLE = {{$\mu$}-constant monodromy groups and {T}orelli results for
              marked singularities, for the unimodal and some bimodal
              singularities},
 BOOKTITLE = {Singularities and computer algebra},
     PAGES = {109--146},
 PUBLISHER = {Springer, Cham},
      YEAR = {2017},
      ISBN = {978-3-319-28828-4; 978-3-319-28829-1},
   MRCLASS = {32S40 (14D22 32S15 58K70)},
  MRNUMBER = {3675724},
MRREVIEWER = {Daniel\ Matei},
}

@article {GauHer18,
    AUTHOR = {Gauss, Falko and Hertling, Claus},
     TITLE = {{$\mu$}-constant monodromy groups and {T}orelli results for
              the quadrangle singularities and the bimodal series},
   JOURNAL = {J. Singul.},
  FJOURNAL = {Journal of Singularities},
    VOLUME = {18},
      YEAR = {2018},
     PAGES = {119--214},
      ISSN = {1949-2006},
   MRCLASS = {32S15 (14D22 32S40 32S50 58K70)},
  MRNUMBER = {3899538},
MRREVIEWER = {Mihai\ Tib\u ar},
       DOI = {10.5427/jsing.2018.18i},
       URL = {https://doi.org/10.5427/jsing.2018.18i},
}

@article {Jan83,
    AUTHOR = {Janssen, W. A. M.},
     TITLE = {Skew-symmetric vanishing lattices and their monodromy groups},
   JOURNAL = {Math. Ann.},
  FJOURNAL = {Mathematische Annalen},
    VOLUME = {266},
      YEAR = {1983},
    NUMBER = {1},
     PAGES = {115--133},
      ISSN = {0025-5831,1432-1807},
   MRCLASS = {11H06 (11E57 11E88 14B05)},
  MRNUMBER = {722931},
MRREVIEWER = {\`E.\ Vinberg},
       DOI = {10.1007/BF01458708},
       URL = {https://doi.org/10.1007/BF01458708},
}

@article {Jan85,
    AUTHOR = {Janssen, W. A. M.},
     TITLE = {Skew-symmetric vanishing lattices and their monodromy groups.
              {II}},
   JOURNAL = {Math. Ann.},
  FJOURNAL = {Mathematische Annalen},
    VOLUME = {272},
      YEAR = {1985},
    NUMBER = {1},
     PAGES = {17--22},
      ISSN = {0025-5831,1432-1807},
   MRCLASS = {11H06 (11E81 14D05)},
  MRNUMBER = {794087},
       DOI = {10.1007/BF01455924},
       URL = {https://doi.org/10.1007/BF01455924},
}

@article {Chm82,
    AUTHOR = {Chmutov, S. V.},
     TITLE = {Monodromy groups of critical point of functions},
   JOURNAL = {Invent. Math.},
  FJOURNAL = {Inventiones Mathematicae},
    VOLUME = {67},
      YEAR = {1982},
    NUMBER = {1},
     PAGES = {123--131},
      ISSN = {0020-9910,1432-1297},
   MRCLASS = {32B30 (14B05 32G11)},
  MRNUMBER = {664328},
       DOI = {10.1007/BF01393376},
       URL = {https://doi.org/10.1007/BF01393376},
}

@article{STW,
  title={On {Weyl} groups and {Artin} groups associated to orbifold projective lines},
  author={Shiraishi, Yuuki and Takahashi, Atsushi and Wada, Kentaro},
  journal={Journal of Algebra},
  volume={453},
  pages={249--290},
  year={2016},
  publisher={Elsevier}
}

@article {Chm83,
    AUTHOR = {Chmutov, S. V.},
     TITLE = {The monodromy groups of critical points of functions. {II}},
   JOURNAL = {Invent. Math.},
  FJOURNAL = {Inventiones Mathematicae},
    VOLUME = {73},
      YEAR = {1983},
    NUMBER = {3},
     PAGES = {491--510},
      ISSN = {0020-9910,1432-1297},
   MRCLASS = {32B30},
  MRNUMBER = {718943},
MRREVIEWER = {Gerhard\ Pfister},
       DOI = {10.1007/BF01388441},
       URL = {https://doi.org/10.1007/BF01388441},
}

@book{AGV2,
	author = {Arnold, Vladimir Igorevich and Gusein{-}Zade, Sabir Medgidovich and Varchenko, Aleksandr Nikolaevich},
	publisher = {Springer Science \& Business Media},
	title = {Singularities of Differentiable Maps: {V}olume {II} Monodromy and Asymptotic Integrals},
	volume = {83},
	year = {2012}}

@article {Waj80,
    AUTHOR = {Wajnryb, Bronislaw},
     TITLE = {On the monodromy group of plane curve singularities},
   JOURNAL = {Math. Ann.},
  FJOURNAL = {Mathematische Annalen},
    VOLUME = {246},
      YEAR = {1980},
    NUMBER = {2},
     PAGES = {141--154},
      ISSN = {0025-5831,1432-1807},
   MRCLASS = {14H20 (57R45)},
  MRNUMBER = {564684},
MRREVIEWER = {Richard\ Randell},
       DOI = {10.1007/BF01420166},
       URL = {https://doi.org/10.1007/BF01420166},
}

@incollection{saitotoward,
  title={Towards a categorical construction of {Lie} algebras},
  author={Saito, Kyoji},
  booktitle={Algebraic Geometry in East Asia—Hanoi 2005},
  volume={50},
  pages={101--176},
  year={2008},
  publisher={Mathematical Society of Japan}
}

@article {Mey76,
    AUTHOR = {Meyerson, Mark D.},
     TITLE = {Representing homology classes of closed orientable surfaces},
   JOURNAL = {Proc. Amer. Math. Soc.},
  FJOURNAL = {Proceedings of the American Mathematical Society},
    VOLUME = {61},
      YEAR = {1976},
    NUMBER = {1},
     PAGES = {181--182 (1977)},
      ISSN = {0002-9939,1088-6826},
   MRCLASS = {57A05 (57D95)},
  MRNUMBER = {425967},
MRREVIEWER = {J.\ S.\ Birman},
       DOI = {10.2307/2041691},
       URL = {https://doi.org/10.2307/2041691},
}

@article {Sch76,
    AUTHOR = {Schafer, James A.},
     TITLE = {Representing homology classes on surfaces},
   JOURNAL = {Canad. Math. Bull.},
  FJOURNAL = {Canadian Mathematical Bulletin. Bulletin Canadien de
              Math\'ematiques},
    VOLUME = {19},
      YEAR = {1976},
    NUMBER = {3},
     PAGES = {373--374},
      ISSN = {0008-4395,1496-4287},
   MRCLASS = {57D95},
  MRNUMBER = {454995},
MRREVIEWER = {J.\ S.\ Birman},
       DOI = {10.4153/CMB-1976-058-4},
       URL = {https://doi.org/10.4153/CMB-1976-058-4},
}

@article {Sei10,
    AUTHOR = {Seidel, Paul},
     TITLE = {Suspending {L}efschetz fibrations, with an application to
              local mirror symmetry},
   JOURNAL = {Comm. Math. Phys.},
  FJOURNAL = {Communications in Mathematical Physics},
    VOLUME = {297},
      YEAR = {2010},
    NUMBER = {2},
     PAGES = {515--528},
      ISSN = {0010-3616,1432-0916},
   MRCLASS = {53D37 (14F05 14J33)},
  MRNUMBER = {2651908},
MRREVIEWER = {Timothy\ Perutz},
       DOI = {10.1007/s00220-009-0944-8},
       URL = {https://doi.org/10.1007/s00220-009-0944-8},
}

@article {Kea15,
    AUTHOR = {Keating, Ailsa},
     TITLE = {Lagrangian tori in four-dimensional {M}ilnor fibres},
   JOURNAL = {Geom. Funct. Anal.},
  FJOURNAL = {Geometric and Functional Analysis},
    VOLUME = {25},
      YEAR = {2015},
    NUMBER = {6},
     PAGES = {1822--1901},
      ISSN = {1016-443X,1420-8970},
   MRCLASS = {57R45 (53D12)},
  MRNUMBER = {3432159},
       DOI = {10.1007/s00039-015-0353-4},
       URL = {https://doi.org/10.1007/s00039-015-0353-4},
}

@article {BG12,
    AUTHOR = {Barot, Michael and Geiss, Christof},
     TITLE = {Tubular cluster algebras {I}: categorification},
   JOURNAL = {Math. Z.},
  FJOURNAL = {Mathematische Zeitschrift},
    VOLUME = {271},
      YEAR = {2012},
    NUMBER = {3-4},
     PAGES = {1091--1115},
      ISSN = {0025-5874,1432-1823},
   MRCLASS = {13F60},
  MRNUMBER = {2945599},
MRREVIEWER = {Xian\ Neng\ Du},
       DOI = {10.1007/s00209-011-0905-8},
       URL = {https://doi.org/10.1007/s00209-011-0905-8},
}

@incollection {LM93,
    AUTHOR = {Lenzing, Helmut and Meltzer, Hagen},
     TITLE = {Sheaves on a weighted projective line of genus one, and
              representations of a tubular algebra [{MR}1206953
              (94d:16019)]},
 BOOKTITLE = {Representations of algebras ({O}ttawa, {ON}, 1992)},
    SERIES = {CMS Conf. Proc.},
    VOLUME = {14},
     PAGES = {313--337},
 PUBLISHER = {Amer. Math. Soc., Providence, RI},
      YEAR = {1993},
      ISBN = {0-8218-6019-4},
   MRCLASS = {16G10 (14H60)},
  MRNUMBER = {1265294},
}

@incollection {GL87,
    AUTHOR = {Geigle, Werner and Lenzing, Helmut},
     TITLE = {A class of weighted projective curves arising in
              representation theory of finite-dimensional algebras},
 BOOKTITLE = {Singularities, representation of algebras, and vector bundles
              ({L}ambrecht, 1985)},
    SERIES = {Lecture Notes in Math.},
    VOLUME = {1273},
     PAGES = {265--297},
 PUBLISHER = {Springer, Berlin},
      YEAR = {1987},
      ISBN = {3-540-18263-2},
   MRCLASS = {14H45 (14F05 16A64)},
  MRNUMBER = {915180},
MRREVIEWER = {Alfred\ G.\ Wiedemann},
       DOI = {10.1007/BFb0078849},
       URL = {https://doi.org/10.1007/BFb0078849},
}

@article {Mel95,
    AUTHOR = {Meltzer, Hagen},
     TITLE = {Exceptional sequences for canonical algebras},
   JOURNAL = {Arch. Math. (Basel)},
  FJOURNAL = {Archiv der Mathematik},
    VOLUME = {64},
      YEAR = {1995},
    NUMBER = {4},
     PAGES = {304--312},
      ISSN = {0003-889X,1420-8938},
   MRCLASS = {16G99},
  MRNUMBER = {1318999},
MRREVIEWER = {Fl\'avio\ Ulhoa\ Coelho},
       DOI = {10.1007/BF01198084},
       URL = {https://doi.org/10.1007/BF01198084},
}

@article {BH26,
    AUTHOR = {Balnojan, Sven and Hertling, Claus},
     TITLE = {Characterization of distinguished matrices of isolated
              hypersurface singularities through their spectral numbers},
   JOURNAL = {J. Singul.},
  FJOURNAL = {Journal of Singularities},
    VOLUME = {30},
      YEAR = {2026},
     PAGES = {13--60},
      ISSN = {1949-2006},
   MRCLASS = {32S25 (06B15 17B22 20F36 20F55 32S50)},
  MRNUMBER = {5127076},
}

@article{CB93,
  title={Exceptional sequences of representations of quivers},
  author={Crawley-Boevey, William},
  journal={Representations of algebras (Ottawa, ON, 1992)},
  volume={14},
  pages={117--124},
  year={1993},
  publisher={Am. Math. Soc. Providence}
}

@article {CB10,
    AUTHOR = {Crawley{-}Boevey, William},
     TITLE = {Kac's theorem for weighted projective lines},
   JOURNAL = {J. Eur. Math. Soc. (JEMS)},
  FJOURNAL = {Journal of the European Mathematical Society (JEMS)},
    VOLUME = {12},
      YEAR = {2010},
    NUMBER = {6},
     PAGES = {1331--1345},
      ISSN = {1435-9855,1435-9863},
   MRCLASS = {14F05 (14H60 16G20 17B67)},
  MRNUMBER = {2734343},
MRREVIEWER = {Ada\ Boralevi},
       DOI = {10.4171/JEMS/232},
       URL = {https://doi.org/10.4171/JEMS/232},
}

@article{Ringel94,
  title={The braid group action on the set of exceptional sequences of a hereditary {Artin} algebra},
  author={Ringel, Claus Michael},
  journal={Contemporary Mathematics},
  volume={171},
  pages={339--352},
  year={1994},
  publisher={American Mathematical Society}
}

@article {Kac80,
    AUTHOR = {Kac, V. G.},
     TITLE = {Infinite root systems, representations of graphs and invariant
              theory},
   JOURNAL = {Invent. Math.},
  FJOURNAL = {Inventiones Mathematicae},
    VOLUME = {56},
      YEAR = {1980},
    NUMBER = {1},
     PAGES = {57--92},
      ISSN = {0020-9910,1432-1297},
   MRCLASS = {16A64 (05C99 14D25 17B20 17B65 17B70)},
  MRNUMBER = {557581},
MRREVIEWER = {C.\ M.\ Ringel},
       DOI = {10.1007/BF01403155},
       URL = {https://doi.org/10.1007/BF01403155},
}

@incollection {Sei01M,
    AUTHOR = {Seidel, Paul},
     TITLE = {More about vanishing cycles and mutation},
 BOOKTITLE = {Symplectic geometry and mirror symmetry ({S}eoul, 2000)},
     PAGES = {429--465},
 PUBLISHER = {World Sci. Publ., River Edge, NJ},
      YEAR = {2001},
      ISBN = {981-02-4714-1},
   MRCLASS = {53D40 (18E30)},
  MRNUMBER = {1882336},
MRREVIEWER = {Mikhail\ G.\ Khovanov},
       DOI = {10.1142/9789812799821\_0012},
       URL = {https://doi.org/10.1142/9789812799821_0012},
}

@book {CarBook,
    AUTHOR = {Carter, R. W.},
     TITLE = {Lie algebras of finite and affine type},
    SERIES = {Cambridge Studies in Advanced Mathematics},
    VOLUME = {96},
 PUBLISHER = {Cambridge University Press, Cambridge},
      YEAR = {2005},
     PAGES = {xviii+632},
      ISBN = {978-0-521-85138-1; 0-521-85138-6},
   MRCLASS = {17-02 (17B67)},
  MRNUMBER = {2188930},
MRREVIEWER = {Stephen\ Slebarski},
       DOI = {10.1017/CBO9780511614910},
       URL = {https://doi.org/10.1017/CBO9780511614910},
}

@book {KacBook,
    AUTHOR = {Kac, Victor G.},
     TITLE = {Infinite-dimensional {L}ie algebras},
   EDITION = {Third},
 PUBLISHER = {Cambridge University Press, Cambridge},
      YEAR = {1990},
     PAGES = {xxii+400},
      ISBN = {0-521-37215-1; 0-521-46693-8},
   MRCLASS = {17B65 (17B67 17B68 58F07)},
  MRNUMBER = {1104219},
       DOI = {10.1017/CBO9780511626234},
       URL = {https://doi.org/10.1017/CBO9780511626234},
}

@article {BGP73,
    AUTHOR = {{B}ern{\v s}te{\u i}n, I. N. and {G}el'fand, I. M. and
              {P}onomarev, V. A.},
     TITLE = {Coxeter functors, and {G}abriel's theorem},
   JOURNAL = {Uspehi Mat. Nauk},
  FJOURNAL = {Akademija Nauk SSSR i Moskovskoe Matemati\v ceskoe Ob\v s\v
              cestvo. Uspehi Matemati\v ceskih Nauk},
    VOLUME = {28},
      YEAR = {1973},
    NUMBER = {2(170)},
     PAGES = {19--33},
      ISSN = {0042-1316},
   MRCLASS = {15A03 (05C99 16A64)},
  MRNUMBER = {393065},
MRREVIEWER = {I.\ Reiner},
}

@article {Gabriel72,
    AUTHOR = {Gabriel, Peter},
     TITLE = {Unzerlegbare {D}arstellungen. {I}},
   JOURNAL = {Manuscripta Math.},
  FJOURNAL = {Manuscripta Mathematica},
    VOLUME = {6},
      YEAR = {1972},
     PAGES = {71--103; correction, ibid. 6 (1972), 309},
      ISSN = {0025-2611,1432-1785},
   MRCLASS = {16A64},
  MRNUMBER = {332887},
MRREVIEWER = {K.\ W.\ Roggenkamp},
       DOI = {10.1007/BF01298413},
       URL = {https://doi.org/10.1007/BF01298413},
}

@article {BCCJ,
    AUTHOR = {Bae, Hanwool and Cho, Cheol-Hyun and Choa, Dongwook and Jeong,
              Wonbo},
     TITLE = {Floer theory for the variation operator of an isolated
              singularity},
   JOURNAL = {J. Topol.},
  FJOURNAL = {Journal of Topology},
    VOLUME = {18},
      YEAR = {2025},
    NUMBER = {4},
     PAGES = {Paper No. e70048, 82},
      ISSN = {1753-8416,1753-8424},
   MRCLASS = {32S50 (32S55 53D37 53D40 57R58)},
  MRNUMBER = {4992876},
       DOI = {10.1112/topo.70048},
       URL = {https://doi.org/10.1112/topo.70048},
}

@article {SS12,
    AUTHOR = {Seidel, Paul and Solomon, Jake P.},
     TITLE = {Symplectic cohomology and {$q$}-intersection numbers},
   JOURNAL = {Geom. Funct. Anal.},
  FJOURNAL = {Geometric and Functional Analysis},
    VOLUME = {22},
      YEAR = {2012},
    NUMBER = {2},
     PAGES = {443--477},
      ISSN = {1016-443X,1420-8970},
   MRCLASS = {53D40 (53D37)},
  MRNUMBER = {2929070},
MRREVIEWER = {Fr\'ed\'eric\ Bourgeois},
       DOI = {10.1007/s00039-012-0159-6},
       URL = {https://doi.org/10.1007/s00039-012-0159-6},
}

@article {HS08,
    AUTHOR = {Herrlich, Frank and Schmith\"usen, Gabriela},
     TITLE = {An extraordinary origami curve},
   JOURNAL = {Math. Nachr.},
  FJOURNAL = {Mathematische Nachrichten},
    VOLUME = {281},
      YEAR = {2008},
    NUMBER = {2},
     PAGES = {219--237},
      ISSN = {0025-584X,1522-2616},
   MRCLASS = {14H10 (14H30 32G15)},
  MRNUMBER = {2387362},
MRREVIEWER = {Meirav\ Amram},
       DOI = {10.1002/mana.200510597},
       URL = {https://doi.org/10.1002/mana.200510597},
}
}

\end{document}